\documentclass[final,3p,times]{elsarticle}

\usepackage{amssymb}
\usepackage{epsfig}
\usepackage{comment}
\usepackage{amsmath}
\usepackage{empheq}
\usepackage{subcaption}
\usepackage[section]{placeins}
\usepackage{mathrsfs}
\usepackage{graphicx}
\usepackage{import}
\usepackage[notrig]{physics}
\usepackage{units}
\usepackage{bm}
\usepackage[hidelinks]{hyperref}
\usepackage{booktabs}
\usepackage[table]{xcolor}
\usepackage{float}
\usepackage{xcolor}
\usepackage[normalem]{ulem}
\usepackage{enumitem}

\usepackage{booktabs}
\usepackage{multirow}

\usepackage[T1]{fontenc}
\usepackage{lmodern}
\usepackage{amsthm}
\usepackage{microtype}

\usepackage[ruled,vlined,linesnumbered]{algorithm2e}
\SetKwInput{KwData}{Input}
\SetKwInput{KwResult}{Output}
\SetKw{KwAnd}{and}
\SetKw{KwOr}{or}
\SetKw{KwNot}{not}

\numberwithin{equation}{section}

\newtheorem{remark}{Remark}

\usepackage{lineno}

\newcommand{\CG}{\mathbb{C}\mathbb{G}}
\newcommand{\DG}{\mathbb{D}\mathbb{G}}

\newcommand{\Om}{\Omega}
\newcommand{\G}{\Gamma}
\newcommand{\R}{\mathbb{R}}

\newcommand{\Ho}{H^1\left(\Om\right)}
\newcommand{\Ld}{L^2\left(\Om\right)}

\newcommand{\diftensor}{\bm{K}}
\newcommand{\eye}{\bm{I}}
\renewcommand{\mathbf}[1]{\bm{#1}}

\renewcommand{\norm}[1]{\|#1\|}
\newcommand{\transp}[1]{{#1}^{\intercal}}
\renewcommand{\div}[1]{\operatorname{div}\left(#1\right)}
\renewcommand{\trace}[1]{\operatorname{tr} #1}
\newcommand{\dev}[1]{\operatorname{dev} #1}

\newcommand{\solvec}{\mathbf{Z}}
\newcommand{\resvec}{\mathbf{R}}
\newcommand{\jacobian}{\mathbf{J}}

\newcommand{\costweight}{\kappa}   
\newcommand{\Ndata}{N_d}     
\newcommand{\Nelem}{N_e}     
\newcommand{\ellipbound}{k_0}   
\newcommand{\shearbound}{\mu_0} 
\newcommand{\bulkbound}{c_0}       

\newcommand{\eps}{\boldsymbol{\varepsilon}}
\newcommand{\sig}{\boldsymbol{\sigma}}

\newcommand{\uu}{\mathbf{u}}
\newcommand{\vv}{\mathbf{v}}

\newcommand{\llam}{\boldsymbol{\lambda}}
\newcommand{\mmu}{\boldsymbol{\mu}}

\newcommand{\lamelambda}{\lambda_{\mathrm{L}}}
\newcommand{\lamemu}{\mu_{\mathrm{L}}}

\newcommand{\ff}{\mathbf{f}}
\newcommand{\gdata}{\mathbf{g}}

\newcommand{\uP}{u}
\newcommand{\eP}{\mathbf{e}}
\newcommand{\sP}{\mathbf{s}}
\newcommand{\etP}{\tilde{\mathbf{e}}}
\newcommand{\stP}{\tilde{\mathbf{s}}}

\newcommand{\muP}{\boldsymbol{\mu}}
\newcommand{\lP}{\lambda}
\newcommand{\mP}{\boldsymbol{\mu}}
\newcommand{\nuP}{\phi}
\newcommand{\gDirich}{{g_D}}
\newcommand{\fluxN}{{g_N}}

\newcommand{\uPh}{u_{h}}
\newcommand{\ePh}{\mathbf{e}_{h}}
\newcommand{\sPh}{\mathbf{s}_{h}}

\newcommand{\phiPh}{\phi_{h}}

\newcommand{\uPref}{u_{\mathsf{ref}}}
\newcommand{\ePref}{\mathbf{e}_{\mathsf{ref}}}
\newcommand{\sPref}{\mathbf{s}_{\mathsf{ref}}}

\renewcommand{\ip}[2]{\left(#1,#2\right)_\Omega}

\definecolor{geovane}{rgb}{0.70, 0.00, 0.10}
\newcommand{\cg}[1]{{\color{geovane}{#1}}}

\graphicspath{{./}{figures/}{figures/pdf/}}

\journal{Submitted to Computers \& Structures}

\begin{document}

\begin{frontmatter}

\title{Contributions to Numerical Treatment of Thermodynamic Admissibility in Data-Driven Computational Mechanics}

\author[inst1]{Roberto Federico Ausas \corref{cor1}}
\ead{rfausas@icmc.usp.br}
\cortext[cor1]{Corresponding author}

\author[inst2,inst3]{Ramon Codina}
\ead{ramon.codina@upc.edu}

\author[inst1]{Pedro Balbão Bazon}
\ead{pedro.bazon@usp.br}

\author[inst1]{Geovane Augusto Haveroth}
\ead{gahaveroth@icmc.usp.br}

\affiliation[inst1]{
    organization={Institute of Mathematics and
                  Computer Sciences,
                  University of São Paulo},
    addressline={Av. Trab. São-Carlense, 400},
    city={São Carlos},
    postcode={13566-590},
    state={SP},
    country={Brazil}
}
\affiliation[inst2]{
    organization={Universitat Politècnica de Catalunya},
    addressline={Jordi Girona 1--3, Edifici C1},
    city={Barcelona},
    postcode={08034},
    country={Spain}
}
\affiliation[inst3]{
    organization={Centre Internacional de Mètodes
                  Numèrics a l'Enginyeria (CIMNE)},
    addressline={Gran Capità s/n, Campus Nord UPC},
    city={Barcelona},
    postcode={08034},
    country={Spain}
}

\begin{abstract}
Data-Driven Computational Mechanics replaces phenomenological constitutive laws with discrete sets of material data, determining physical fields that satisfy balance and compatibility while remaining as close as possible to the data. Because constitutive variables are treated as independent fields, nothing in the formulation guarantees that the recovered states respect basic physical restrictions, even when the dataset itself is admissible. This work proposes numerical strategies for enforcing, as pointwise inequality constraints via Lagrange multipliers, admissibility conditions motivated by either thermodynamic or stability/well-posedness restrictions: the nonpositivity of the flux–gradient inner product in scalar diffusion–reaction problems and the nonnegativity of the stress–strain contraction in linear elasticity. Focusing on the optimization subproblem with fixed data assignment, the additional multiplier leads to a nonlinear optimality system with complementarity conditions, which we discretize with an inf-sup stable mixed finite element pair. Two solution strategies are investigated: a Newton–Uzawa scheme, which combines Newton linearization with a projected Uzawa update of the multiplier, and a Primal-Dual Active-Set (PDAS) method, interpreted as a semismooth Newton scheme. Numerical experiments show that both methods yield comparable accuracy in the physical fields, but PDAS enforces the constraints far more accurately and efficiently, recovering admissible fields even from noisy or partially inadmissible datasets.
\end{abstract}



\end{frontmatter}

\section{Introduction}

Data-Driven Computational Mechanics (DDCM) is an emerging framework for solving problems in continuum mechanics governed by conservation and compatibility principles, in which classical phenomenological constitutive laws are replaced by discrete sets of material data. For instance, in diffusion problems, the material dataset consists of pairs relating mass or heat fluxes to the gradients of the corresponding concentration or temperature fields. Similarly, in solid mechanics, constitutive data establish relationships between stress and strain tensors. The central idea of DDCM is to recast the governing problem as a discrete-continuous optimization problem, in which the assignment of constitutive data and the physical fields are determined simultaneously by minimizing their discrepancy, subject to the conservation and compatibility constraints that characterize physically admissible states. This approach offers several potential advantages, including the ability to bypass the explicit construction and calibration of constitutive models, thereby reducing modeling biases associated with inappropriate constitutive assumptions. Moreover, it provides a natural framework for incorporating experimental measurements, including noisy and scattered data, and establishes a mathematically consistent foundation for the development of data-driven digital twins of physical systems. Since its introduction by Kirchdoerfer and Ortiz almost a decade ago \cite{Kirchdoerfer2016,Kirchdoerfer2018}, DDCM has attracted considerable research interest, leading to various theoretical and computational developments, as well as applications in solid and fluid mechanics. Rather than attempting a comprehensive review of the growing literature, we refer the reader to the recent works \cite{Bazon2026a,Codina2026,Bazon2026b,Nguyen2018,Nguyen2026,Gebhardt2020a,Gebhardt2020b}, which provide an overview of some of the main contributions and developments in the field. 

Unlike classical formulations, where constitutive relations naturally enforce some physical restrictions, the DDCM approach treats constitutive variables as independent fields. Consequently, their admissibility is not guaranteed by the dataset, whether synthetic or experimental. Data-driven models in general can violate basic physical principles when used with limited or noisy measurements (\cite{Kirchdoerfer2016,Gonzalez2019}). Such violations are particularly consequential because the data-driven paradigm deliberately discards empirical models, so nothing in the formulation itself guarantees that the resulting material response respects the thermodynamic structure or mechanical admissibility \cite{Eggersmann2019}.
Actually, in the founding paper by Kirchdoerfer and Ortiz \cite{Kirchdoerfer2016}, which established the distance-minimizing DDCM paradigm, thermodynamic admissibility is not imposed, the framework is agnostic about it. The theoretical foundations were placed on rigorous ground by Conti, Müller and Ortiz in 2018 \cite{Conti2018}, who proved $\Gamma$-convergence of the data-driven functional to the exact problem as the dataset becomes dense, again without any thermodynamic restriction. Later, Eggersmann et al.~\cite{Eggersmann2019} extended DDCM to inelasticity, where history dependence and dissipation are central. A key contribution is that thermodynamic consistency is enforced implicitly through the structure of the evolving material data set rather than as an explicit constraint. 

The question of thermodynamic consistency as a hard constraint within DDCM was recently investigated in \cite{Codina2027}, specifically for diffusion-reaction systems in porous media. Although the set of thermodynamically admissible states is non-convex and fails to be weakly closed in the ambient phase space, the authors established the existence of minimizers by proving that the intersection of this set with fields satisfying exact equilibrium and compatibility is weakly sequentially closed via compensated compactness. When considering a Lagrange multiplier formulation, the existence of such a multiplier is not generally guaranteed; however, if it exists, any corresponding primal component of the saddle-point solution solves the constrained DDCM problem and strictly satisfies the thermodynamic constraint. To bypass the mathematical challenges of unbounded multiplier spaces, they introduced a game-theoretic bounded-multiplier framework equivalent to an exact positive-part penalty scheme. Finally, they established $\Gamma$-convergence of the penalized functionals to the exact constrained problem along with a fully discrete convergence framework coupling spatial finite-element discretizations, empirical data approximations, and penalty growth.

In spite of the fact that its existence is not guaranteed, the benefit of computing the Lagrange multiplier compared to a penalty approach is that its spatial distribution provides direct physical insight into the local enforcement of thermodynamic consistency. While a penalty approach penalizes violations uniformly through a scalar parameter, the Lagrange multiplier field acts as a spatially distributed shadow price. Regions where the multiplier takes positive values indicate areas where the thermodynamic admissibility constraint is strongly active and difficult to satisfy, effectively identifying local critical zones driven by noisy or thermodynamically inconsistent material data.

This work aims to propose effective numerical strategies to incorporate such thermodynamic and mechanical admissibility constraints via Lagrange multipliers into the framework of Data-Driven Computational Mechanics. Specifically, we consider the nonpositivity of the flux–gradient inner product in scalar diffusion-reaction problems and the nonnegativity of the stress–strain contraction in linear elasticity. Following \cite{Bazon2026a,Codina2026}, to simplify the analysis, we focus on a class of optimization subproblems where the constitutive data are given analytically or pre-assigned. This avoids the global NP-hard optimization problem, which is deferred to future work. 
As proposed in \cite{Codina2027} we introduce into the Lagrangian of the original problem an additional multiplier, such that the corresponding first-order optimality conditions become nonlinear. Their numerical treatment constitutes the central focus of this work. We investigate two solution strategies. The first is a Newton--Uzawa scheme (\cite{Arrow1958,Fortin1983,Alart1991,Simo1992}) that combines a Newton linearization of the optimality equations with a projected Uzawa iteration for updating the additional multiplier. The second, which proved to be a more efficient alternative, is a Primal-Dual Active-Set (PDAS) method that reformulates the complementarity conditions in terms of active and inactive regions and solves the resulting coupled nonlinear system using Newton's method (\cite{Hintermuller2002,Bergounioux1999,Kunisch2002,Ito2008}). According to \cite{Hintermuller2002}, such a method can be interpreted as a semismooth Newton method \cite{Qi1993,Ulbrich2011}.

Initially, we focus on the scalar diffusion--reaction problem, deriving its variational formulation, describing its algebraic structure, adopting a finite element discretization compatible with the underlying mixed formulation, and providing algorithmic details for the implementation of the proposed iterative strategies. Then, we extend the approach to the vector--valued linear elasticity problem. The proposed methods are assessed through a series of challenging numerical experiments in two spatial dimensions involving both model problems. Particular attention is given to the accuracy of the physical fields and Lagrange multiplier, the satisfaction of the admissibility constraints and the convergence behavior of the nonlinear solvers under mesh refinement. The results indicate that both approaches produce comparable approximations of the primary physical variables. However, substantial differences arise in the enforcement of the additional constraints and the computational effort required to achieve convergence. While the Newton--Uzawa scheme exhibits slow convergence of the thermodynamic multiplier and persistent constraint violations, the PDAS strategy achieves significantly more accurate constraint satisfaction with substantially less computational effort. These findings demonstrate the effectiveness of active-set techniques for enforcing physical admissibility in data-driven computational mechanics and provide a practical numerical framework for extending DDCM beyond conventional balance and compatibility constraints.

The remainder of this article is organized as follows. Section 2 reviews the diffusion–reaction and linear elasticity problems, together with their variational formulations, and introduces the thermodynamic and mechanical admissibility conditions considered in this work. Section 3 presents the DDCM framework and formulates the fixed-data optimization subproblem supplemented with the admissibility constraint, including the associated Lagrangian, the KKT complementarity conditions and the resulting optimality system. Section 4 describes the finite element discretization and the two proposed iterative strategies, namely the Newton–Uzawa scheme and the PDAS method, and outlines their extension to linear elasticity. Section 5 assesses both strategies through a manufactured-solution convergence study for the scalar problem, data-driven experiments with discrete, noisy and deliberately inadmissible constitutive datasets for the diffusion–reaction problem, and the Kirsch benchmark in linear elasticity. Finally, Section 6 summarizes the main conclusions and outlines directions for future research, and Appendix A collects the analytical Kirsch solution used as a reference.
\section{Preliminaries}
\label{sec:classical}

In this work, we consider two classical second-order elliptic
boundary value problems arising in continuum mechanics:  
diffusion–reaction 
and linear elasticity. 
We briefly review their governing equations and variational formulations, establishing the notation used throughout the article.

\subsection{The scalar case: Diffusion-reaction} 

Let $\Om\subset\R^d$, $d\geq 1$, be a bounded Lipschitz domain with boundary $\G=\partial\Om$.
The boundary $\G$ is decomposed into relatively open portions $\G_D$ and $\G_N$, corresponding to Dirichlet and Neumann boundary conditions, respectively, such that
$\G=\overline{\G_D}\cup\overline{\G_N},$
and
$\G_D\cap\G_N=\emptyset$.
We further assume that $\G_D$ has positive surface measure.

Consider the problem of finding 
a scalar field
$u: \Om \rightarrow \mathbb{R}$
(e.g., a concentration or temperature) 
satisfying
\begin{equation}\label{eq:strong_scalar}
	\begin{aligned}
		-\nabla
        \cdot
        \left(
        \diftensor
        \left(
        \mathbf{x}
        \right)
        \nabla u
        \right)
        +
        \zeta
        \left(
        \mathbf{x}
        \right)
        u&=q &&\text{in }\Om,\\
		u&=\gDirich &&\text{on }\G_D,\\
        -\left(\diftensor\nabla u\right)\cdot\mathbf{n}
        &=\fluxN &&\text{on }\G_N.
	\end{aligned}
\end{equation}
Here, $\diftensor:\Om\to\R^{d\times d}$ 
denotes the diffusion tensor, $\zeta$ 
the reaction coefficient, $q$ 
the source term, $\gDirich$ is the 
prescribed Dirichlet boundary value, and $\fluxN$ the prescribed outward normal flux. 
The vector $\mathbf{n}$ denotes the outward unit normal to $\G$. We assume
\begin{equation}
    q\in\Ld,\qquad
    \gDirich\in H^{1/2}(\G),\qquad
    \fluxN \in H^{-1/2}(\G_N),
\end{equation}
and define
\begin{equation}
V_g:=\{v\in\Ho:\gamma\,v=\gDirich\text{ on }\G_D \},
\end{equation}
where $\gamma$ denotes the trace operator. 
The corresponding test space is $V_0$,
obtained by setting $\gDirich=0$.
Throughout this work, $\norm{\cdot}$ without subscript denotes the Euclidean norm  for vectors and the Frobenius norm  for second-order tensors.

\subsubsection{Variational formulation and well-posedness}

The variational formulation of \eqref{eq:strong_scalar} reads: find $u \in V_g$ such that
\begin{equation}
\int_\Om \diftensor\,\nabla u\cdot\nabla v\,\mathrm{d}\Om
+\int_\Om \zeta u v\,\mathrm{d}\Om
=\int_\Om q v\,\mathrm{d}\Om
-\int_{\G_N} \fluxN v\,\mathrm{d}\G
\qquad\forall v\in V_0. \label{eq:varpform_scalar_classic}
\end{equation}
Assume the following:
\begin{enumerate}[label=(H\arabic*), ref=H\arabic*]
    \item \label{AssumpH1}
    $\diftensor\in[L^\infty(\Om)]^{d\times d}$ and $\zeta\in L^\infty(\Om)$.
	\item \label{AssumpH2}
    There exists $\ellipbound>0$ such that
	\begin{equation}\label{eq:ellipticity}
		\transp{\bm{\xi}}\diftensor\left(\mathbf{x}\right)\bm{\xi}\geq \ellipbound \norm{\bm{\xi}}^2
		\quad\forall\bm{\xi}\in\R^d,\quad\text{a.e. in }\Om.
	\end{equation}
	\item \label{AssumpH3}
    $\zeta(\mathbf{x})\geq0$ for a.e. $\mathbf{x}\in\Om$.
\end{enumerate}
Under these assumptions, for every $q\in\Ld$, $g_D\in H^{1/2}\left(\G\right)$, and $\fluxN \in H^{-1/2}(\G_N)$, there exists a unique weak solution $u\in V_g$ satisfying \eqref{eq:varpform_scalar_classic}. 
Moreover,
	\begin{equation}\label{eq:stability}
		\norm{u}_{\Ho}\leq C\left(\norm{q}_{\Ld}+\norm{\gDirich}_{H^{1/2}\left(\G\right)}
       +\norm{\fluxN}_{H^{-1/2}(\G_N)}
        \right),
	\end{equation}
where $C$ depends on the domain, 
the boundary partition, the ellipticity constant, and the coefficient bounds, 
but is independent of $q$, $\gDirich$, and $\fluxN$.
This result follows from the Poincaré inequality, the Lax--Milgram theorem, and the trace theorem (see e.g. \cite{Brezis2011,Brenner2008}).

\subsubsection{Thermodynamic admissibility condition}

For the physical processes considered here, 
we adopt a thermodynamic admissibility condition involving the flux $\sP$ and its conjugate variable $\eP=\nabla u$, expressed as
\begin{equation}
\sP\cdot\eP\leq0 \quad\text{a.e. in }\Om.
\label{eq:thermo}
\end{equation}
In the context of heat conduction, this
inequality ensures that the heat flux has a nonpositive component along the temperature gradient, consistent with heat transfer from higher to lower temperatures.
In the classical formulation, the constitutive relation $\sP=-\diftensor\nabla u$ automatically satisfies
this condition. Indeed, using the uniform ellipticity assumption (\ref{AssumpH2}), we obtain
\begin{equation}
\begin{aligned}
\sP\cdot\eP
&=-\left(\diftensor \nabla u\right)\cdot\nabla u =-\transp{\nabla u} \diftensor \nabla u \leq - \ellipbound\norm{\nabla u}^2\leq0.
\end{aligned}
\end{equation}
Thus, the thermodynamic admissibility condition is automatically satisfied by the classical constitutive model and does not require the explicit enforcement of an additional constraint.

\subsection{The vector case: Linear elasticity}

Let $d\in\{2,3\}$ and consider the unknown displacement field $\uu:\Om\to\R^d$.
The infinitesimal strain and Cauchy stress tensors are defined, respectively, as
\begin{equation}
	\eps\left(\uu\right)=\frac{1}{2}
    \left(\nabla\uu+\transp{\nabla\uu}\right),
    \qquad
    \sig(\uu)=
    2\lamemu\left(\mathbf{x}\right)\eps\left(\uu\right)
    +\lamelambda\left(\mathbf{x}\right)\div{\uu}\eye.
\end{equation}
Here, $\lamelambda,\lamemu$ are the Lam\'e parameters.
Given a body force $\ff$, a prescribed displacement $\gdata$ and a prescribed traction $\mathbf{t}$, the equilibrium problem reads
\begin{equation}\label{eq:strong_elasticity}
	\begin{aligned}
			-\nabla \cdot \sig(\uu)&=\ff &&\text{in }\Om,\\
			\uu &=\gdata &&\text{on }\G_D,\\
        \sig(\uu)\,\mathbf{n}&=\mathbf{t}
        &&\text{on }\G_N.
	\end{aligned}
\end{equation}
We assume
\begin{equation}
\label{eq:assumptions_elasticity}
\begin{aligned}
    &\lamelambda,\lamemu\in L^\infty(\Om),\\
    &\lamemu(\mathbf{x})\ge\shearbound>0,
    \qquad
    \lamelambda(\mathbf{x})
    +\frac{2}{d}\lamemu(\mathbf{x})
    \ge\bulkbound>0,
    \quad\text{a.e. in }\Om,
\end{aligned}
\end{equation}
and $\ff\in[L^2(\Om)]^d$, $\gdata\in[H^{1/2}(\Gamma)]^d$ and $\mathbf{t}\in[H^{-1/2}(\G_N)]^d$.

\subsubsection{Variational formulation and well-posedness}

Define the trial space
\begin{equation}
    \boldsymbol V_{\gdata}:=
    \left\{
    \vv\in[\Ho]^d:
    \gamma\vv=\gdata\text{ on }\G_D
    \right\},
\end{equation}
and let $\boldsymbol V_0$ denote the corresponding
test space, obtained by setting $\gdata=\mathbf{0}$.
The variational formulation of \eqref{eq:strong_elasticity}
reads: find $\uu\in\boldsymbol V_{\gdata}$ such that
\begin{equation}\label{eq:weak_elas_classical}
    \int_\Om
    \sig(\uu):\eps(\vv)\,
    \mathrm{d}\Om
    =
    \int_\Om
    \ff\cdot\vv\,
    \mathrm{d}\Om
    +
    \int_{\G_N}
    \mathbf{t}\cdot\vv\,
    \mathrm{d}\G
    \qquad
    \forall\vv\in\boldsymbol V_0.
\end{equation}
Under the stated assumptions,
there exists a unique weak solution $\uu\in \boldsymbol V_{\gdata}$
satisfying \eqref{eq:weak_elas_classical}. Moreover,
\begin{equation}\label{eq:stability_elasticity}
    \norm{\uu}_{H^1(\Om)}
    \leq C\left(
        \norm{\ff}_{L^2(\Om)}
        +
        \norm{\gdata}_{H^{1/2}(\G)}
        +
        \norm{\mathbf{t}}_{H^{-1/2}(\G_N)}
    \right),
\end{equation}
where $C>0$ depends on the domain, the boundary partition, and the elastic coefficient bounds, but is independent of $\ff$, $\gdata$, and $\mathbf{t}$.
This result follows from Korn's inequality, the Lax--Milgram theorem and the trace theorem (see \cite{Ciarlet2002}).

\subsubsection{Mechanical admissibility condition}
\label{sec:mesh_adm_cond}

For the classical linear elastic material model considered here, the constitutive assumptions ensure the positive definiteness of the elasticity tensor. Consequently, the stress and strain fields satisfy
\begin{equation}
\begin{aligned}
\sig:\eps
&=2\lamemu\norm{\eps}^2
+\lamelambda {\left(\trace{\eps} \right)}^2\\
&=2\lamemu\norm{\dev{\eps}}^2
+\left(\lamelambda+\frac{2\lamemu}{d}\right)
{\left(\trace{\eps}\right)}^2
\geq0,
\end{aligned}
\label{eq:elastic_stability}
\end{equation}
where $\dev{\eps}$ denotes the deviatoric strain tensor, and the inequality follows from the assumptions on the Lam\'e parameters.

In the data-driven framework discussed next, stresses and strains are treated as independent constitutive variables, without an explicit constitutive relation linking them. Consequently, the nonnegativity of their contraction is not automatically guaranteed. Therefore, we impose $\sig:\eps\geq0$ as a mechanical admissibility condition to exclude stress-strain pairs incompatible with the positive-definite linear elastic model considered here. However, satisfying this condition alone does not guarantee the existence of a positive-definite constitutive relation consistent with the data.

\begin{remark}
The mechanical admissibility condition \eqref{eq:elastic_stability} should not be interpreted as a general criterion for thermodynamic consistency. For isothermal processes under small strains, the mechanical form of the Clausius-Duhem inequality reads
\begin{equation}
\sig:\dot{\eps}-\dot{\psi}\geq0,
\end{equation}
where $\psi$ denotes the Helmholtz free energy density per unit reference volume and the dot denotes differentiation with respect to time of an evolution process.

For classical linear elasticity, the relation $\sig=\partial\psi/\partial\eps$ ensures that this inequality is satisfied as an equality, corresponding to zero mechanical dissipation. In contrast, the nonnegativity of $\sig:\eps$ follows from the positive definiteness of the elasticity tensor. Thus, although both properties hold for the classical model, the mechanical admissibility condition alone does not guarantee thermodynamic consistency, since it provides no information about the evolution of the free energy.
\end{remark}

\section{Data-Driven Computational Mechanics}

\begin{figure}[H]
\begin{center}
	\def\svgwidth{\textwidth}
	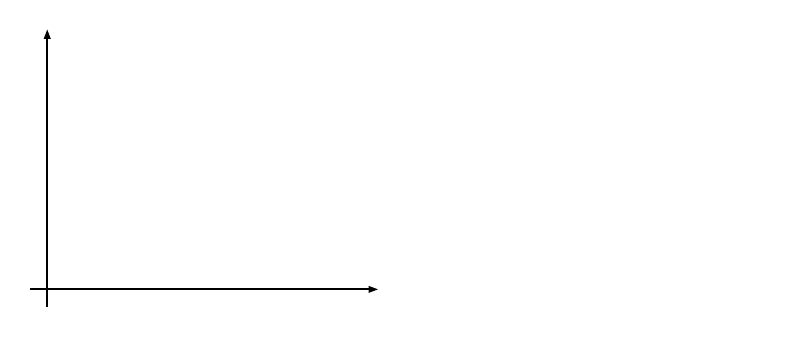
	\caption{Schematic illustration of the spatial assignment of constitutive data in DDCM. Each assigned data pair $(\mathfrak{e}_n,\mathfrak{s}_n)$ is associated with a subregion $\Omega_n$, identified by the corresponding color.}
	\label{fig:ddcm_motiv}
    \end{center}
\end{figure}

We consider the Data-Driven Computational Mechanics (DDCM) framework introduced in \cite{Kirchdoerfer2016} and apply it to the two model problems presented in  Section~\ref{sec:classical}. For clarity, we first develop the formulation for the scalar diffusion-reaction problem and subsequently extend it to linear elasticity.
We begin by introducing the main ingredients of DDCM, illustrated schematically in Figure \ref{fig:ddcm_motiv}.
We denote the physical variables by the triplet $(\uP,\eP,\sP)$, where $\uP$ is the scalar primary field, $\eP$ its gradient, and $\sP$ the associated flux.
Unlike the classical formulation, DDCM does not require an explicit constitutive relation between $\eP$ and $\sP$.
Instead, constitutive information is provided by a finite dataset
\begin{equation}
    \mathfrak{D} =
    \left\{
    \left(\mathfrak{e}_n,\mathfrak{s}_n\right)
    \right\}_{n=1}^{\Ndata},
\end{equation}
whose pairs are assumed to represent samples, possibly affected by measurement noise, of an underlying constitutive response whose local or global representation is unknown.
From this dataset, two spatially distributed fields $(\etP,\stP)$ are constructed by assigning selected data pairs to different regions of the computational domain. 
These fields are typically represented as piecewise constant functions of the form
\begin{equation}
(\etP,\stP)(\mathbf{x})
=
\sum_{n\in\mathcal{N}_a}
\chi_{\Omega_n}(\mathbf{x})
\left(\mathfrak{e}_n,\mathfrak{s}_n\right),
\end{equation}
where $\mathcal{N}_a\subseteq\{1,\ldots,\Ndata\}$ denotes the set of indices associated with the selected data pairs and 
$P_a(\Omega)= \{\Omega_n\}_{n\in\mathcal{N}_a}$ is a partition of $\Omega$, with each subregion $\Omega_n$ associated with the pair $(\mathfrak{e}_n,\mathfrak{s}_n)$. The function $\chi_{\Omega_n}:\Omega\to\{0,1\}$
is the characteristic function of $\Omega_n$, given by
\begin{equation}
\chi_{\Omega_n}(\mathbf{x})=
\begin{cases}
1, & \mathbf{x}\in\Omega_n,\\
0, & \mathbf{x}\notin\Omega_n.
\end{cases}
\end{equation}
The data-driven problem seeks a physically admissible state $(\uP, \eP, \sP)$ and a data assignment that minimizes the discrepancy between the physical and the assigned data fields. This discrepancy can be measured by the weighted $L^2$ cost functional
\begin{equation}
J(\eP,\sP) =
\frac{1}{2}\|\eP-\etP\|^2_{L^2(\Omega)}
+\frac{\costweight}{2}\|\sP-\stP\|^2_{L^2(\Omega)},
\label{eq:cost}
\end{equation}
where $\costweight>0$ is a prescribed weighting parameter that balances the contributions of the two fields. 
Although a quadratic cost functional is adopted throughout this work, alternative proximity measures could also be considered.

For the scalar problem, physical admissibility requires the balance and compatibility equations given, respectively, by
\begin{align}
\nabla\cdot\sP+\zeta\uP-q &= 0
\quad\text{in }\Om,
\label{eq:balance}\\
\eP-\nabla\uP &= 0
\quad\text{in }\Om,
\label{eq:compat}
\end{align}
supplemented by the boundary conditions introduced in \eqref{eq:strong_scalar}:
\begin{equation}
    \uP=\gDirich\quad\text{on }\G_D,
    \qquad
    \sP\cdot\mathbf{n}=\fluxN
    \quad\text{on }\G_N.
\end{equation}

The simultaneous determination of the physical fields and the spatial assignment of constitutive data leads to a discrete-continuous optimization problem. Considering $\uP\in V_g$ and
$\eP,\sP \in [L^2(\Om)]^d$, the problem can be
formulated as
\begin{equation}
\begin{aligned}
\min_{\substack{
    \uP,\eP,\sP\\
    \mathcal{N}_a,P_a
}}
\quad & J(\eP,\sP)\\
\text{s.t.}\quad
&
\begin{cases}
-(\sP,\nabla v)_\Om
+(\zeta\uP-q,v)_\Om
+(\fluxN,v)_{\G_N}=0,
&\forall v\in V_0,\\
(\eP-\nabla\uP,\muP)_\Om=0,
&\forall \muP\in[L^2(\Om)]^d.
\end{cases}
\end{aligned}
\label{eq:op}
\end{equation}
Here, $(\cdot,\cdot)_\Om$ denotes the standard
$L^2$ inner product over $\Om$ and $(\cdot,\cdot)_{\G_N}$ the duality between $H^{-1/2}(\G_N)$ and $H^{1/2}(\G_N)$. The first constraint enforces
the balance equation \eqref{eq:balance}
in weak form, incorporating the prescribed
Neumann boundary condition, while the second
enforces the compatibility equation
\eqref{eq:compat}. The dependence of the
cost functional on $\mathcal{N}_a$ and $P_a$
is implicit through the assigned data fields
$(\etP,\stP)$.

We incorporate the balance and compatibility constraints into the objective functional by introducing the Lagrange multipliers $\lP\in V_0$ and $\mP\in[L^2(\Omega)]^d$, respectively. The resulting Lagrangian is given by
\begin{equation}
\mathcal{L}
=
J(\eP,\sP)
+
\Phi((\lP,\mP),(\uP,\eP,\sP);q, \fluxN,\Om),
\label{eq:lagrangian}
\end{equation}
where
\begin{equation}
\begin{aligned}
\Phi((\lP,\mP),(\uP,\eP,\sP);q, \fluxN,\Om) &=
-(\sP,\nabla\lP)_\Om
+(\zeta\uP-q,\lP)_\Om\\
&\quad
+(\fluxN,\lP)_{\G_N}
+(\eP-\nabla\uP,\mP)_\Om.
\end{aligned}
\end{equation}
The Lagrange multipliers enforce the balance and compatibility constraints through the corresponding stationarity conditions. Consequently, the constrained optimization problem \eqref{eq:op} can be equivalently expressed in the following inf-sup form, which constitutes a Discrete-Continuous NonLinear Optimization Problem (DCNLP):
\begin{equation}
\inf_{\substack{
    \uP,\eP,\sP\\
    \mathcal{N}_a,P_a
}}
\sup_{\substack{
    \lP, \mP
}}
\left\{
J(\eP,\sP)
+
\Phi((\lP,\mP),(\uP,\eP,\sP);q, \fluxN,\Om)
\right\}.
\label{eq:dcnlp}
\end{equation}

\subsection{Optimization subproblem with thermodynamic admissibility}

Following \cite{Bazon2026a,Codina2026}, we assume henceforth that the data fields $(\etP,\stP)$ are prescribed, meaning that the domain partition $P_a(\Om)$ and the set of assigned data indices $\mathcal{N}_a$ are fixed. Consequently, the data fields enter the optimization problem as given data quantities, similarly to the source term. Fixing the data fields reduces the original discrete-continuous optimization problem to a continuous optimization subproblem. In the numerical experiments presented later, these fields are constructed by using analytical expressions, or by solving a classical boundary value problem on a coarse mesh, assuming a prescribed constitutive law. 
The resulting gradient and flux fields are then sampled, perturbed with random noise, and assigned to the elements of the DDCM mesh according to geometrical proximity.

Unlike the classical constitutive model, the DDCM formulation does not automatically ensure the thermodynamic admissibility condition \eqref{eq:thermo}. Indeed, the balance and compatibility equations alone do not impose any restriction on the sign of $\sP\cdot\eP$. We therefore incorporate
\begin{equation}
    \sP\cdot\eP\leq0
    \quad\text{a.e. in }\Om
\end{equation}
as an additional constraint on the physical fields.
This constraint was not considered in the previous works \cite{Bazon2026a,Codina2026} and the development of numerical strategies for its enforcement constitutes the main focus of the present article. To formulate the constrained subproblem, we introduce the spaces
\begin{equation}
\begin{aligned}
    U:=V_g,\quad L:=V_0, \quad
    E=S=M:=[L^2(\Om)]^d, \quad
    N:=L^\infty(\Om),
\end{aligned}
\end{equation}
and define the product spaces
\begin{equation}
    X:=U\times E\times S,
    \qquad
    Y:=L\times M.
\end{equation}
Let $x=(\uP,\eP,\sP)\in X$ and $y=(\lP,\mP)\in Y$. The fixed-data optimization subproblem, supplemented with the thermodynamic admissibility condition, reads
\begin{equation}
\begin{aligned}
\inf_{x\in X}\sup_{y\in Y}
\quad&
\left\{
J(\eP,\sP)
+\Phi(y,x;q,\fluxN,\Om)
\right\}\\
\text{s.t.}\quad&
\sP\cdot\eP\leq0
\quad\text{a.e. in }\Om.
\end{aligned}
\label{eq:infsup}
\end{equation}
The additional pointwise constraint makes the
fixed-data optimization problem nonconvex. To incorporate the pointwise thermodynamic dissipation inequality $\sP \cdot \eP \le 0$ into the continuous Data-Driven optimization problem, we consider a dual formulation based on Lagrange multipliers. Defining the non-negative multiplier cone $L_+^\infty(\Omega) = \{ \phi \in L^\infty(\Omega) : \phi \ge 0 \text{ a.e. in } \Omega \}$, the standard saddle-point functional reads
\begin{equation*}
\mathcal{L}(\uP, \eP, \sP; \lP, \mP, \phi) = J(\eP, \sP) + \Phi((\lP, \mP), (\uP, \eP, \sP); q, \fluxN, \Omega) + \int_{\Omega} \phi \, \sP \cdot \eP \, {\rm d}x.
\end{equation*}
If a saddle point $(x_*, y_*, \phi_*)$ of this Lagrangian exists, where $x_* = (\uP_*, \eP_*, \sP_*)$ satisfies the physical field requirements and $\phi_* \in L_+^\infty(\Omega)$, the primal field $x_*$ necessarily solves the thermodynamically constrained Data-Driven problem, and the multiplier $\phi_*$ enforces the classical Karush--Kuhn--Tucker (KKT) complementarity conditions pointwise:
\begin{equation}
-\sP\cdot\eP\geq 0,\qquad
\nuP\geq 0,\qquad
\nuP(\sP\cdot\eP)=0
\quad\text{a.e. in }\Omega,
\label{eq:complem_scalar}
\end{equation}
which express primal feasibility, dual feasibility and complementarity, respectively. 
To see this connection, consider the saddle-point inequality with respect to the multiplier field for any competitor $\phi \in L_+^\infty(\Omega)$:
\begin{equation*}
\mathcal{L}(x_*, y_*, \phi) \le \mathcal{L}(x_*, y_*, \phi_*) \quad \forall \phi \in L_+^\infty(\Omega).
\end{equation*}
Testing this inequality with scaled multipliers of the form $\phi = t \psi$ for $t > 0$ and arbitrary $\psi \in L_+^\infty(\Omega)$ yields $t \int_{\Omega} \psi \, \sP_* \cdot \eP_* \, {\rm d}x \le \int_{\Omega} \phi_* \, \sP_* \cdot \eP_* \, {\rm d}x$. Taking the limit as $t \to \infty$ requires that $\int_{\Omega} \psi \, \sP_* \cdot \eP_* \, {\rm d}x \le 0$ for all $\psi \in L_+^\infty(\Omega)$, which establishes primal feasibility $\sP_* \cdot \eP_* \le 0$ almost everywhere in $\Omega$. Furthermore, evaluating the saddle-point inequality at $\phi = 0$ and $\phi = 2\phi_*$ forces the integral of the product to vanish exactly, $\int_{\Omega} \phi_* \, \sP_* \cdot \eP_* \, {\rm d}x = 0$. Combined with the non-negativity of $\phi_*$ and the non-positivity of $\sP_* \cdot \eP_*$, this implies the pointwise complementarity condition $\phi_* (\sP_* \cdot \eP_*) = 0$ almost everywhere. Consequently, for any thermodynamically admissible state $x = (u, \eP, \sP)$, the multiplier contribution satisfies $\int_{\Omega} \phi_* \, \sP \cdot \eP \, {\rm d}x \le 0$. The right-hand side of the saddle-point inequality $\mathcal{L}(x_*, y_*, \phi_*) \le \mathcal{L}(x, y, \phi_*)$ then reduces directly to $J(\eP_*, \sP_*) \le J(\eP, \sP)$, confirming that the primal solution $x_*$ minimizes the discrepancy functional $J(\eP, \sP)$ over the entire set of physically and thermodynamically admissible states.

Despite this clear connection, the existence of such a Lagrange multiplier is not guaranteed mathematically. The thermodynamic constraint $-\sP \cdot \eP \ge 0$ is non-convex and the space $L_+^\infty(\Omega)$ is neither bounded nor compact in the strong topology. While sequences of primal fields can be shown to possess weak limits satisfying the differential field equations, their corresponding multiplier sequences may escape to infinity or concentrate, reflecting the technical challenges associated with establishing full saddle-point existence in continuous settings.

The associated optimality system consists of the stationarity equations with respect to the primal and equality-constraint multiplier fields, together with the thermodynamic admissibility and complementarity conditions given in \eqref{eq:complem_scalar}.
Assuming that suitable Lagrange multipliers exist,
taking variations of the extended Lagrangian with respect to the primal variables $(\uP,\eP,\sP)$ and the equality-constraint multipliers $(\lP,\mP)$ yields the following stationarity conditions in weak form:
\begin{subequations}\label{eq:opt}
\begin{align}
\ip{\zeta\lP}{\delta\uP}
-\ip{\mP}{\nabla\delta\uP}
&=0
&&\forall\,\delta\uP\in V_0,\\
\ip{\eP+\mP+\nuP\sP}{\delta\eP}
&=\ip{\etP}{\delta\eP}
&&\forall\,\delta\eP\in E,\\
\ip{\costweight\sP-\nabla\lP+\nuP\eP}
{\delta\sP}
&=\costweight\ip{\stP}{\delta\sP}
&&\forall\,\delta\sP\in S,\\
\ip{\zeta\uP-q}{\delta\lP}
-\ip{\sP}{\nabla\delta\lP}
+(\fluxN,\delta\lP)_{\G_N}
&=0
&&\forall\,\delta\lP\in L,\\
\ip{\eP-\nabla\uP}{\delta\mP}
&=0
&&\forall\,\delta\mP\in M.
\end{align}
\end{subequations}
Note that the term $\ip{\nuP\sP}{\delta\eP}$ in the second equation needs to be understood as the duality between $\nuP$ and $\sP\cdot\delta\eP$ and likewise for the term $\ip{\nuP\eP}{\delta\sP}$ in the third equation. 
An important feature of this system is that the thermodynamic multiplier $\nuP$ introduces additional coupling between the gradient and flux fields through the terms $\nuP\sP$ and $\nuP\eP$. 
Consequently, unlike the unconstrained formulation, the optimality system remains coupled even in the absence of the reaction term ($\zeta=0$).
Assuming sufficient regularity of the unknown fields, the optimality conditions can also be expressed in strong form as
\begin{subequations}\label{eq:strong}
\begin{align}
\zeta\lP+\nabla\cdot\mP&=0,
\label{eq:strong-divmu}\\
\eP+\mP+\nuP\sP&=\etP,
\label{eq:strong-e}\\
\costweight\sP-\nabla\lP+\nuP\eP
&=\costweight\stP,
\label{eq:strong-s}\\
\nabla\cdot\sP+\zeta\uP&=q,
\label{eq:strong-divs}\\
\eP-\nabla\uP&=0.
\label{eq:strong-compat}
\end{align}
\end{subequations}
These equations hold in $\Om$ and are
supplemented by the boundary conditions
\begin{equation}
\begin{aligned}
\uP=\gDirich,\qquad \lP=0
&\quad\text{on }\G_D,\\
\sP\cdot\mathbf{n}=\fluxN,\qquad
\mP\cdot\mathbf{n}=0
&\quad\text{on }\G_N.
\end{aligned}
\label{eq:strong_bc_ddcm}
\end{equation}
The system must also satisfy the thermodynamic
admissibility and complementarity conditions
\eqref{eq:complem_scalar}.

We aim to develop and assess effective numerical strategies for enforcing the thermodynamic complementarity conditions. 
To this end, the optimality system \eqref{eq:strong} must be supplemented with a suitable treatment of the additional unknown $\nuP$, ensuring that the inequality and complementarity conditions are satisfied. 
In the following section, we introduce two iterative strategies designed for this purpose. 
These developments also constitute an important step toward the numerical solution of the full discrete-continuous DDCM optimization problem \eqref{eq:dcnlp}, which is the subject of ongoing research.

Although the existence of a continuous Lagrange multiplier $\phi \in L^\infty(\Omega)$ is not guaranteed in general due to the unboundedness and non-compactness of the continuous multiplier space, existence is restored upon finite element discretization. Because the discrete spaces are finite-dimensional, the discrete optimality system constitutes a finite-dimensional nonlinear complementarity problem (NCP) for which discrete multipliers always exist, at least locally. However, a key theoretical question that remains open is whether these discrete Lagrange multipliers $\phi_h$ remain bounded and converge in a suitable topology to a well-defined limit as the mesh parameter $h \to 0$. Assessing this convergence behavior under mesh refinement and comparing solver performance for the resulting discrete system constitute the main focus of the computational strategies presented next.
\section{Numerical strategies to impose the complementarity conditions}

In this section, we introduce two numerical strategies for enforcing the  complementarity conditions associated with the thermodynamic admissibility: a Newton–Uzawa scheme and a semismooth Newton method implemented through a Primal-Dual Active-Set (PDAS) strategy. We first describe the finite element spaces adopted for the discretization and then present the formulation and implementation of both iterative schemes.

\subsection{Galerkin finite element discretization}

Let $\mathcal{T}_h$ denote a conforming, shape-regular finite element partition of the computational domain, such that
\begin{equation}
\mathcal{T}_h=\{K_i\}_{i=1}^{\Nelem},
\qquad
\overline{\Om}
=\bigcup_{i=1}^{\Nelem}\overline{K}_i,
\end{equation}
where $\Nelem$ is the number of elements and $h$ denotes the characteristic mesh size.

We introduce the following finite element spaces associated with $\mathcal{T}_h$:
\begin{equation}
\begin{aligned}
\CG_k(\mathcal{T}_h)
&:=
\left\{
v_h\in C^0(\Om):
v_h|_K\in\mathbb{P}_k(K),
\ \forall K\in\mathcal{T}_h
\right\}
\subset H^1(\Om),\\
\DG_k(\mathcal{T}_h)
&:=
\left\{
v_h\in L^2(\Om):
v_h|_K\in\mathbb{P}_k(K),
\ \forall K\in\mathcal{T}_h
\right\}
\subset L^2(\Om).
\end{aligned}
\end{equation}
Here, $\mathbb{P}_k$ denotes the space of polynomials of total degree at most $k$ on the element $K$. The former corresponds to continuous piecewise polynomial functions, whereas the latter allows discontinuities across interelement boundaries.
In this work we restrict ourselves to the simplest and most natural choice of finite element
spaces for this problem, which is
\begin{equation}
\begin{aligned}
\uP_h,\lP_h
&\in\CG_1,\\
\eP_h,\sP_h,\mP_h
&\in [\DG_0]^{d},\\
\nuP_h&\in\DG_0.
\end{aligned}
\label{eq:femspaces_scalar}
\end{equation}
This choice satisfies the fundamental inclusion
$$
\nabla[\CG_1]
\subset[\DG_0]^{d}.
$$
It is worth noting that the well-posedness of the standard Galerkin discretization, in the absence of the additional terms arising from the thermodynamic complementarity constraint, was established in \cite{Bazon2026a}. Although the choice $\phiPh \in \DG_0$ is natural for the Lagrange multiplier associated with the thermodynamic constraint, the well-posedness of the resulting augmented nonlinear system remains to be established.

The interpolation just described corresponds to the simplest choice that is intrinsically inf-sup stable in the primal setting; however, alternative finite element discretizations are equally viable provided appropriate stabilization techniques are employed. To this end, \cite{Codina2026} systematically analyzed the finite element approximation of the reaction-diffusion PDE-constrained optimization problem within the Variational MultiScale (VMS) framework. Their main findings demonstrate that both the primal and dual formulations can be rendered inf-sup stable and well-posed for arbitrary continuous finite element spaces using either Algebraic Sub-Grid Scale (ASGS) or Orthogonal Sub-Grid Scale (OSGS) stabilization. They proved that one can transition seamlessly between the discrete primal and dual formulations solely by adjusting the design of the stabilization parameters, while retaining identical element-level residuals. It is not the purpose of this paper to analyze different finite element interpolations, but rather to restrict ourselves to the simplest choice and concentrate on the imposition of the thermodynamic consistency constraint.

In what follows, we omit the subscript $h$ for notational simplicity. Unless otherwise stated, all functions are understood to be discrete, with their representations interpreted as elementwise or nodal arrays, as appropriate. For simplicity of exposition, we restrict our attention to the case $\Gamma_N = \emptyset$.

\subsection{Newton–Uzawa scheme}

The Newton–Uzawa scheme employs two nested iterative loops to decouple the solution of the five-field optimality system, involving the unknowns $(\uP,\eP,\sP,\lP,\mP)$, from the update of the Lagrange multiplier $\nuP$ associated with the thermodynamic constraint.
The outer Newton iterations are indexed by $k=0,1,\dots$, while the inner Uzawa iterations are indexed by $j=0,1,\dots$~. Given the solution at the previous Newton iteration, $(\uP,\eP,\sP,\lP,\mP,\nuP)^k$, we seek the fields at the new iteration level $(k+1,j)$. The inner iterations are initialized by setting $\nuP^{(k+1,0)}=\nuP^k$.
At each inner iteration, the five-field system is solved using a linearization of the nonlinear coupling terms, with the multiplier evaluated at the preceding Uzawa iteration. The resulting variational problem reads
\begin{subequations}\label{eq:opt_augm_NU}
\begin{align}
\ip{\zeta\lP^{(k+1,j)}}{\delta\uP}
-\ip{\mP^{(k+1,j)}}{\nabla\delta\uP}
&=0
&&\forall\,\delta\uP\in U,
\label{eq:divmuf_finNU}\\
\ip{\eP^{(k+1,j)}+\mP^{(k+1,j)}
+(\nuP\sP)_{\mathrm{lin}}}{\delta\eP}
&=\ip{\etP}{\delta\eP}
&&\forall\,\delta\eP\in E,
\label{eq:e_finNU}\\
\ip{\costweight\sP^{(k+1,j)}-\nabla\lP^{(k+1,j)}
+(\nuP\eP)_{\mathrm{lin}}}{\delta\sP}
&=\costweight\ip{\stP}{\delta\sP}
&&\forall\,\delta\sP\in S,
\label{eq:s_finNU}\\
\ip{\zeta\uP^{(k+1,j)}}{\delta\lP}
-\ip{\sP^{(k+1,j)}}{\nabla\delta\lP}
&=\ip{q}{\delta\lP}
&&\forall\,\delta\lP\in L,
\label{eq:divs_finNU}\\
\ip{\eP^{(k+1,j)}-\nabla\uP^{(k+1,j)}}{\delta\mP}
&=0
&&\forall\,\delta\mP\in M.
\label{eq:compat_finNU}
\end{align}
\end{subequations}
The nonlinear coupling terms are linearized about the previous outer Newton iterate. In particular, a first-order Taylor expansion of the product $\nuP\sP$ gives
\begin{equation*}
\nuP\sP
\approx
\nuP^k\sP^k
+\nuP^k(\sP^{k+1}-\sP^k)
+\sP^k(\nuP^{k+1}-\nuP^k),
\end{equation*}
with an analogous expression for $\nuP\eP$.
Within the inner Uzawa loop, the multiplier at the new Newton iteration is approximated by its value from the preceding Uzawa iteration. This leads to the following linearized coupling terms:
\begin{align}
(\nuP\sP)_{\mathrm{lin}}
&=
\nuP^k\sP^{(k+1,j)}
+\nuP^{(k+1,j-1)}\sP^k
-\nuP^k\sP^k,
\\
(\nuP\eP)_{\mathrm{lin}}
&=
\nuP^k\eP^{(k+1,j)}
+\nuP^{(k+1,j-1)}\eP^k
-\nuP^k\eP^k.
\end{align}
Since $\nuP^{(k+1,j-1)}$ is known from the previous Uzawa iteration, the resulting five-field system is linear in the unknowns at iteration $(k+1,j)$. Once $(\uP,\eP,\sP,\lP,\mP)^{(k+1,j)}$ has been computed, the multiplier is updated through the projected Uzawa step
\begin{equation}
\nuP^{(k+1,j)}
=
\max\left\{
0,\,
\nuP^{(k+1,j-1)}
+\rho\,
\sP^{(k+1,j)}\cdot\eP^{(k+1,j)}
\right\},
\label{eq:uzawa_update}
\end{equation}
where $\rho>0$ is the Uzawa step size and the projection onto the nonnegative cone enforces the dual feasibility condition $\nuP\geq0$ and
is understood pointwise or in the corresponding discrete
multiplier space. Notice that, if $\nuP$ is approximated with
elementwise constant functions, a consistent elementwise update is
\begin{equation}
\nuP_K^{(k+1,j)}
=\max\!\left\{0,\,\nuP_K^{(k+1,j-1)}
+\frac{\rho}{|K|}\int_K
\sP^{(k+1,j)}\cdot\eP^{(k+1,j)}\,\mathrm dx\right\},
\qquad K\in\mathcal T_h.\label{eq:uzawa_DG0}
\end{equation}
For elementwise constant primal fields, the averaged and pointwise updates coincide. More generally, equation \eqref{eq:uzawa_DG0} would update the multiplier using the elementwise average of the thermodynamic constraint. 
Finally, introducing the algebraic representation $(x,y,\phi)^k$ of the discrete fields $(\sP,\uP,\eP,\lP,\mP,\nuP)^k$, where $x$ collects the primal variables, $y$ the Lagrange multipliers associated with the balance and compatibility constraints, and $\phi$ the thermodynamic multiplier, the linearized problem can be expressed in the following compact block-matrix form:
\begin{equation}
\begin{bmatrix}
A_{xx}+T_{xx}(\phi^{k}) & A_{xy}\\
A_{yx} & 0
\end{bmatrix}
\begin{bmatrix}
x^{(k+1,j)}\\
y^{(k+1,j)}
\end{bmatrix}
=
\begin{bmatrix}
f_x\\
f_y
\end{bmatrix}
+
\begin{bmatrix}
(x^{k})^{\intercal} C_{xx}\phi^{k}\\
0
\end{bmatrix}
-
\begin{bmatrix}
T_{x\phi}(x^{k})\\
0
\end{bmatrix}
\phi^{(k+1,j-1)}.
\label{eq:newton_uzawa_block}
\end{equation}
Here, the blocks $A_{xx}$, $A_{xy}$ and $A_{yx}$ arise from the standard five-field DDCM optimality system, in the absence of the thermodynamic constraint. The matrix $T_{xx}(\phi^k)$ accounts for the additional coupling between the primal fields induced by the prescribed multiplier $\phi^k$. The operator $T_{x\phi}(x^k)$ represents the coupling between the primal variables and the thermodynamic multiplier, evaluated at the previous Newton iterate. Finally, $C_{xx}$ denotes the discrete operator associated with the quadratic thermodynamic constraint, whose linearization gives rise to the additional terms on the right-hand side.
Notice that the coefficient matrix remains fixed throughout the inner Uzawa iterations, since it depends only on the multiplier $\phi^k$ from the previous outer Newton iteration. Consequently, its factorization can be reused across all inner iterations, with only the right-hand side being updated as $\phi^{(k+1,j-1)}$ changes. This feature can significantly reduce the computational cost of the Newton--Uzawa scheme.

\subsection{Primal-Dual Active Set (PDAS) strategy}
 
The Newton--Uzawa scheme described above relies on a sequential strategy in which the multiplier $\nuP$ is held fixed while the resulting linearized system for $(\uP,\eP,\sP,\lP,\mP)$ is solved. The multiplier is then updated through a projected-gradient step of the form
\begin{equation}
\nuP^{k+1}
=
\max\left\{
0,\,
\nuP^k+\rho\,\sP\cdot\eP
\right\},
\label{eq:uzawa-update}
\end{equation}
where $\rho>0$ is the step-size parameter.
Although this approach proved robust in our numerical experiments, its convergence was often prohibitively slow, particularly as the finite element mesh was refined, limiting its practical applicability. To overcome this limitation, we adopt a Primal-Dual Active-Set (PDAS) strategy, which can be interpreted as a semismooth Newton method for solving nonlinear complementarity problems (NCPs), variational inequalities and constrained optimization problems. Such methods have been successfully employed in various applications, including contact mechanics \cite{Hintermuller2002,Hueber2005,Hueber2008}.
As demonstrated by the numerical results presented later, the proposed PDAS scheme exhibits substantially faster convergence, particularly in the vicinity of the solution, in contrast to the slower convergence observed with the Newton--Uzawa approach.
We begin by introducing the active and inactive sets, defined as
\begin{equation}
\mathcal A
=
\left\{\mathbf{x}\in\Omega:\nuP>0\right\},
\qquad
\mathcal I=\Omega\setminus\mathcal A.
\label{eq:activeinactive}
\end{equation}
The thermodynamic complementarity conditions can be equivalently expressed through the nonlinear complementarity function
\begin{equation}
\nuP-\max\left\{0,\,
\nuP+\rho\,\sP\cdot\eP\right\}=0,
\label{eq:ncp}
\end{equation}
where $\rho>0$ is an algorithmic parameter playing the same role as in the Newton--Uzawa scheme. Since this equation is piecewise smooth, it can be treated using a semismooth Newton method implemented through a primal-dual active-set strategy. At each iteration $k$, we identify the active and inactive sets according to
\begin{equation}
\begin{aligned}
\mathcal A^k
&=
\left\{\mathbf{x}\in\Omega:
\nuP^k+\rho\,(\sP\cdot\eP)^k>0
\right\},\\
\mathcal I^k
&=\Omega\setminus\mathcal A^k.
\end{aligned}
\label{eq:active-set}
\end{equation}
For the resulting partition, the complementarity equation is replaced by the conditions
\begin{equation}
\sP\cdot\eP=0
\quad\text{on }\mathcal A^k,
\qquad
\nuP=0
\quad\text{on }\mathcal I^k.
\label{eq:phieq}
\end{equation}
Thus, the thermodynamic constraint is enforced as an equality on the active set, while the corresponding Lagrange multiplier is set to zero on the inactive set.
For the numerical implementation, we introduce the characteristic function 
$\chi^k_{\mathcal A}:\Omega\to\{0,1\}$, defined by
\begin{equation}
\chi^k_{\mathcal A}(\mathbf{x})
=
\begin{cases}
1, & \mathbf{x}\in\mathcal A^k,\\
0, & \mathbf{x}\in\mathcal I^k.
\end{cases}
\end{equation}
This function represents the active-set partition determined at the previous iteration and remains fixed while solving the corresponding optimality system. A natural finite element choice is $\chi^k_{\mathcal A}\in\DG_0$, which allows the active and inactive regions to be identified and updated independently on each mesh element.
We then augment the optimality system \eqref{eq:opt} with the active-set formulation of the complementarity conditions given in \eqref{eq:phieq}. The resulting algorithm consists of an outer iteration loop, indexed by $k=0,1,\ldots$, in which the active-set characteristic function $\chi_{\mathcal A}$ is updated. At each outer iteration, the active set is held fixed while a Newton method is applied to solve the coupled nonlinear system simultaneously for all six unknown fields. The active set is subsequently updated using the newly computed solution and the procedure is repeated until convergence. More precisely, given the current outer iterate $(\uP,\eP,\sP,\lP,\mP,\nuP)^k$ and the corresponding characteristic function $\chi_{\mathcal A}^k$, determined according to \eqref{eq:active-set}, we seek $(\uP,\eP,\sP,\lP,\mP,\nuP)^{k+1}$ satisfying
\begin{subequations}\label{eq:opt_augm}
\begin{align}
\ip{\zeta\lP^{k+1}}{\delta\uP}
-\ip{\mP^{k+1}}{\nabla\delta\uP}
&=0
&&\forall\,\delta\uP\in U,
\label{eq:divmuf_fin}\\
\ip{\eP^{k+1}+\mP^{k+1}+\nuP^{k+1}\sP^{k+1}}{\delta\eP}
&=\ip{\etP}{\delta\eP}
&&\forall\,\delta\eP\in E,
\label{eq:e_fin}\\
\ip{\costweight\sP^{k+1}-\nabla\lP^{k+1}+\nuP^{k+1}\eP^{k+1}}{\delta\sP}
&=\costweight\ip{\stP}{\delta\sP}
&&\forall\,\delta\sP\in S,
\label{eq:s_fin}\\
\ip{\zeta\uP^{k+1}}{\delta\lP}
-\ip{\sP^{k+1}}{\nabla\delta\lP}
&=\ip{q}{\delta\lP}
&&\forall\,\delta\lP\in L,
\label{eq:divs_fin}\\
\ip{\eP^{k+1}-\nabla\uP^{k+1}}{\delta\mP}
&=0
&&\forall\,\delta\mP\in M,
\label{eq:compat_fin}\\
\ip{
\chi_{\mathcal A}^k
(\sP^{k+1}\cdot\eP^{k+1})
+(1-\chi_{\mathcal A}^k)\nuP^{k+1}
}{\delta\nuP}
&=0
&&\forall\,\delta\nuP\in N.
\label{eq:phi_fin}
\end{align}
\end{subequations}
The additional equation \eqref{eq:phi_fin} incorporates the active/inactive-set partition into the optimality system. On the active set $\mathcal A^k$, it enforces the equality $\sP^{k+1}\cdot\eP^{k+1}=0$, whereas on the inactive set $\mathcal I^k$, it imposes $\nuP^{k+1}=0$. Once the nonlinear system has been solved, the active set is updated using the newly computed fields and the procedure is repeated until the prescribed convergence criterion is satisfied. It is worth emphasizing that the coupling terms $(\nuP\sP,\delta\eP)_\Omega$ and $(\nuP\eP,\delta\sP)_\Omega$ are nonlinear in the combined unknown fields, although they become linear in the primal variables when $\nuP$ is held fixed. This distinction underlies the two numerical strategies considered in this work. While the Newton--Uzawa scheme exploits this structure by lagging the multiplier and solving a linearized five-field system, the PDAS approach retains all six fields as simultaneous unknowns and applies Newton's method directly to the coupled nonlinear residual, with the active-set partition held fixed during each inner solve. 

We now present the algebraic form of \eqref{eq:divmuf_fin}--\eqref{eq:phi_fin}. Let
$$
\solvec^{(k+1,n)}
=
(\uP,\eP,\sP,\lP,\mP,\nuP)^{(k+1,n)}
$$
denote the discrete solution at the $n$th Newton iteration within the $(k+1)$th outer active-set iteration, where the fields are understood in terms of their finite element degrees of freedom. For the Newton update, we compute the increment $\delta \solvec$ by solving the linear system
\begin{equation}
\jacobian(\solvec^{(k+1,n)})\,\delta \solvec
=
-\resvec(\solvec^{(k+1,n)}),
\label{eq:pdas_newton}
\end{equation}
where $\resvec$ denotes the assembled residual vector and $\jacobian$ its Jacobian matrix. The Newton iterations are initialized with the converged solution from the previous outer iteration $\solvec^k$ and updated according to
\begin{equation}
\begin{aligned}
\solvec^{(k+1,0)} &= \solvec^k,\\
\solvec^{(k+1,n+1)} &= \solvec^{(k+1,n)}+\delta \solvec,~~n=0,1,\dots
\end{aligned}
\end{equation}
For a fixed active-set partition, after reordering the thermodynamic multiplier degrees of freedom into active and inactive subsets, the Jacobian takes the block-matrix form
\begin{equation}
\jacobian(\eP,\sP,\nuP)=
\left [
\begin{array}{c|cc}
A(\nuP)
& B_{\mathcal A}(\eP,\sP)
& B_{\mathcal I}(\eP,\sP)\\
\hline
C_{\mathcal A}(\eP,\sP) & 0 & 0\\
0 & 0 & M_{\mathcal I}
\end{array}
\right ]
\quad
\begin{array}{l}
\\[-1.5ex]
\left.\rule{0pt}{4.0ex}\right.\ \text{Active rows}\\
\left.\rule{0pt}{2.5ex}\right.\ \text{Inactive rows}
\end{array}
\label{eq:blockJac}
\end{equation}
where $A(\nuP)$ is the Jacobian block associated with the five-field optimality system \eqref{eq:divmuf_fin}--\eqref{eq:compat_fin}, including the coupling induced by the thermodynamic multiplier. The blocks $B_{\mathcal A}$ and $B_{\mathcal I}$ describe the dependence of the five-field residual on the active and inactive multiplier degrees of freedom, respectively, while $C_{\mathcal A}$ results from linearizing the thermodynamic constraint on the active set. With consistent assembly of the coupling terms, these blocks satisfy
$$
C_{\mathcal A}(\eP,\sP)
=
B_{\mathcal A}(\eP,\sP)^{\intercal}.
$$
Finally, $M_{\mathcal I}$ denotes the multiplier mass matrix restricted to the inactive set. For the adopted piecewise constant approximation of $\nuP$, this matrix is diagonal and can be replaced by the identity through a suitable scaling of the inactive constraint equations.

\subsubsection{Further remarks and implementation aspects of the PDAS scheme} \label{sec:further_comments}

To conclude this section, we discuss two important implementation aspects of the PDAS scheme. The first concerns the initialization strategy. Our numerical experiments indicate that a zero initial guess works well in most cases. However, for more challenging problems, such as the convergence study involving a manufactured solution with a substantial portion of the computational domain belonging to the active set, a warm start may be essential to achieve convergence, particularly on highly refined meshes. To this end, we initialize the PDAS scheme by performing a single Newton iteration of the Newton–Uzawa method, with $10$ inner Uzawa iterations. This computationally inexpensive initialization strategy proved sufficient to achieve convergence and was essential for the first numerical experiment presented in the results section. Alternative initialization strategies, such as multigrid-based approaches or continuation methods, may also prove beneficial in improving the robustness and convergence of the proposed scheme. This would require further investigation.

The second aspect concerns the choice of algebraic solver parameters. The numerical implementation relies on the finite element platform \texttt{Firedrake} \cite{Ham2023}, with the nonlinear and linear systems solved using the \texttt{PETSc} library \cite{Balay2026}. The solver configuration adopted in our numerical experiments is summarized in Table \ref{tab:petsc_options}. For the PDAS scheme, we found that the basic line-search strategy (\texttt{snes\_linesearch\_type: basic}) performed well in most cases. However, for highly refined meshes, switching to a backtracking line search (\texttt{snes\_linesearch\_type: bt}) was necessary to achieve convergence, highlighting the increasingly complex interplay between the inner Newton iterations and the outer active-set updates. In these cases, we observed a deterioration of the quadratic convergence typically associated with Newton's method, particularly during the initial stages of the iterative process. Consequently, some of the initial inner Newton solves reached the prescribed maximum of $50$ iterations without satisfying the specified convergence tolerance.

\begin{table}[htbp]
\centering
\caption{PETSc solver configuration used for the nonlinear system.}
\label{tab:petsc_options}
\begin{tabular}{lll}
\toprule
\textbf{Component} & \textbf{PETSc option} & \textbf{Value} \\
\midrule
\multirow{8}{*}{SNES}
 & \texttt{snes\_type}                & \texttt{newtonls}  \\
 & \texttt{snes\_monitor}             & Enabled \\
 & \texttt{snes\_linesearch\_type}    & \texttt{basic}~~or~~\texttt{bt} \\
 & \texttt{snes\_max\_it}             & $50$ \\
 & \texttt{snes\_rtol}                & $2\,10^{-8}$ \\
 & \texttt{snes\_atol}                & $2\,10^{-10}$ \\
 & \texttt{snes\_linesearch\_maxlambda} & $1.0$ \\
 & \texttt{snes\_linesearch\_max\_it} & $50$ \\
 & \texttt{snes\_force\_iteration}   & \texttt{True} \\
\midrule
Matrix
 & \texttt{mat\_type}                 & \texttt{aij} \\
\midrule
KSP
 & \texttt{ksp\_type}                 & \texttt{preonly} \\
\midrule
PC
 & \texttt{pc\_type}                  & \texttt{lu} \\
 & \texttt{pc\_factor\_mat\_solver\_type} & \texttt{mumps} \\
\midrule
\multirow{2}{*}{MUMPS}
 & \texttt{mat\_mumps\_icntl\_24}     & $1$ \\
 & \texttt{mat\_mumps\_cntl\_3}       & $10^{-12}$ \\
\bottomrule
\end{tabular}
\end{table}

Finally, we present the pseudo-codes in Algorithms \ref{alg:NU} and \ref{alg:pdas} that implement the proposed numerical methods.

\begin{algorithm}[ht!!]
\caption{Iterative method to impose thermodynamic consistency
by a Newton--Uzawa strategy}
\label{alg:NU}

\KwData{%
  data $(\etP,\stP)$, source $q$, parameter $\costweight>0$,
  Uzawa step size $\rho>0$,
  tolerance \texttt{tolViol}$>0$,
  tolerance \texttt{tolUzawa}$>0$,
  maximum Newton iterations $k_{\max}$,
  maximum Uzawa iterations $j_{\max}$%
}
\KwResult{%
  converged solution
  $(\sP_h,\uP_h,\eP_h,\lP_h,\mP_h,\nuP_h)^*$%
}

\BlankLine
Initialize
$(\uP_h,\eP_h,\sP_h,\lP_h,\mP_h,\nuP_h)^0$ \\
$k \leftarrow 0$

\BlankLine
\While{$k < k_{\max}$}{

  \BlankLine
  $\nuP_h^{(k+1,0)} \leftarrow \nuP_h^k$ \\
  $j \leftarrow 1$

  \BlankLine
  \While{$j \leq j_{\max}$}{

    \BlankLine
    \tcp{Solve the linearized five-field system}
    Find
    $(\uP_h,\eP_h,\sP_h,\lP_h,\mP_h)^{(k+1,j)}$
    satisfying \eqref{eq:opt_augm_NU}
    with $\nuP_h^{(k+1,j-1)}$ fixed

    \BlankLine
    \For{each element $K\in\mathcal T_h$}{

      $d_K \leftarrow
      \sP_{h,K}^{(k+1,j)}
      \cdot
      \eP_{h,K}^{(k+1,j)}$

      $\nuP_{h,K}^{(k+1,j)}
      \leftarrow
      \max\left\{
      0,\,
      \nuP_{h,K}^{(k+1,j-1)}
      +\rho\,d_K
      \right\}$ \tcp{Uzawa update}
    }

    \BlankLine
    \If{
      $\|\nuP_h^{(k+1,j)}
      -\nuP_h^{(k+1,j-1)}\|_{L^2(\Omega)}
      \leq \texttt{tolUzawa}$
    }{
      \textbf{break}
    }

    $j \leftarrow j+1$
  }

  \BlankLine
  $(\uP_h,\eP_h,\sP_h,\lP_h,\mP_h)^{k+1}
  \leftarrow
  (\uP_h,\eP_h,\sP_h,\lP_h,\mP_h)^{(k+1,j)}$

  $\nuP_h^{k+1}
  \leftarrow \nuP_h^{(k+1,j)}$

  \BlankLine
  \If{
    $\|(\sP_h^{k+1}\cdot\eP_h^{k+1})_+\|_{L^2(\Omega)}
    \leq \texttt{tolViol}$
  }{
    \textbf{break}
  }

  \BlankLine
  $k \leftarrow k+1$
}

\BlankLine
\KwResult{
$(\uP_h,\eP_h,\sP_h,\lP_h,\mP_h,\nuP_h)^{k+1}$
}
\end{algorithm}
 
\begin{algorithm}[ht!!]
\caption{Iterative method to impose thermodynamic consistency by a PDAS strategy}
\label{alg:pdas}
 
\KwData{%
  data $(\etP, \stP)$, source $q$, parameter $\costweight>0$,
  threshold $\rho>0$, tolerance \texttt{tolViol}$>0$,
  maximum outer iterations $k_{\max}$ to identify the active set%
}
\KwResult{%
  converged solution $(\uP_h, \eP_h,\sP_h, \lP_h, \mP_h, \nuP_h)^*$%
}
 
\BlankLine
Initialize $(\uP_h, \eP_h,\sP_h, \lP_h, \mP_h, \nuP_h)^0$ \\
Set $\chi_{{\mathcal A}_h}^0$ using \eqref{eq:active-set} \\
$k \leftarrow 0$
 
\BlankLine
\While{$k < k_{\max}$}{
 
  \BlankLine
  \tcp{Solve the coupled six--field nonlinear system}
  \tcp{Newton + line search}
  Given $\chi_{{\mathcal A}_h}^{k}$ find $(\uP_h, \eP_h, \sP_h, \lP_h, \mP_h, \nuP_h)^{k+1}$ satisfying \eqref{eq:opt_augm}
 
  \BlankLine
  \For{each element $K \in \mathcal{T}_h$ ~\tcp{Active-set update}}
  {
    $d_K = \sP_{h,K}^{k+1} \cdot \eP_{h,K}^{k+1} $
  
    \eIf{$\nuP_{h,K}^{k+1} + \rho\, d_K > 0$}{
      $\chi_{\mathcal A,K}^{k+1} \leftarrow 1$
      \tcp{active: enforce $\sP \cdot \eP = 0$}
    }{
      $\chi_{\mathcal A,K}^{k+1} \leftarrow 0$
      \tcp{inactive: enforce $\nuP = 0$}
    }
  }
 
  \BlankLine
  \If{ $( \| \sP_h^{k+1}\cdot \eP_h^{k+1})_+ \|_{L^2(\Omega)} \le$ \texttt{tolViol}}{
    \textbf{break}
    }
 
  \BlankLine
  $\chi_{{\mathcal A}_h}^{k} \leftarrow \chi_{{\mathcal A}_h}^{k+1}$\\
  $k \leftarrow k + 1$
}
 
\BlankLine
\KwResult{$(\uP_h, \eP_h, \sP_h, \lP_h, \mP_h, \nuP_h)^{k+1}$}
\end{algorithm}

\subsection{Extension to linear elasticity}

The extension of the proposed formulation to linear elasticity follows essentially the same mathematical structure as in the scalar case. For completeness, we briefly present the corresponding optimization problem, optimality conditions and finite element discretization, focusing on the primal-dual active-set (PDAS) strategy. The extension of the Newton--Uzawa scheme follows analogously. As in the scalar problem, we assume that the data fields $\widetilde{\eps},\widetilde{\sig}\in[L^2(\Om)]_{\mathrm{sym}}^{d\times d}$ and the body force $\ff\in[L^2(\Om)]^d$ are prescribed. The resulting fixed-data optimization problem reads
\begin{equation}
\begin{aligned}
\inf_{(\uu,\eps,\sig)}
\sup_{(\llam,\mmu)}
\quad &
\left\{
J(\eps,\sig)
+\Phi((\llam,\mmu),(\uu,\eps,\sig);\ff,\Om)
\right\}\\
\text{subject to}\quad&
\sig:\eps\geq0
\quad\text{a.e. in }\Om.
\end{aligned}
\label{eq:infsup_elas}
\end{equation}
The associated Karush--Kuhn--Tucker (KKT) complementarity conditions are
\begin{equation}
\sig:\eps\geq0,\qquad
\nuP\leq0,\qquad
\nuP(\sig:\eps)=0
\quad\text{a.e. in }\Om.
\label{eq:complem_vector}
\end{equation}
For simplicity, we consider homogeneous Dirichlet boundary conditions on the entire boundary $\partial\Om$. The corresponding function spaces are
\[
\mathbf U=\mathbf L=[H_0^1(\Om)]^d,\qquad
\mathbf E=\mathbf S=\mathbf M=
[L^2(\Om)]_{\mathrm{sym}}^{d\times d},
\qquad N=L^\infty(\Om).
\]
Introducing the extended Lagrangian
\begin{equation}
\begin{aligned}
\mathcal L_{\phi}^{\mathrm{elas}}
={}&J(\eps,\sig)
-\ip{\sig}{\nabla^{\mathrm S}\llam}
+\ip{\ff}{\llam}\\
&+\ip{\eps-\nabla^{\mathrm S}\uu}{\mmu}
+\ip{\nuP}{\sig:\eps},
\end{aligned}
\label{eq:lagrangian_elas}
\end{equation}
where
$$
\nabla^{\mathrm S}\uu
=\frac12\left(\nabla\uu+\nabla\uu^{\intercal}\right)
$$
denotes the symmetric gradient and the cost functional is defined as
\begin{equation}
J(\eps,\sig)
=
\frac12\|\eps-\widetilde{\eps}\|_{L^2(\Om)}^2
+\frac{\costweight}{2}
\|\sig-\widetilde{\sig}\|_{L^2(\Om)}^2,
\label{eq:costelas}
\end{equation}
with $\costweight>0$ a prescribed weighting parameter. As before, the term involving $\nuP$ is understood as the duality pairing between $L^\infty(\Om)$ and $L^1(\Om)$.
We now specialize the PDAS strategy to this setting. Given the current outer iterate
$(\sig,\uu,\eps,\llam,\mmu,\nuP)^k$,
we define the active set as
\begin{equation}
\mathcal A^k
=
\left\{
\boldsymbol{x}\in\Om:
\nuP^k+\rho\,(\sig:\eps)^k<0
\right\},
\qquad
\mathcal I^k=\Om\setminus\mathcal A^k,
\label{eq:active-set_elas}
\end{equation}
where $\rho>0$ is the algorithmic parameter and $\chi_{\mathcal A}^k$ denotes the characteristic function of the active set. For a fixed active-set partition, the augmented variational problem consists of finding
$(\sig,\uu,\eps,\llam,\mmu,\nuP)^{k+1}$
such that
\begin{subequations}\label{eq:opt_augmElas}
\begin{align}
-\ip{\mmu^{k+1}}{\nabla^{\mathrm S}\delta\uu}
&=0
&&\forall\,\delta\uu\in\mathbf U,
\label{eq:divmuf_finElas}\\
\ip{\eps^{k+1}+\mmu^{k+1}
+\nuP^{k+1}\sig^{k+1}}{\delta\eps}
&=\ip{\widetilde{\eps}}{\delta\eps}
&&\forall\,\delta\eps\in\mathbf E,
\label{eq:e_finElas}\\
\ip{\costweight\sig^{k+1}
-\nabla^{\mathrm S}\llam^{k+1}
+\nuP^{k+1}\eps^{k+1}}{\delta\sig}
&=\costweight\ip{\widetilde{\sig}}{\delta\sig}
&&\forall\,\delta\sig\in\mathbf S,
\label{eq:s_finElas}\\
\ip{\sig^{k+1}}{\nabla^{\mathrm S}\delta\llam}
&=\ip{\ff}{\delta\llam}
&&\forall\,\delta\llam\in\mathbf L,
\label{eq:divs_finElas}\\
\ip{\eps^{k+1}-\nabla^{\mathrm S}\uu^{k+1}}{\delta\mmu}
&=0
&&\forall\,\delta\mmu\in\mathbf M,
\label{eq:compat_finElas}\\
\ip{
\chi_{\mathcal A}^k(\sig^{k+1}:\eps^{k+1})
+(1-\chi_{\mathcal A}^k)\nuP^{k+1}
}{\delta\nuP}
&=0
&&\forall\,\delta\nuP\in N.
\label{eq:phi_finElas}
\end{align}
\end{subequations}
The last equation enforces $\sig:\eps=0$ on the active set and $\nuP=0$ on the inactive set. As in the scalar case, the active-set partition is updated after solving the coupled nonlinear system. 

For the finite element approximation, we adopt the natural discretization
\begin{equation}
\begin{aligned}
\uu_h,\llam_h
&\in[\CG_1]^d,\\
\eps_h,\sig_h,\mmu_h
&\in[\DG_0]_{\mathrm{sym}}^{d\times d},\\
\nuP_h&\in\DG_0,
\end{aligned}
\label{eq:femspaces_elas}
\end{equation}
where $[\DG_0]_{\mathrm{sym}}^{d\times d}$ denotes the space of elementwise constant symmetric second-order tensors. This choice preserves the fundamental inclusion
$$
\nabla^{\mathrm S}[\CG_1]^d
\subset[\DG_0]_{\mathrm{sym}}^{d\times d},
$$
which is the tensorial counterpart of the natural discretization property discussed for the scalar problem.
The implementation is carried out using the \texttt{Firedrake} finite element platform, which supports symmetric tensor-valued function spaces through the option \texttt{symmetry=True}. This allows symmetric tensors to be represented using only their independent components, reducing the number of degrees of freedom while preserving the appropriate tensor contractions in the variational formulation. 

The next section presents a comprehensive numerical assessment of the
proposed formulations, using a series of test cases for both the scalar
diffusion--reaction problem and the vector-valued linear elasticity
problem. In the elasticity example, Neumann boundary conditions are
also considered. Their treatment is straightforward: it only requires
adding the corresponding boundary term to the right-hand side of
Equation~\eqref{eq:divs_finElas},
\begin{equation*}
  \dots = \ip{\ff}{\delta\llam} + \left(\mathbf{t},\,\delta\llam\right)_{\G_N},
\end{equation*}
where $\mathbf{t}$ is the prescribed traction on the Neumann boundary~$\G_N$.
\section{Assessment of the numerical schemes}


This section assesses the proposed numerical treatment of the additional admissibility constraints through three sets of experiments. First, a manufactured solution for the scalar diffusion--reaction problem is used to study spatial convergence and to compare the Newton--Uzawa and PDAS schemes in terms of accuracy and enforcement of thermodynamic admissibility.

The second and third sets of experiments consider data-driven formulations of the scalar diffusion--reaction and linear-elastic Kirsch problems, respectively, using discrete constitutive datasets. In both cases, we investigate the accuracy and robustness of the PDAS strategy with respect to constitutive data density, finite element mesh resolution, and random perturbations. We also examine deliberately inadmissible constitutive data to assess the ability of the constrained formulation to recover admissible physical fields. Throughout, the constitutive data assigned to the computational mesh are treated as fixed during each optimization solve, consistently with the subproblems formulated in the preceding sections.

\begin{remark}[Choice of $\rho$]
The parameter $\rho$ does not affect the PDAS iterates. Since the iterate computed with the partition $(\mathcal A^k,\mathcal I^k)$ satisfies \eqref{eq:phieq}, the update \eqref{eq:active-set} reduces to
\begin{equation*}
\mathcal A^{k+1}
=
\left\{\mathbf{x}\in\mathcal A^k:\nuP^{k+1}>0\right\}
\cup
\left\{\mathbf{x}\in\mathcal I^k:(\sP\cdot\eP)^{k+1}>0\right\},
\end{equation*}
which is independent of $\rho>0$. With a zero initial guess, $\mathcal A^0=\emptyset$ for any $\rho$. In practice, $\sP\cdot\eP=0$ holds on $\mathcal A^k$ only up to the Newton tolerance, so $\rho$ matters only when it is large enough to amplify this residual. We use $\rho=100$; in the diffusion-reaction example, any $\rho\in[10^{-4},10^{4}]$ produced identical iterates whenever the Newton solves converged.
\end{remark}

\subsection{Scalar problem: convergence to a manufactured solution}

We set $\zeta=0$, so that the balance equation in \eqref{eq:strong_scalar} reduces to $\nabla\cdot\sP=q$. We consider the domain $\Omega=(0,1)^2$, discretized by a sequence of
uniform triangular meshes obtained by subdividing each cell of an $n\times n$ Cartesian grid into two triangles, with $n\in\{16, 32, 64, 128\}$. The Cartesian grid spacing is denoted by $h_\Delta=1/n$; consequently, the characteristic
mesh size is $h=\sqrt{2}\,h_\Delta$.
We prescribe the primary field as
\begin{equation}
\uP(x,y)=\sin(\pi x)+\sin(\pi y)+4xy,
\label{eq:manufactured_u}
\end{equation}
so that compatibility determines
\begin{equation}
\eP=\nabla\uP=
\begin{pmatrix}
\pi\cos(\pi x)+4y\\
\pi\cos(\pi y)+4x
\end{pmatrix}.
\label{eq:manufactured_e}
\end{equation}
To construct a manufactured solution satisfying the optimality system \eqref{eq:strong} and complementarity conditions \eqref{eq:complem_scalar}, with nonempty active and inactive regions, we introduce the switching function
\begin{equation}
\psi(x,y)=\cos(2\pi x)
\label{eq:psi}
\end{equation}
and define
\begin{equation}
\beta(x,y)=\min\{0,\psi(x,y)\},\qquad
\nuP(x,y)=\max\{0,\psi(x,y)\}.
\label{eq:beta-phi}
\end{equation}
According to the active-set definition
\eqref{eq:activeinactive}, the active and
inactive regions are, respectively,
\begin{align}
\mathcal A
&=
\{\mathbf{x}\in\Om:\nuP>0\}
=
\left(
\left( 0, \tfrac{1}{4} \right)
\cup
\left( \tfrac{3}{4}, 1 \right)
\right)\times(0,1),
\\
\mathcal I
&=
\Om\setminus\mathcal A
=
\left[
\tfrac{1}{4},
\tfrac{3}{4}
\right] 
\times (0,1).
\end{align}
Each set occupies one half of the domain. At the switching interfaces $x=1/4$ and $x=3/4$, both $\nuP$ and $\beta$ vanish. These interfaces coincide with element edges for all meshes considered.

Let $\eP=\transp{(e_x,e_y)}$ and denote by $\eP^\perp=\transp{(-e_y,e_x)}$ the vector orthogonal to $\eP$. 
The flux field is constructed as
\begin{equation}
\sP=\left[ 
1+\frac{1}{2}\sin(2\pi x)\cos(2\pi y)
\right] \frac{\eP^\perp}{\norm{\eP}}+\beta\eP.
\label{eq:s}
\end{equation}
Since $\eP^\perp\cdot\eP = 0$, we obtain
\begin{equation}
\sP\cdot\eP
=\beta\norm{\eP}^2
=\min\{0,\psi\}\norm{\eP}^2\leq0.
\label{eq:sdote}
\end{equation}
Moreover, $\nuP\geq0$ and $\nuP(\sP\cdot\eP)=0$ throughout $\Om$. Thus, all three conditions in \eqref{eq:complem_scalar} are satisfied exactly. In particular, $\sP\cdot\eP=0$ in $\mathcal A$, whereas $\sP\cdot\eP<0$ in $\mathcal I$ away from the switching interfaces.

It remains to construct the dual fields $\lP$ and $\mP$. Since $\zeta=0$, the first equation in \eqref{eq:strong} requires $\nabla\cdot\mP=0$. We therefore introduce the stream function 
\begin{equation}
\Psi(x,y)=\sin(2\pi x)\sin(2\pi y),
\end{equation}
and define $\mP$ as the rotated gradient of $\Psi$:
\begin{equation}
\mP=\nabla^\perp\Psi
=2\pi\begin{pmatrix}
-\sin(2\pi x)\cos(2\pi y)\\
\cos(2\pi x)\sin(2\pi y)
\end{pmatrix},
\label{eq:mu}
\end{equation}
which is divergence-free by construction. For the remaining equality-constraint multiplier, we choose
\begin{equation}
\lP(x,y)=\cos(\pi x)\cos(\pi y).
\label{eq:lam}
\end{equation}
In this manufactured solution, the boundary values of $\lP$ are prescribed by the trace of \eqref{eq:lam}, that is, $\lP|_{\G}=\cos(\pi x)\cos(\pi y)$. Moreover, $\mP\cdot\mathbf n=0$ on $\G$.

\begin{figure}[H]
    \centering
    \def\svgwidth{\textwidth}
    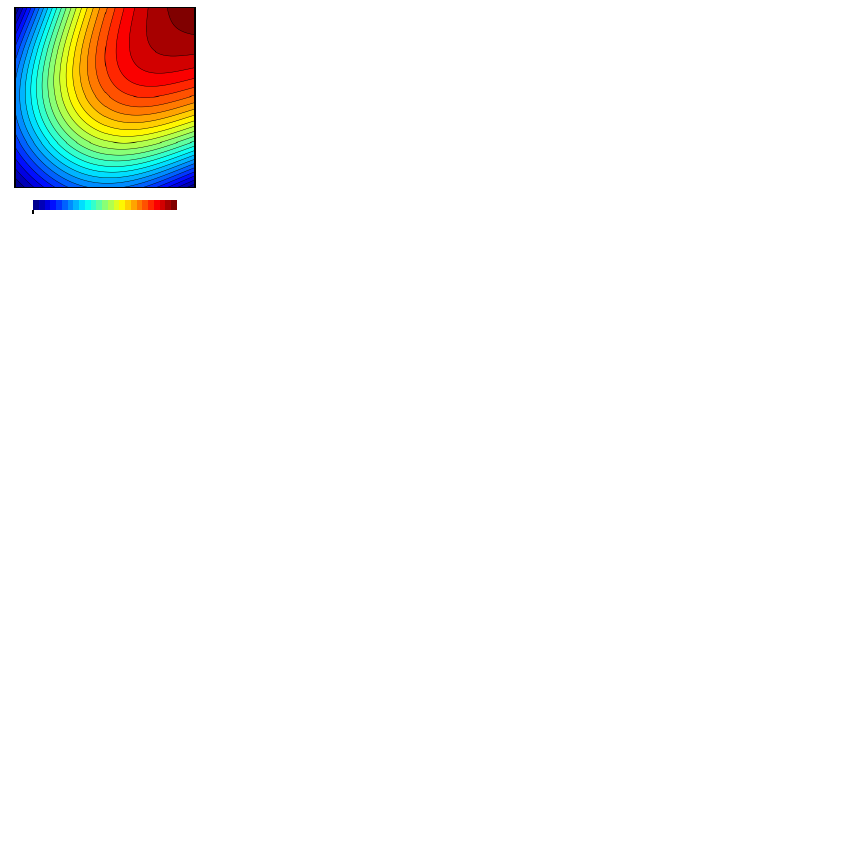
    \caption{Fields associated with the manufactured solution for the scalar data-driven problem, featuring nontrivial active and inactive regions of the thermodynamic admissibility condition.}
    \label{fig:manufactured}
\end{figure}

For a prescribed weighting parameter $\costweight > 0$, the source term and the assigned constitutive fields are defined by
\begin{align}
q &= \nabla\cdot \sP,
\label{eq:q}\\
\etP &= \eP + \mP + \phi\,\sP,
\label{eq:etilde}\\
\stP &= \sP + \frac{1}{\costweight}\left(\phi\,\eP - \nabla \lP \right).
\label{eq:stilde}
\end{align}
Since $\G_N=\emptyset$ in this test, the Dirichlet boundary data are prescribed as $\gDirich=\uP|_{\G}$. By construction, these fields satisfy \eqref{eq:strong} in $\Om$, the thermodynamic complementarity conditions \eqref{eq:complem_scalar}, and the boundary conditions prescribed for this benchmark.
The fields $\uP$, $\eP$, $\mP$, and $\lP$ are smooth on $\overline\Om$. In contrast, $\sP$ and $\nuP$ are continuous and Lipschitz but generally not $C^1$ across the switching interfaces because of the piecewise definitions of $\beta$ and $\nuP$. Consequently, $q=\nabla\cdot\sP$ is piecewise smooth and may have jump discontinuities across these interfaces, while remaining in $L^2(\Om)$. Although an interface-cut element does not, by itself, imply a global $O(h^{1/2})$ approximation rate for these continuous Lipschitz fields, interface-aligned meshes simplify the elementwise representation of the active and inactive sets in the adopted discretization. The manufactured fields are shown in Figure~\ref{fig:manufactured}.

Tables~\ref{tab:nu-errors} and \ref{tab:pdas-errors} summarize the numerical results obtained with the Newton-Uzawa and PDAS schemes, respectively. They report the errors in the primary field $u$, the flux $\sP$, the gradient $\eP$, and the thermodynamic multiplier $\nuP$, together with the Estimated Order of Convergence (EOC) and the violation of the thermodynamic admissibility condition. The latter is quantified by $\norm{(\sP_h\cdot\eP_h)_+}_{L^2}$, where $(a)_+:=\max\{a,0\}$.

\begin{table}[H]
\centering
\caption{Thermodynamic  admissibility condition violation, field errors, and EOC for the Newton--Uzawa scheme.}
\label{tab:nu-errors}
\resizebox{\textwidth}{!}{%
\begin{tabular}{@{}ccccccc@{}}
\toprule
{$h_\Delta$}  & $\| (\mathbf{s}_h\cdot\mathbf{e}_h)_+\|_{L^2}$ & $\|u-u_h\|_{L^2}$ & $\|u-u_h\|_{H^1}$ & $\|\mathbf{s}-\mathbf{s}_h\|_{L^2}$ & $\|\mathbf{e}-\mathbf{e}_h\|_{L^2}$ & $\|\phi-\phi_h\|_{L^2}$ \\
\midrule
$6.250\,10^{-2}$ & $1.406\,10^{-4}$ & $6.686\,10^{-3}$ & $2.921\,10^{-1}$ & $2.663\,10^{-1}$ & $2.920\,10^{-1}$ & $5.555\,10^{-2}$ \\
$3.125\,10^{-2}$ & $1.109\,10^{-3}$ & $1.698\,10^{-3}$ & $1.463\,10^{-1}$ & $1.368\,10^{-1}$ & $1.463\,10^{-1}$ & $4.428\,10^{-2}$ \\
$1.562\,10^{-2}$ & $7.210\,10^{-4}$ & $4.247\,10^{-4}$ & $7.303\,10^{-2}$ & $6.706\,10^{-2}$ & $7.302\,10^{-2}$ & $1.579\,10^{-2}$ \\
$7.812\,10^{-3}$ & $2.068\,10^{-4}$ & $1.046\,10^{-4}$ & $3.650\,10^{-2}$ & $3.351\,10^{-2}$ & $3.650\,10^{-2}$ & $7.497\,10^{-3}$ \\
\midrule
EOC &  --- & $1.99$ & $1.00$ & $1.00$ & $1.00$ & $1.01$ \\
\bottomrule
\end{tabular}}
\end{table}

\begin{table}[H]
\centering
\caption{Thermodynamic admissibility condition violation, field errors, and EOC for the PDAS scheme.}
\label{tab:pdas-errors}
\setlength{\tabcolsep}{4pt}
\resizebox{\textwidth}{!}{%
\begin{tabular}{ccccccc}
\toprule
{$h_\Delta$} & $\| (\mathbf{s}_h\cdot\mathbf{e}_h)_+\|_{L^2}$ &
$\|u-u_h\|_{L^2}$ & $\|u-u_h\|_{H^1}$ &
$\|\mathbf{s}-\mathbf{s}_h\|_{L^2}$ &
$\|\mathbf{e}-\mathbf{e}_h\|_{L^2}$ &
$\|\phi-\phi_h\|_{L^2}$\\
\midrule
$6.250\,10^{-2}$  & $5.304\,10^{-11}$ & $6.684\,10^{-3}$ & $2.921\,10^{-1}$ & $2.663\,10^{-1}$ & $2.920\,10^{-1}$ & $5.464\,10^{-2}$\\
$3.125\,10^{-2}$  & $2.970\,10^{-15}$ & $1.674\,10^{-3}$ & $1.460\,10^{-1}$ & $1.338\,10^{-1}$ & $1.460\,10^{-1}$ & $2.703\,10^{-2}$\\
$1.562\,10^{-2}$  & $5.365\,10^{-15}$ & $4.188\,10^{-4}$ & $7.300\,10^{-2}$ & $6.697\,10^{-2}$ & $7.300\,10^{-2}$ & $1.345\,10^{-2}$\\
$7.812\,10^{-3}$ & $1.029\,10^{-12}$ & $1.048\,10^{-4}$ & $3.650\,10^{-2}$ & $3.350\,10^{-2}$ & $3.650\,10^{-2}$ & $6.711\,10^{-3}$\\
\midrule
EOC & -- &  $1.99$ & $1.00$ & $0.99$ & $1.00$ & $1.00$\\
\bottomrule
\end{tabular}}
\end{table}
Both schemes exhibit comparable field errors and similar convergence rates, consistent with the approximation properties of the adopted finite element spaces. Despite their similar spatial accuracy, the schemes differ substantially in their ability to enforce thermodynamic admissibility within the prescribed iteration limits. For PDAS, the measured violations range from $10^{-15}$ to $10^{-11}$, approaching machine precision for some meshes. In contrast, the Newton-Uzawa scheme produces violations of $\sim 10^{-4}$ without a systematic reduction with mesh refinement. These results show that comparable accuracy in the physical fields does not necessarily imply a similar degree of thermodynamic admissibility.
\begin{figure}[H]
    \centering
    \def\svgwidth{\textwidth}
    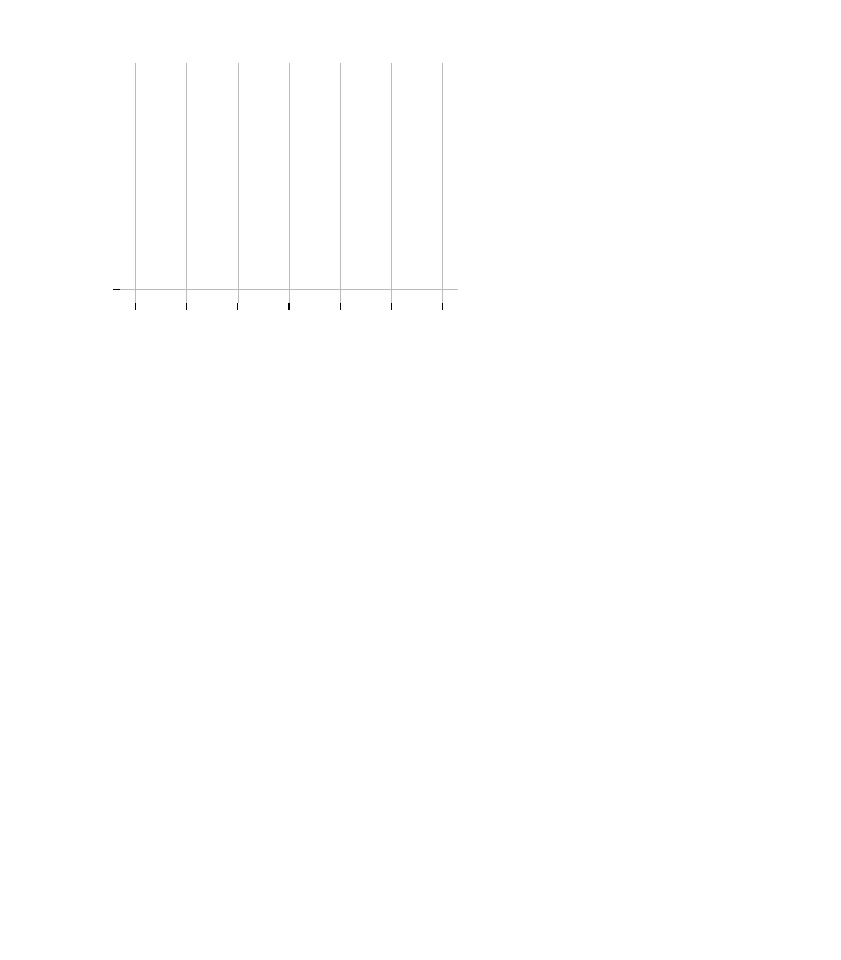
    \caption{Convergence histories for the Newton-Uzawa (left) and PDAS (right) schemes on four successively refined meshes.}
    \label{fig:trends}
\end{figure}
Figure~\ref{fig:trends} provides a complementary view of the iterative behavior of both schemes. From top to bottom, the plots show the evolution of the admissibility violation, the assembled residual norm, and the $L^2$ error in the thermodynamic multiplier, as functions of the outer iteration count. The residual $\mathbf{R}$ is assembled from the optimality conditions associated with the original Lagrangian, providing a common basis for comparing the convergence behavior of the two methods. The left column corresponds to Newton-Uzawa, whose outer Newton iterations involve inner Uzawa updates, whereas the right column corresponds to PDAS, whose outer iterations update the active-set partition. For the Newton-Uzawa scheme, the admissibility violation, residual norm, and thermodynamic multiplier error all decrease progressively over the outer iterations. However, despite these reductions, the admissibility violation remains considerable at the end of the computation. Indeed, the scheme reaches the prescribed limits of $20$ outer Newton iterations and up to $100$ inner Uzawa iterations per Newton step, yet fails to attain the admissibility levels achieved by PDAS. In contrast, PDAS achieves a significant decrease in both the admissibility violation and residual norm within a few active-set iterations. As the mesh is refined, additional iterations are required, with the finest mesh exhibiting a nonmonotonic residual history before convergence. Nevertheless, all four cases reach their final reported states within nine outer iterations. Notably, the multiplier error approaches a mesh-dependent plateau even after the residual and admissibility violations have become very small.

\subsection{Scalar problem: accuracy and robustness with discrete constitutive data}

We now assess the accuracy and robustness of the PDAS scheme using constitutive data obtained from a finite-element approximation of a reference diffusion--reaction problem. 
Unlike the preceding manufactured-solution benchmark, where the assigned fields were specified analytically to satisfy the optimality system, the present data are generated numerically and transferred between two independently constructed meshes. 
We examine the effects of data density, data-driven mesh refinement, and noise amplitude on the recovered fields and the enforcement of thermodynamic admissibility.

We consider the scalar diffusion--reaction problem introduced in Section~\ref{sec:classical}, on $\Om=(0,1)^2$, with $\diftensor=\eye$ and homogeneous Dirichlet boundary conditions on $\G$. The analytical reference solution and corresponding source term are
\begin{equation}
\begin{aligned}
\uP(x,y)&=\sin(\pi x)\sin(\pi y),\\
q(x,y)&=(2\pi^2+\zeta)\sin(\pi x)\sin(\pi y),
\end{aligned}
\qquad (x,y)\in\Om.
\label{eq:dr-t1-mms}
\end{equation}
The exact gradient and flux are $\eP=\nabla\uP$ and $\sP=-\nabla\uP$, respectively. We consider $\zeta=0$ and $\zeta=10^3$ to assess the influence of the reaction term.

\subsubsection{Generation of constitutive data}

We first solve the reference boundary value problem~\eqref{eq:strong_scalar} by a standard primal finite element method.
Let $\mathcal{T}_{\mathsf{ref}}$ be a structured triangular mesh obtained by dividing each cell of an $n_{\mathsf{ref}}\times n_{\mathsf{ref}}$ Cartesian grid into two triangles.
A piecewise linear approximation $\uPref\in\CG_1(\mathcal{T}_{\mathsf{ref}})$ is used to compute the reference gradient and flux,
\begin{equation}
\ePref=\nabla\uPref,
\qquad
\sPref=-\diftensor\nabla\uPref.
\end{equation}
Since $\diftensor=\eye$ and $\uPref$ is piecewise linear, both fields are constant on each element $K'\in\mathcal{T}_{\mathsf{ref}}$. 
We refer to $\mathcal{T}_{\mathsf{ref}}$ as the \emph{data mesh}, with characteristic size
$h_{\mathsf{ref}}$.
Each reference element provides one unperturbed constitutive pair, yielding the indexed dataset
\begin{equation}
\mathfrak{D}_{\mathsf{ref}}=
\left\{
\left.(\ePref,\sPref)\right|_{K'}:
K'\in\mathcal{T}_{\mathsf{ref}}
\right\},
\qquad
\Ndata=2n_{\mathsf{ref}}^2.
\end{equation}

\subsubsection{Perturbation of constitutive data}

To account for uncertainty in the constitutive data, we introduce independent perturbations of the reference gradient and flux magnitudes on each data-mesh element. For $K'\in\mathcal{T}_{\mathsf{ref}}$, the perturbed pair is defined by
\begin{equation}
\begin{aligned}
\mathfrak{e}_{K'}
&=\bigl(1+\eta^{\eP}_{K'}\bigr)\left.\ePref\right|_{K'},\\
\mathfrak{s}_{K'}
&=\bigl(1+\eta^{\sP}_{K'}\bigr)\left.\sPref\right|_{K'},
\end{aligned}
\qquad K'\in\mathcal{T}_{\mathsf{ref}},
\label{eq:dr-data-noise}
\end{equation}
where $\eta^{\eP}_{K'}$ and $\eta^{\sP}_{K'}$ are independent random variables, also sampled independently across elements, with uniform distribution $\mathcal U(-\delta_u,\delta_u)$ and $0\le\delta_u<1$.
The parameter $\delta_u$ bounds the relative perturbation amplitudes.
Since both scaling factors are positive, the directions of the reference fields are preserved. In particular, using $\sPref=-\ePref$ gives
\begin{equation}
\mathfrak{s}_{K'}\cdot\mathfrak{e}_{K'}
=-\left(1+\eta^{\sP}_{K'}\right)
\left(1+\eta^{\eP}_{K'}\right)
\norm{\left.\ePref\right|_{K'}}^2
\le 0.
\end{equation}
Therefore, every perturbed pair satisfies the thermodynamic admissibility condition~\eqref{eq:thermo}, despite the noise.

\begin{figure}[H]
    \centering
    \begin{subfigure}[c]{0.48\textwidth}
        \centering
        \def\svgscale{1}
        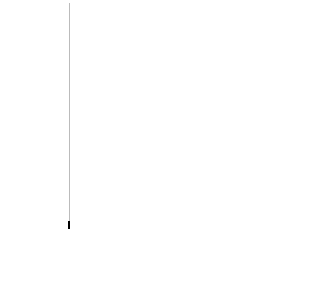
        \caption{Gradient magnitude $\norm{\mathfrak{e}}$ versus flux magnitude $\norm{\mathfrak{s}}$. The dashed line indicates  $\norm{\mathfrak{s}}=\norm{\mathfrak{e}}$.}
        \label{fig:dr-t1-pairsa}
    \end{subfigure}
    \hfill
    \begin{subfigure}[c]{0.48\textwidth}
        \centering
        \def\svgscale{1}
        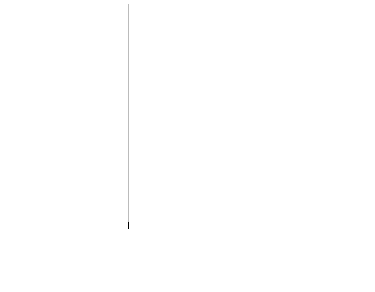
        \caption{Ratio $\norm{\mathfrak{s}}/\norm{\mathfrak{e}}$ for nonzero data pairs. The dashed lines indicate the bounds in~\eqref{eq:boundsnoiseddata}.}
        \label{fig:dr-t1-pairsb}
    \end{subfigure}
    \caption{
    Perturbed constitutive data
    for $\zeta=0$, $n_{\mathsf{ref}}=33$ and
    $\delta_u=10^{-3}$.
    }
    \label{fig:dr-t1-pairs}
\end{figure}

The resulting dataset contains one pair per reference element,
\begin{equation}
\mathfrak{D}
=\left\{(\mathfrak{e}_{K'},\mathfrak{s}_{K'})
:K'\in\mathcal{T}_{\mathsf{ref}}\right\},
\qquad \Ndata=2n_{\mathsf{ref}}^2.
\end{equation}
For every nonzero gradient pair, $\norm{\sPref}=\norm{\ePref}$ implies
\begin{equation}
\frac{1-\delta_u}{1+\delta_u}
\le
\frac{\norm{\mathfrak{s}_{K'}}}{\norm{\mathfrak{e}_{K'}}}
=\frac{1+\eta^{\sP}_{K'}}{1+\eta^{\eP}_{K'}}
\le
\frac{1+\delta_u}{1-\delta_u}.
\label{eq:boundsnoiseddata}
\end{equation}
Figure~\ref{fig:dr-t1-pairs} illustrates the resulting perturbations in the magnitudes and the corresponding bounds for a representative case.

\subsubsection{Spatial assignment of constitutive data}

The perturbed data are assigned to a second structured triangular mesh $\mathcal{T}_h$, on which the DDCM problem is solved.
This \emph{data-driven mesh} is obtained by dividing each cell of an $n_h\times n_h$ Cartesian grid into two triangles.
The data and data-driven meshes are constructed independently and need not have the same resolution.

\begin{figure}[H]
    \centering
    \begin{subfigure}[c]{0.23\textwidth}
        \centering
        \includegraphics[height=3cm]{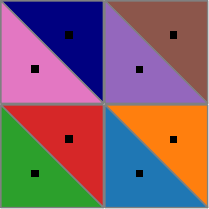}
        \caption{Reference mesh $\mathcal{T}_{\mathsf{ref}}$ ($n_{\mathsf{ref}}=2$).}
        \label{fig:a}
    \end{subfigure}
    \hfill
    \begin{subfigure}[c]{0.46\textwidth}
        \centering
        \includegraphics[height=3cm]{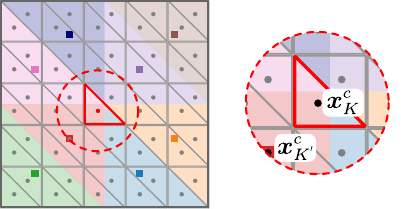}
        \caption{Nearest-centroid search using the Euclidean distance.}
        \label{fig:b}
    \end{subfigure}
    \hfill
    \begin{subfigure}[c]{0.23\textwidth}
        \centering
        \includegraphics[height=3cm]{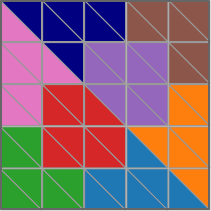}
        \caption{Mapped mesh $\mathcal{T}_h$ ($n=5$).}
        \label{fig:c}
    \end{subfigure}
    \caption{ Spatial assignment of discrete constitutive data by the nearest-centroid criterion. Each element $K\in\mathcal{T}_h$ receives the constitutive data pair associated with the closest element centroid in $\mathcal{T}_{\mathsf{ref}}$. The circle in (b), centered at $\mathbf{x}_K^c$, identifies the nearest reference-element centroid.}
    \label{fig:dr_assignment_rule}
\end{figure}

For each $K\in\mathcal{T}_h$, let $\mathbf{x}_K^c$ denote its centroid. We assign to $K$ the constitutive pair associated with the reference-element centroid $\mathbf{x}_{K'}^c$ closest to $\mathbf{x}_K^c$ in Euclidean distance, namely,
\begin{equation}
\left.(\etP,\stP)\right|_K
=\left(\mathfrak{e}_{K'(K)},\mathfrak{s}_{K'(K)}\right),
\qquad
K'(K)\in
\operatorname*{arg\,min}_{K'\in\mathcal{T}_{\mathsf{ref}}}
\norm{\mathbf{x}_K^c-\mathbf{x}_{K'}^c}.
\end{equation}
The assigned fields $\etP$ and $\stP$ are therefore piecewise constant on $\mathcal{T}_h$ and satisfy $\stP\cdot\etP\leq0$ elementwise. Several data-driven mesh elements may receive the same pair, including the same random perturbation realization. The assignment is illustrated in Figure~\ref{fig:dr_assignment_rule}.

\subsubsection{Numerical setup and error measures}

Unless otherwise stated, we set $\delta_u=10^{-3}$, $n_{\mathsf{ref}}\in\{3,9,17,33\}$, and $n_h=40$, and the weighting parameter $\costweight=1$ in~\eqref{eq:cost}. Both reaction coefficients, $\zeta\in\{0,10^3\}$, are considered. In the studies below, constitutive data density, data-driven mesh resolution, and noise amplitude are varied independently, with the other parameters held fixed.

The PDAS scheme in Algorithm~\ref{alg:pdas} is applied with the parameters listed in Table~\ref{tab:dr-t1-params}. 
All discrete unknowns are initially set to zero, $\solvec^{(0,0)}=\mathbf{0}$, leading to an empty initial active set.
We denote by $k=0$ the initial unconstrained solution and by $k\geq1$ the subsequent active-set updates.

\begin{table}[H]
\centering
\small
\caption{Algorithmic parameters used in the PDAS scheme for the diffusion--reaction problem.}
\label{tab:dr-t1-params}
\begin{tabular}{ll}
\toprule
Parameter & Value \\
\midrule
PDAS parameter $\rho$ in \eqref{eq:active-set} & $100$ \\
Maximum number of outer iterations & $10$ \\
Initial guess & All fields zero, $\solvec^{(0,0)}=\mathbf{0}$ \\
Solver in each outer iteration & Newton's method (Table~\ref{tab:petsc_options}), \texttt{bt} line search \\
Newton tolerances, iterations & $2\,10^{-10}$ (abs.), $2\,10^{-8}$ (rel.), max.\ $50$ \\
Violating element & $\sPh\cdot\ePh>10^{-12}$ \\
\bottomrule
\end{tabular}
\end{table}

To quantify field accuracy at perturbation amplitude $\delta_u$, we consider the relative $L^2(\Om)$ error
\begin{equation}
\epsilon_{\vartheta}(\delta_u)
=\frac{\norm{\vartheta_h(\delta_u)-\vartheta}_{L^2(\Om)}}
{\norm{\vartheta}_{L^2(\Om)}},
\qquad
\vartheta\in\{\uP,\eP,\sP\},
\label{eq:relative_error_L2}
\end{equation}
where $\vartheta$ is the analytical reference field and $\vartheta_h$ the final reported DDCM approximation. The quality of the assigned gradient data is measured independently by
\begin{equation}
\epsilon_{\etP}
=\frac{\norm{\etP-\eP}_{L^2(\Om)}}
{\norm{\eP}_{L^2(\Om)}}.
\label{eq:erro_etilde}
\end{equation}
As a measure of iterative work, we report the accumulated number of linear system solves within the Newton iterations, up to the first outer iterate at which no violating elements are detected.

\subsubsection{Influence of the constitutive data density}

\begin{figure}[H]
    \centering
    \def\svgwidth{1.0\textwidth}
    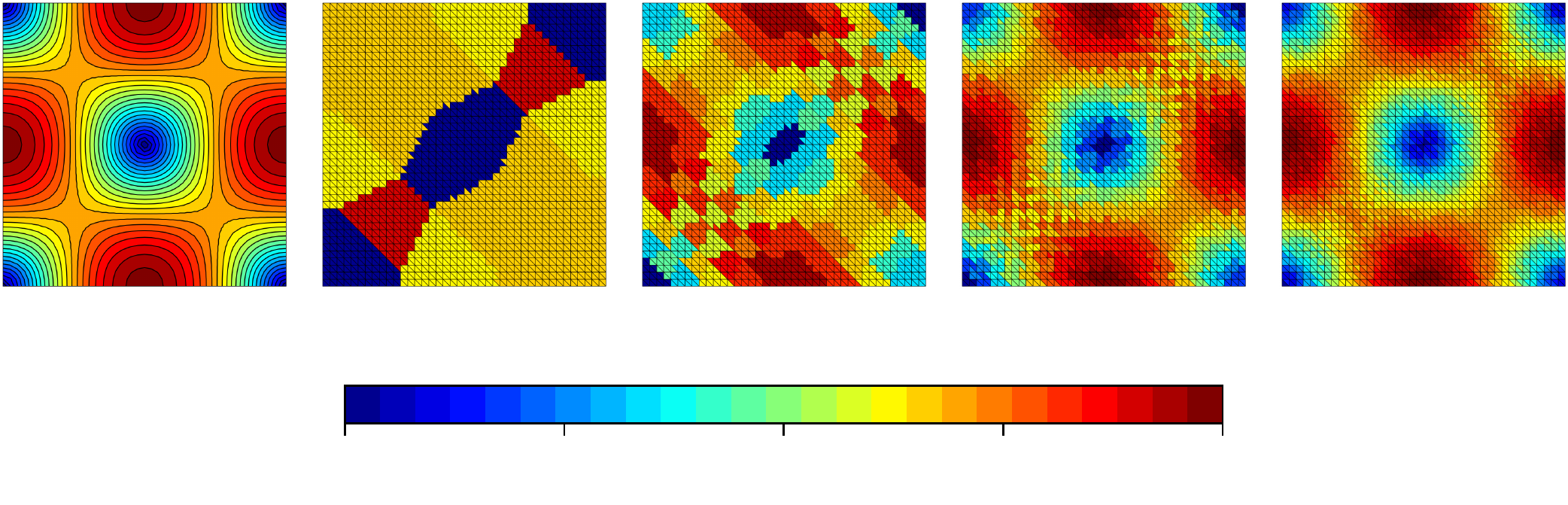
    \caption{Exact and assigned gradient magnitudes for $\zeta=0$ and $n_h=40$. (a) Exact $\norm{\eP}$. (b)--(e) Assigned $\norm{\etP}$ for $n_{\mathsf{ref}}=3$, $9$, $17$, and $33$, respectively.}
    \label{fig:dr-t1-data}
\end{figure}

\begin{figure}[H]
    \centering
    \def\svgwidth{1.0\textwidth}
    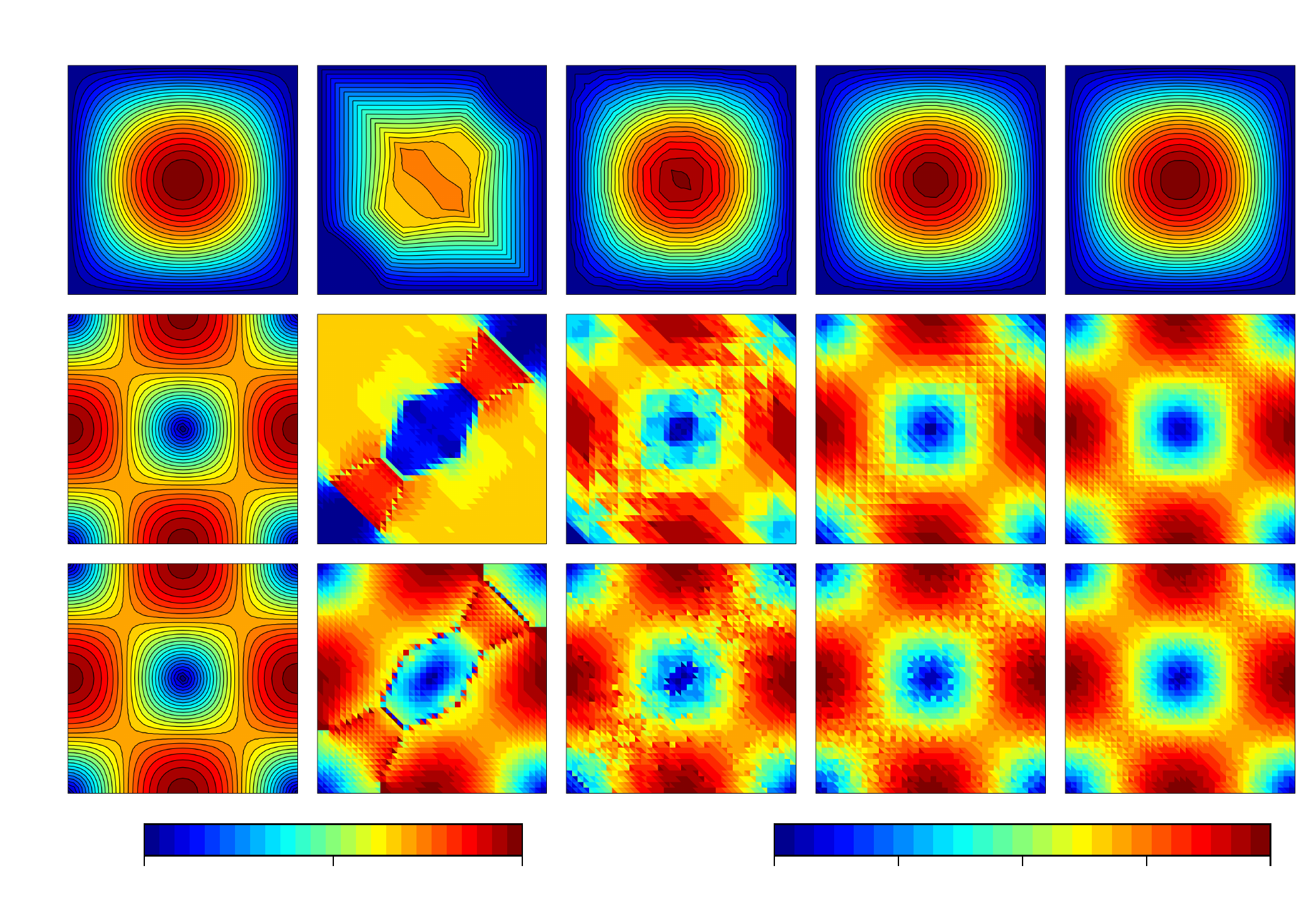
    \caption{Exact and recovered fields for $\zeta=0$ and $n_h=40$. The first column shows the exact solution; the remaining columns correspond to $n_{\mathsf{ref}}=3$, $9$, $17$, and $33$. From top to bottom: primary field, gradient magnitude, and flux magnitude.}
    \label{fig:dr-t1-solution}
\end{figure}

We first vary the number of constitutive data pairs while keeping the data-driven mesh fixed at $n_h=40$.
Figure~\ref{fig:dr-t1-data} compares the exact gradient magnitude with the magnitude of the assigned gradient field for $\zeta=0$.
As $n_{\mathsf{ref}}$ increases, the spatial distribution of the assigned data approaches that of the exact field.
The corresponding improvements in the recovered primary field, gradient, and flux are illustrated in Figure~\ref{fig:dr-t1-solution}.

Although all assigned data pairs are thermodynamically admissible, the fields recovered by the initial unconstrained solve may violate the admissibility condition \eqref{eq:thermo}.
Table~\ref{tab:dr-t1-violations}(a) reports the percentage of violating elements during the outer iterations, together with the size of the final active set. 
For both reaction coefficients, the initial percentage of violating elements ($k=0$) decreases with increasing constitutive data density, reaching $0.06\%$ at $n_{\mathsf{ref}}=33$. At the lowest data density, $n_{\mathsf{ref}}=3$, introducing the reaction term increases this percentage from $3.94\%$ to $6.25\%$.
For $n_{\mathsf{ref}}\ge9$, the reported violations fall to zero after at most two outer iterations.
For $n_{\mathsf{ref}}=3$, additional iterations are required.
Nevertheless, all reported cases eventually reach zero violating elements.

\cg{
\begin{table}[H]
\centering
\footnotesize
\setlength{\tabcolsep}{6pt}
\renewcommand{\arraystretch}{1.12}
\captionsetup{margin=0pt}

\caption{
Evolution of thermodynamic admissibility violations and active set.
(a) Percentage of elements satisfying $\sPh\cdot\ePh>10^{-12}$ with the outer iterations, together with the percentage of elements in the final active set.
(b) Evolution of the initially violating elements for $n_{\mathsf{ref}}=3$, including the sign of the intermediate multiplier at $k=1$ and their final active-inactive classification.}
\label{tab:dr-t1-violations}

\begin{tabular}{ccrrrrrr}
\toprule
 & &
 \multicolumn{5}{c}{Violating elements (\%)} &
 \multicolumn{1}{c}{Active set (\%)} \\
\cmidrule(lr){3-7}
\cmidrule(l){8-8}
$\zeta$ & $n_{\mathsf{ref}}$
& $k=0$ & $k=1$ & $k=2$ & $k=3$
& Final & Final \\
\midrule
\multirow{4}{*}{$0$}
& 3  & 3.94 & 0.63 & 0.47 & 0.13 & 0.00 & 2.50 \\
& 9  & 0.50 & 0.00 & 0.00 & 0.00 & 0.00 & 0.50 \\
& 17 & 0.31 & 0.13 & 0.00 & 0.00 & 0.00 & 0.31 \\
& 33 & 0.06 & 0.00 & 0.00 & 0.00 & 0.00 & 0.06 \\
\addlinespace[6pt]
\multirow{4}{*}{$10^3$}
& 3  & 6.25 & 0.13 & 0.53 & 0.56 & 0.00 & 5.28 \\
& 9  & 0.56 & 0.00 & 0.00 & 0.00 & 0.00 & 0.56 \\
& 17 & 0.31 & 0.13 & 0.00 & 0.00 & 0.00 & 0.31 \\
& 33 & 0.06 & 0.00 & 0.00 & 0.00 & 0.00 & 0.06 \\
\bottomrule
\end{tabular}

\par\vspace{3pt}
\textit{(a) Evolution of violating elements and final active set.}

\vspace{5mm}

\begin{tabular}{crrrrr}
\toprule
&
\multicolumn{1}{c}{$k=0$} &
\multicolumn{2}{c}{$k=1$ (all active)} &
\multicolumn{2}{c}{Final classification} \\
\cmidrule(lr){2-2}
\cmidrule(lr){3-4}
\cmidrule(l){5-6}
$\zeta$
& Violating
& $\nuP_h>0$ & $\nuP_h<0$
& Active & Inactive \\
\midrule
0     & 126 &  71 & 55 &  76 & 50 \\
$10^3$ & 200 & 154 & 46 & 162 & 38 \\
\bottomrule
\end{tabular}
\par\vspace{3pt}
\textit{(b) Classification of initially violating elements
for $n_{\mathsf{ref}}=3$.}
\end{table}
}

Table~\ref{tab:dr-t1-violations}(b) tracks the elements that violated the condition in the initial unconstrained solve for $n_{\mathsf{ref}}=3$.
These elements are initially classified as active, but the multiplier $\phiPh$ obtained in the subsequent solve may have either sign before the active-set partition is updated.
In the final classification, $76$ of the $126$ initially violating elements remain active for $\zeta=0$, compared with $162$ of $200$ for $\zeta=10^3$.

\begin{figure}[H]
\centering
\def\svgwidth{1.0\textwidth}
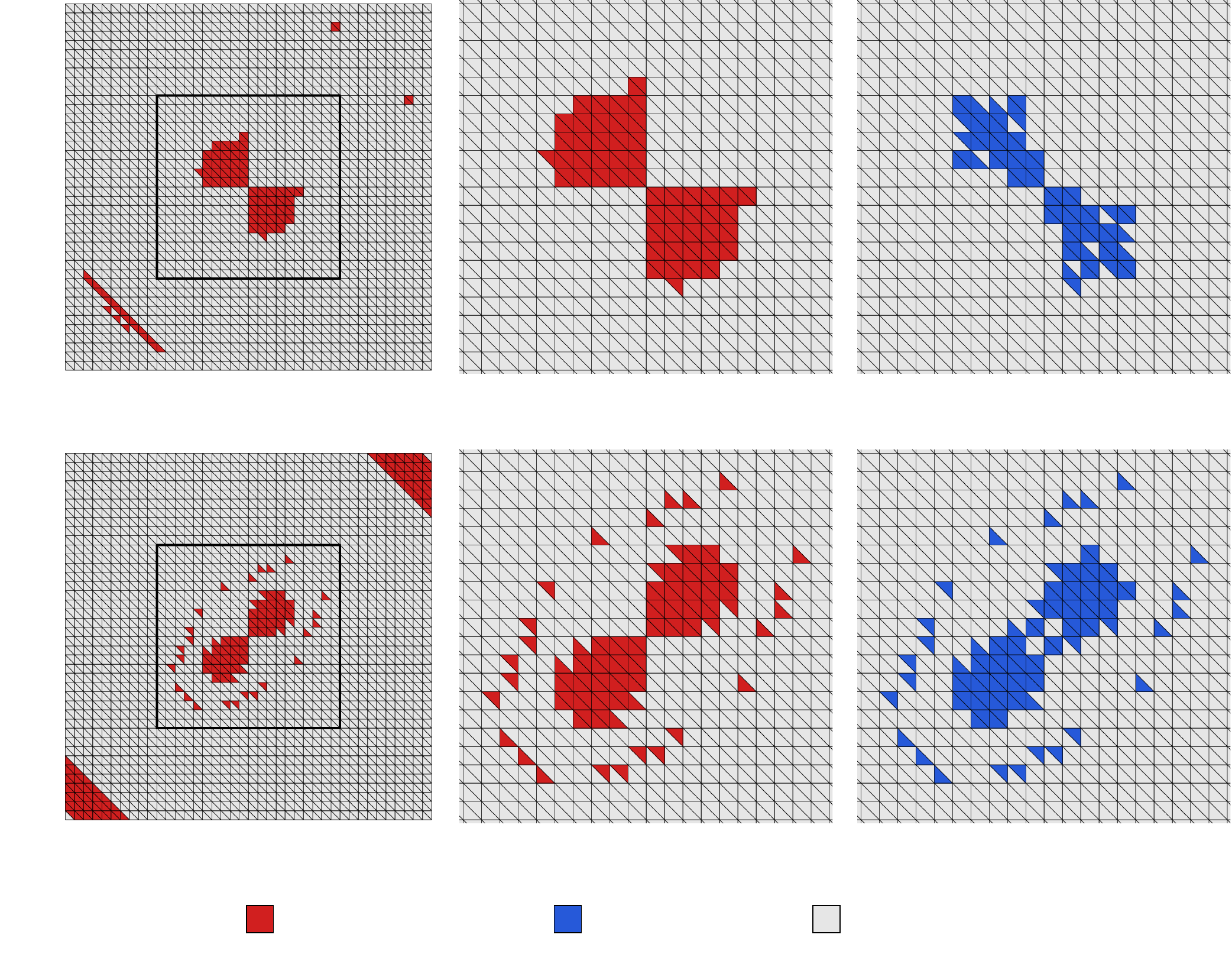
\caption{
Spatial distribution of violating elements  in the initial unconstrained solution (red) and of the final active set (blue), for $n_{\mathsf{ref}}=3$. Results are shown for $\zeta=0$ (top) and $\zeta=10^3$ (bottom); gray denotes the remaining mesh elements.
}
\label{fig:dr-t1-violations}
\end{figure}

Figure~\ref{fig:dr-t1-violations} illustrates the corresponding spatial distributions of the violating elements in the initial unconstrained solution,
which are mainly near the center and corners of the domain, 
and of the final active set for  $n_{\mathsf{ref}}=3$.
These regions correspond to small magnitudes of the pressure gradient and flux, consistent with our previous work \cite{Bazon2026a,Codina2026}.

\begin{figure}[H]
\centering
\def\svgwidth{1.0\textwidth}
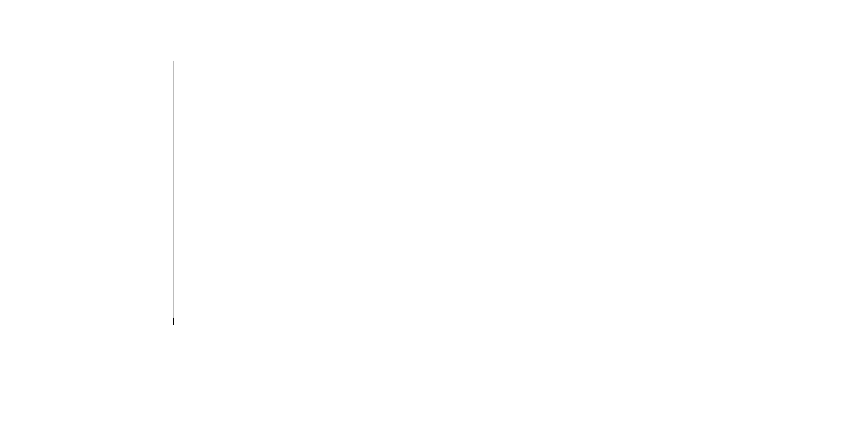
\caption{Errors in the recovered fields, in the assigned gradient data, and accumulated number of linear solves versus the number of constitutive pairs $\Ndata=2n_{\mathsf{ref}}^2$, for $n_h=40$ and $n_{\mathsf{ref}}\in\{3,9,17,33,65,129\}$.}
\label{fig:dr-t1-density}
\end{figure}

Figure~\ref{fig:dr-t1-density} quantifies the changes in field accuracy as the number of constitutive data pairs increases. 
In addition to the four data meshes considered above, we include $n_{\mathsf{ref}}=65$ and $129$, which are finer than the fixed data-driven mesh.
For $\zeta=0$, the error of the assigned gradient data decreases from approximately  $0.5$ at $n_{\mathsf{ref}}=3$ to approximately  $0.03$ at $n_{\mathsf{ref}}=129$, and the recovered-field errors also decrease.
For $n_{\mathsf{ref}}\leq33$, both the gradient and flux errors are smaller than the error of the assigned gradient data.
For $n_{\mathsf{ref}}\geq65$, the flux error remains slightly below the data error, whereas the gradient error becomes larger, for both reaction coefficients.
This behavior indicates a resolution-dependent accuracy plateau: increasing the density of the constitutive data eventually yields decreasing improvements when the data-driven mesh is held fixed. 
Moreover, Figure \ref{fig:dr-t1-density} also reports the accumulated number of linear solves, which decreases from $23$ to $1$ for $\zeta=0$ and from $12$ to $1$ for $\zeta=10^3$. 
For $n_{\mathsf{ref}}\ge65$, no violating elements are detected for $k=0$, and the stopping criterion is met after a single linear solve.
No additional computational cost was observed due to the admissibility condition constraint.

\subsubsection{Influence of the mesh resolution}

Motivated by the accuracy plateau in the preceding section, we now keep the constitutive data fixed while refining the data-driven mesh $\mathcal{T}_h$. 
Table~\ref{tab:dr-t1-mesh} reports the initial and final numbers of violating elements for $n_h\in\{40,80,160,320\}$, the four data meshes, and both reaction coefficients. 
At a fixed data-driven mesh resolution, the initial percentage of violating elements decreases as the reference data are refined.
For a fixed data mesh, however, refining $\mathcal{T}_h$ does not produce a systematic reduction in this percentage.

\begin{table}[H]
\centering
\small
\caption{Number and percentage of violating elements in the data-driven mesh at the initial unconstrained solve, and number of violations in the final reported iterate. Boxed values indicate unresolved violation cases.}
\label{tab:dr-t1-mesh}
\footnotesize
\setlength{\tabcolsep}{3pt}
\begin{tabular}{ccrrrrrrrrrrrr}
\toprule
 & & \multicolumn{3}{c}{$n_h=40$} & \multicolumn{3}{c}{$n_h=80$} & \multicolumn{3}{c}{$n_h=160$} & \multicolumn{3}{c}{$n_h=320$} \\
\cmidrule(lr){3-5}\cmidrule(lr){6-8}\cmidrule(lr){9-11}\cmidrule(lr){12-14}
$\zeta$ & $n_{\mathsf{ref}}$ & $k=0$ & \% & final & $k=0$ & \% & final & $k=0$ & \% & final & $k=0$ & \% & final \\
\midrule
\multirow{4}{*}{$0$} & 3 & 126 & 3.94 & 0 & 506 & 3.95 & \fbox{204} & 2136 & 4.17 & \fbox{2014} & 8464 & 4.13 & \fbox{3992} \\
 & 9 & 16 & 0.50 & 0 & 60 & 0.47 & 0 & 262 & 0.51 & \fbox{91} & 1091 & 0.53 & \fbox{295} \\
 & 17 & 10 & 0.31 & 0 & 16 & 0.13 & 0 & 82 & 0.16 & 0 & 316 & 0.15 & 0 \\
 & 33 & 2 & 0.06 & 0 & 10 & 0.08 & 0 & 22 & 0.04 & 0 & 73 & 0.04 & \fbox{14} \\
\hline
\multirow{4}{*}{$10^3$} & 3 & 200 & 6.25 & 0 & 799 & 6.24 & 0 & 3083 & 6.02 & 0 & 12382 & 6.05 & \fbox{92} \\
 & 9 & 18 & 0.56 & 0 & 28 & 0.22 & 0 & 80 & 0.16 & 0 & 436 & 0.21 & \fbox{164} \\
 & 17 & 10 & 0.31 & 0 & 16 & 0.13 & 0 & 66 & 0.13 & 0 & 244 & 0.12 & \fbox{92} \\
 & 33 & 2 & 0.06 & 0 & 10 & 0.08 & 0 & 19 & 0.04 & 0 & 68 & 0.03 & 0 \\
\bottomrule
\end{tabular}
\end{table}

The mesh size ratio also affects the robustness of the PDAS scheme. When the data-driven mesh is significantly finer than the data mesh, some computations may end with unresolved violations, as highlighted in Table~\ref{tab:dr-t1-mesh}.
For $\zeta=0$, this occurs for $n_{\mathsf{ref}}=3$ starting at $n_h=80$ and for $n_{\mathsf{ref}}=9$ starting at $n_h=160$.
For $\zeta=10^3$, all reported cases satisfy the criterion through $n_h=160$, but unresolved violations occur at $n_h=320$ for $n_{\mathsf{ref}}\leq17$.

\begin{figure}[H]
\centering
\def\svgwidth{1.0\textwidth}
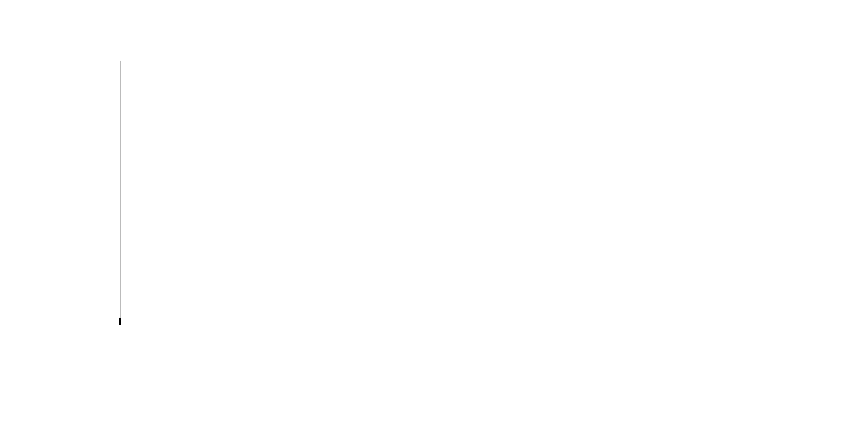
\caption{Errors in the recovered fields and assigned gradient data versus the characteristic size of the data-driven mesh, for $n_{\mathsf{ref}}=33$ and $n_h\in\{10,20,40,80,160\}$. The dotted vertical line marks the characteristic size $h_{\mathsf{ref}}$ of the data mesh.}
\label{fig:dr-t1-mesh}
\end{figure}

Figure~\ref{fig:dr-t1-mesh} shows the errors as the data-driven mesh is refined with $n_{\mathsf{ref}}=33$ fixed.
Initially, reducing $h$ improves all the recovered fields.
When the data-driven mesh becomes finer than the data mesh, however, several elements receive the same constitutive pair and further refinement has decreasing effects on the assigned-data approximation.
In the reported results, $\epsilon_{\etP}$ decreases from approximately $0.114$ at $n_h=10$ to $0.051$ at $n_h=40$, but only to $0.045$ at $n_h=160$.
The recovered gradient error likewise approaches a plateau of approximately $0.037$ from $n_h=80$ onward, while the errors in the primary field and flux decrease more gradually.

Together with Figure~\ref{fig:dr-t1-density}, these results reveal two complementary resolution limits. With a fixed data-driven mesh, increasing constitutive data density eventually exposes the discretization error; with a fixed data mesh, refining the data-driven mesh eventually exposes the limited spatial resolution of the assigned constitutive data. Thus, substantially improving accuracy requires an appropriate joint refinement of the data and computational meshes.

\subsubsection{Influence of noise amplitude}

We next examine the sensitivity to the noise amplitude $\delta_u$. Table~\ref{tab:dr-t1-noise} presents the initial percentage of violating elements for the four data meshes and noise levels up to $10^{-1}$. 
For $\delta_u\leq10^{-2}$, this percentage is almost insensitive to the noise amplitude.
The changes observed at $\zeta=0$ are from $3.94\%$ to $4.00\%$ for $n_{\mathsf{ref}}=3$ and from $0.31\%$ to $0.34\%$ for $n_{\mathsf{ref}}=17$; the other entries remain unchanged.
In this range, data sparsity affects the violation count more strongly than noise amplitude.
The boxed entries indicate the cases in which Newton's method fails.

\begin{table}[H]
\centering
\small
\caption{Percentage of violating elements at the first outer iteration for different noise amplitudes $\delta_u$ and data mesh resolutions $n_{\mathsf{ref}}$, with $n_h=40$. Boxed values indicate unresolved violation cases.}
\label{tab:dr-t1-noise}
\setlength{\tabcolsep}{4pt}
\begin{tabular}{ccccccccc}
\toprule
 & \multicolumn{4}{c}{$\zeta=0$} & \multicolumn{4}{c}{$\zeta=10^3$} \\
\cmidrule(lr){2-5}\cmidrule(lr){6-9}
$\delta_u$ & $n_{\mathsf{ref}}=3$ & $9$ & $17$ & $33$ & $n_{\mathsf{ref}}=3$ & $9$ & $17$ & $33$ \\
\midrule
$0$       & 3.94 & 0.50 & 0.31 & 0.06 & 6.25 & 0.56 & 0.31 & 0.06 \\
$10^{-3}$ & 3.94 & 0.50 & 0.31 & 0.06 & 6.25 & 0.56 & 0.31 & 0.06 \\
$10^{-2}$ & 4.00 & 0.50 & 0.34 & 0.06 & 6.25 & 0.56 & 0.31 & 0.06 \\
$10^{-1}$ & \fbox{4.34} & \fbox{0.41} & 0.34 & 0.06 & 6.31 & 0.56 & 0.31 & 0.06 \\
\bottomrule
\end{tabular}
\end{table}

\begin{figure}[H]
\centering
\def\svgwidth{1.0\textwidth}
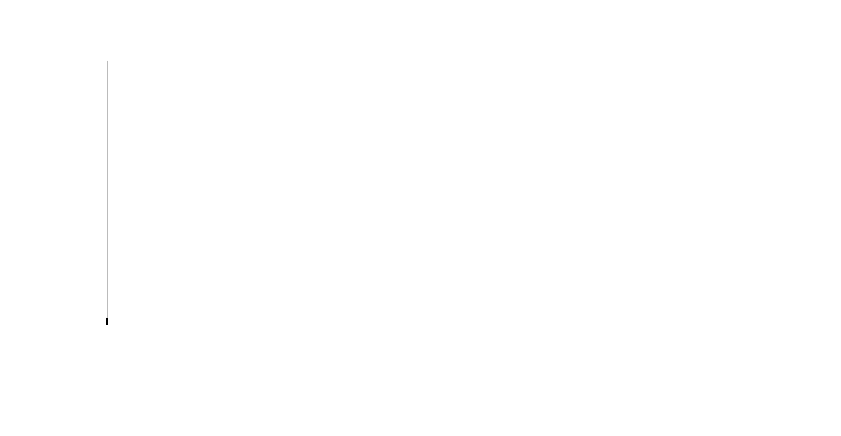
\caption{Errors in the recovered fields, in the assigned gradient data and number of linear solves as functions of the noise amplitude, for $n_{\mathsf{ref}}=33$ and $n_h=40$. Errors are evaluated at the final outer iteration.}
\label{fig:dr-t1-noise}
\end{figure}

Figure~\ref{fig:dr-t1-noise} reports the relative errors for $n_{\mathsf{ref}}=33$ over $0\leq\delta_u\leq0.3$, which shows that the noise affects the field accuracy.
The error of the assigned data increases with noise amplitude, and so do the recovered-field errors, although they remain below the data error in the plotted cases.
The flux error follows the error $\epsilon_{\Tilde{\bm{e}}}$ \eqref{eq:erro_etilde} more closely than the gradient error, and the primary-field error remains comparatively small, particularly for $\zeta=10^3$. In terms of computational cost, the PDAS scheme is nearly insensitive to the noise amplitude.

The same simulation was performed with ten independent noise realizations (seeds). The results show variations below $10\%$ in the gradient and flux errors for this data density, while the primary-field error for $\zeta=0$ remains below $0.015$. All converged runs finished with no violating elements. The PDAS scheme failed to converge in 7 out of 10 realizations for $n_{\mathsf{ref}}=3$ and in 3 out of 10 for $n_{\mathsf{ref}}=9$, both with $\delta_u = 10^{-1}$. These results indicate that the observed robustness depends on data density as well as noise level, whereas the accuracy depends on the quality of the assigned constitutive data.

\subsubsection{Thermodynamically inadmissible data near the origin}

In the preceding experiments, the perturbations defined in \eqref{eq:dr-data-noise} affect only the magnitudes of the reference gradient and flux fields. Consequently, all constitutive pairs satisfy the thermodynamic admissibility condition~\eqref{eq:thermo}, regardless of the noise amplitude $0\leq\delta_u<1$.
In practice, however, experimental measurements may also be affected by absolute errors, such as those associated with sensor noise floors. When the measured quantities have small magnitudes, such perturbations can modify their directions, potentially producing constitutive pairs that violate the admissibility condition.
This effect is particularly relevant near the origin of the constitutive space, where small absolute perturbations may substantially change the angle between the gradient and flux vectors.
For the analytical solution~\eqref{eq:dr-t1-mms}, 
the gradient vanishes at the center and at the four corners of $\Om$.
These regions are also associated with violations in the initial unconstrained data-driven solution for coarse data meshes,
even though all constitutive data pairs are admissible, as illustrated in Figure~\ref{fig:dr-t1-violations}.
We therefore investigate the ability of the constrained formulation
to recover thermodynamically admissible fields when the constitutive dataset itself contains inadmissible pairs.

\begin{figure}[H]
\centering
\def\svgwidth{\textwidth}
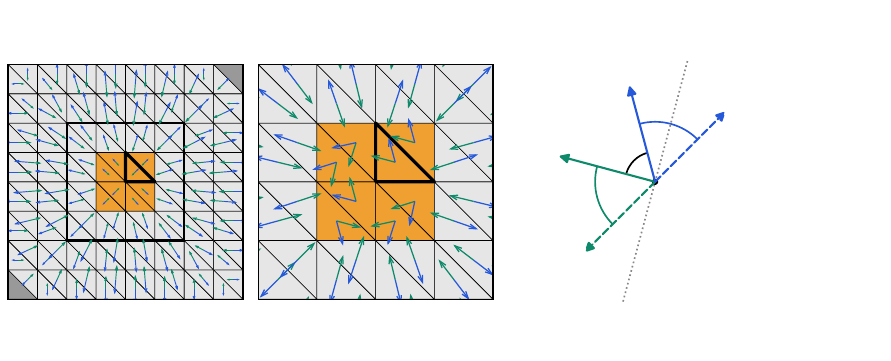
\caption{Selection and rotation of constitutive data pairs for $n_{\mathsf{ref}}=8$, $r=0.3$, and $\delta_v=0.5$. (a) Original admissible pairs, shown to scale, with selected elements highlighted in orange. (b) Directions of the rotated pairs within the region highlighted in (a). Constitutive pair associated with the marked element before (dashed) and after (solid) the rotation.}
\label{fig:dr-origin-rotation}
\end{figure}

To construct such data in a controlled manner, we set $\delta_u=0$ and select the reference elements whose gradient magnitudes are nonzero but sufficiently small,
\begin{equation}
\mathcal{T}_{\mathsf{rot}}
=
\left\{
K'\in\mathcal{T}_{\mathsf{ref}}:
0<\norm{\mathfrak{e}_{K'}}
<
r\max_{K''\in\mathcal{T}_{\mathsf{ref}}}
\norm{\mathfrak{e}_{K''}}
\right\},
\qquad 0<r<1.
\label{eq:dr-origin-selection}
\end{equation}
The parameter $r$ determines the magnitude threshold relative to the largest gradient magnitude in the dataset, thereby controlling the region in which the data are modified. Since $\diftensor=\eye$ and $\delta_u=0$, we have $\norm{\mathfrak{s}_{K'}}=\norm{\mathfrak{e}_{K'}}$, so the same elements would be selected using the flux
magnitude.
Null pairs are excluded because they automatically satisfy~\eqref{eq:thermo}. For the adopted triangulation, these 
occur in the two corner elements whose vertices lie entirely on $\G$, as shown in dark gray
in Figure~\ref{fig:dr-origin-rotation}(a).

For each $K'\in\mathcal{T}_{\mathsf{rot}}$, we modify the directions of the gradient and flux vectors while preserving their magnitudes. Let $\theta_{K'}\in(-\pi,\pi]$ denote the signed angle from $\mathfrak{e}_{K'}$ to $\mathfrak{s}_{K'}$. Since $\mathfrak{s}_{K'}=-\mathfrak{e}_{K'}$ before rotation, we take
$\theta_{K'}=\pi$. 
Denoting by $\mathbf{R}(\alpha)\in\R^{2\times2}$ the counterclockwise rotation matrix through an angle $\alpha$, the modified constitutive pair is defined by
\begin{equation}
\widehat{\mathfrak{e}}_{K'}
=
\mathbf{R}\left(
-\frac{\Delta\theta_{K'}}{2}
\right)\mathfrak{e}_{K'},
\qquad
\widehat{\mathfrak{s}}_{K'}
=
\mathbf{R}\left(
\frac{\Delta\theta_{K'}}{2}
\right)\mathfrak{s}_{K'},
\qquad
K'\in\mathcal{T}_{\mathsf{rot}},
\label{eq:dr-origin-rotation}
\end{equation}
where
\begin{equation}
\Delta\theta_{K'}=\varrho_{K'}\arccos\delta_v-\theta_{K'},
\end{equation}
with $\Delta\theta_{K'}$ represented in $(-\pi,\pi]$ and $0<\delta_v\le1$. 
The variable $\varrho_{K'}\in\{-1,1\}$ is sampled independently for each selected element, with equal probabilities, to determine the direction of the rotation.

By construction, the rotated pair satisfies
\begin{equation}
\frac{
\widehat{\mathfrak{s}}_{K'}
\cdot\widehat{\mathfrak{e}}_{K'}
}{
\norm{\widehat{\mathfrak{s}}_{K'}}
\norm{\widehat{\mathfrak{e}}_{K'}}
}
=\delta_v>0,
\label{eq:dr-origin-cos}
\end{equation}
and therefore violates the thermodynamic admissibility
condition~\eqref{eq:thermo}. The parameter $\delta_v$ controls the severity of this violation through the normalized flux-gradient inner product. For $\delta_v\ll1$, the modified vectors are nearly orthogonal, corresponding to a weak violation. As $\delta_v$ approaches unity, the vectors become nearly parallel, with $\delta_v=1$ representing the strongest violation. Constitutive pairs associated
with elements outside $\mathcal{T}_{\mathsf{rot}}$ remain unchanged.

Unlike the preceding multiplicative perturbations,
this construction preserves the magnitudes of the
constitutive variables and introduces inadmissibility
exclusively through changes in their directions. Figure~\ref{fig:dr-origin-rotation} illustrates the selection and rotation procedure for a coarse data mesh.

\begin{figure}[H]
\centering
\def\svgwidth{0.8\textwidth}
\begingroup%
  \makeatletter%
  \providecommand\color[2][]{%
    \errmessage{(Inkscape) Color is used for the text in Inkscape, but the package 'color.sty' is not loaded}%
    \renewcommand\color[2][]{}%
  }%
  \providecommand\transparent[1]{%
    \errmessage{(Inkscape) Transparency is used (non-zero) for the text in Inkscape, but the package 'transparent.sty' is not loaded}%
    \renewcommand\transparent[1]{}%
  }%
  \providecommand\rotatebox[2]{#2}%
  \newcommand*\fsize{\dimexpr\f@size pt\relax}%
  \newcommand*\lineheight[1]{\fontsize{\fsize}{#1\fsize}\selectfont}%
  \ifx\svgwidth\undefined%
    \setlength{\unitlength}{1000bp}%
    \ifx\svgscale\undefined%
      \relax%
    \else%
      \setlength{\unitlength}{\unitlength * \real{\svgscale}}%
    \fi%
  \else%
    \setlength{\unitlength}{\svgwidth}%
  \fi%
  \global\let\svgwidth\undefined%
  \global\let\svgscale\undefined%
  \makeatother%
  \begin{picture}(1,0.407)%
    \lineheight{1}%
    \setlength\tabcolsep{0pt}%
    \put(0,0){\includegraphics[width=\unitlength,page=1]{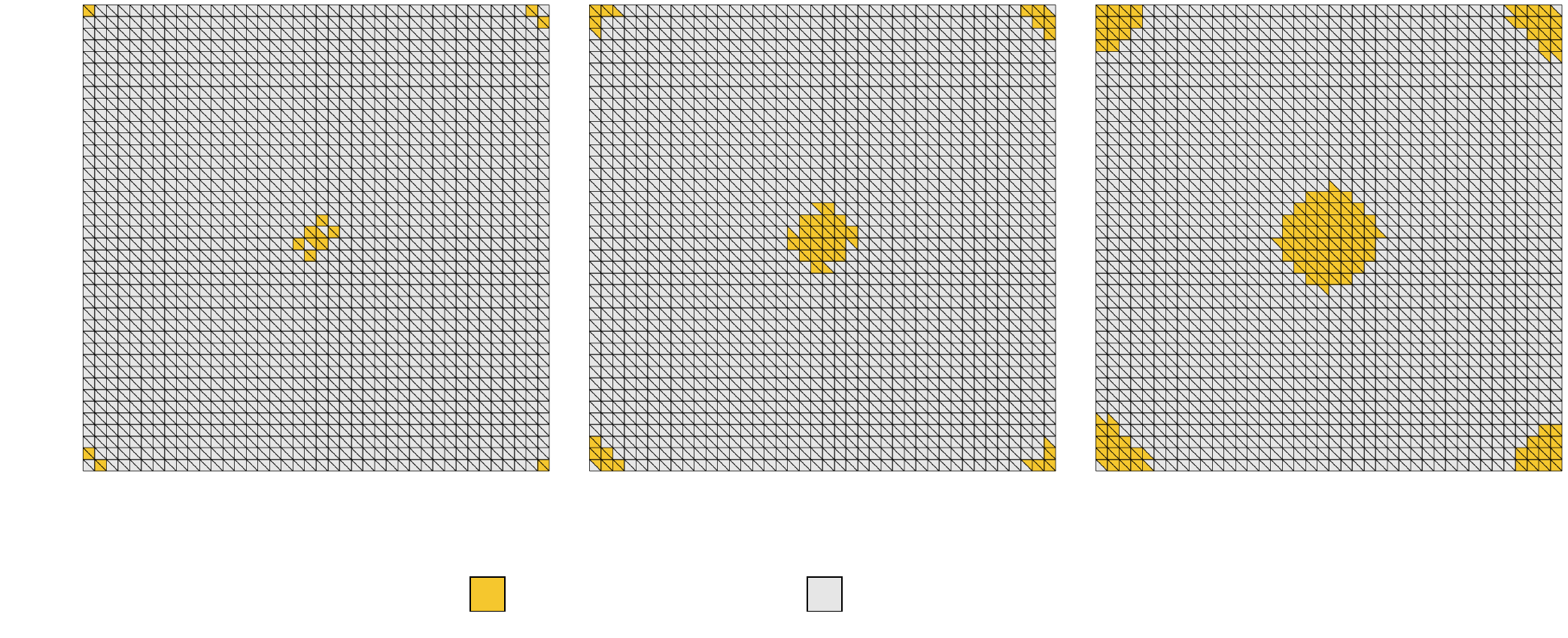}}%
    \put(0.2015,0.068){\makebox(0,0)[t]{\lineheight{1.25}\smash{\begin{tabular}[t]{c}{\small (a) $r=0.1$}\end{tabular}}}}%
    \put(0.5245,0.068){\makebox(0,0)[t]{\lineheight{1.25}\smash{\begin{tabular}[t]{c}{\small (b) $r=0.2$}\end{tabular}}}}%
    \put(0.8475,0.068){\makebox(0,0)[t]{\lineheight{1.25}\smash{\begin{tabular}[t]{c}{\small (c) $r=0.3$}\end{tabular}}}}%
    \put(0.338,0.02){\makebox(0,0)[lt]{\lineheight{1.25}\smash{\begin{tabular}[t]{l}{\small $\stP\cdot\etP>0$}\end{tabular}}}}%
    \put(0.553,0.02){\makebox(0,0)[lt]{\lineheight{1.25}\smash{\begin{tabular}[t]{l}{\small elements of $\mathcal T_h$}\end{tabular}}}}%
  \end{picture}%
\endgroup%

\caption{Spatial distribution of the data-driven mesh elements receiving inadmissible constitutive data ($\stP\cdot\etP>0$, yellow), for
$n_{\mathsf{ref}}=33$, $n_h=40$, and $\zeta=0$.
Figures (a) to (c) correspond to $r=0.1$, $0.2$ and $0.3$, respectively. The identified elements are independent of $\delta_v$.}
\label{fig:dr-t1-origin-inc}
\end{figure}

For the numerical experiments, we set $n_{\mathsf{ref}}=33$, $n_h=40$, $r\in\{0.1,0.2,0.3\}$, and $\delta_v\in\{10^{-2},0.5,1\}$. Both reaction coefficients are considered, and the PDAS scheme is applied using the algorithmic parameters listed in Table~\ref{tab:dr-t1-params}.
The modified constitutive pairs are transferred
to the data-driven mesh through the nearest-centroid
assignment described previously. Consequently,
the assigned fields violate~\eqref{eq:thermo}
on elements that receive rotated data pairs. These elements are concentrated near the points
where the analytical gradient vanishes,
and their number increases with $r$, as illustrated in Figure~\ref{fig:dr-t1-origin-inc}.

\begin{figure}[H]
\centering
\def\svgwidth{1.0\textwidth}
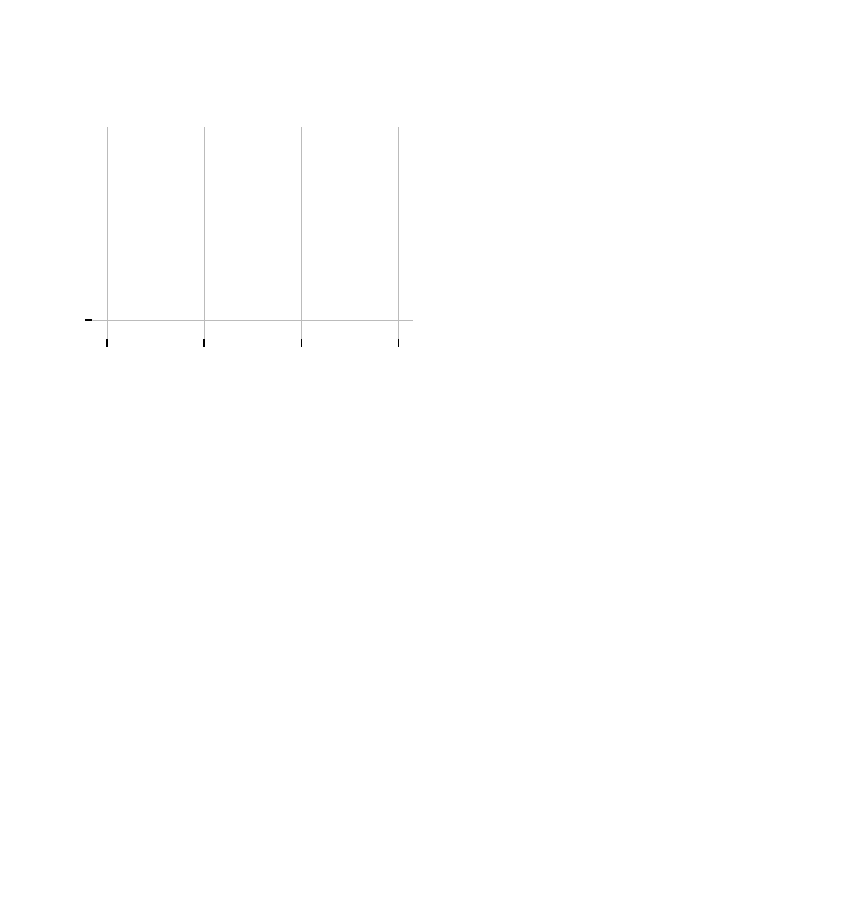
\caption{
Errors in the recovered fields and in the assigned gradient data, accumulated number of linear solves, and percentage of initially violating elements as functions of $r$, for $n_{\mathsf{ref}}=33$ and $n_h=40$.
Figures (a), (c) and (e) correspond to $\zeta=0$, whereas (b), (d) and (f) correspond to $\zeta=10^3$, for $\delta_v=10^{-2}$, $0.5$ and $1$, respectively. The case $r=0$ corresponds to admissible data, and the asterisk indicates a Newton failure.}
\label{fig:dr-t1-origin-errors}
\end{figure}

Figure~\ref{fig:dr-t1-origin-errors} summarizes the numerical results for both reaction coefficients.
The relative errors in the recovered fields, the error in the assigned gradient data, the accumulated number of linear solves, and the percentage of initially violating elements are reported as functions of $r$, for the three values of $\delta_v$.

The error in the recovered primary field $\uPh$ remains of the same order of magnitude throughout the investigated parameter range.
A similar behavior is observed for the recovered gradient $\ePh$ and flux $\sPh$.
For all three fields, the errors change only marginally up to $r=0.2$. At $r=0.3$, a moderate increase is observed, particularly for larger values of $\delta_v$.
This increase follows the error of the assigned constitutive data and remains limited because the modified pairs have relatively small magnitudes.

In contrast, the percentage of elements violating the thermodynamic admissibility condition in the initial unconstrained solution depends more strongly on both $r$ and $\delta_v$.
Moreover, it increases as the selected region expands and the imposed directional perturbations become more severe.
This effect is less pronounced in the presence of the reaction term.

Despite these initial violations, the PDAS scheme requires almost the same number of outer iterations and linear solves to restore admissibility as in the case of admissible data ($r=0$).
The exception is the case $\zeta=0$, $r=0.3$ and $\delta_v=1$, for which Newton's method fails to converge during one of the outer iterations, as indicated by an asterisk in Figure~\ref{fig:dr-t1-origin-errors}.
This case consequently requires additional linear solves.
Notably, no elements violating the criterion remain at the final reported iteration in any of the investigated cases.

\begin{figure}[H]
\centering
\def\svgwidth{0.85\textwidth}
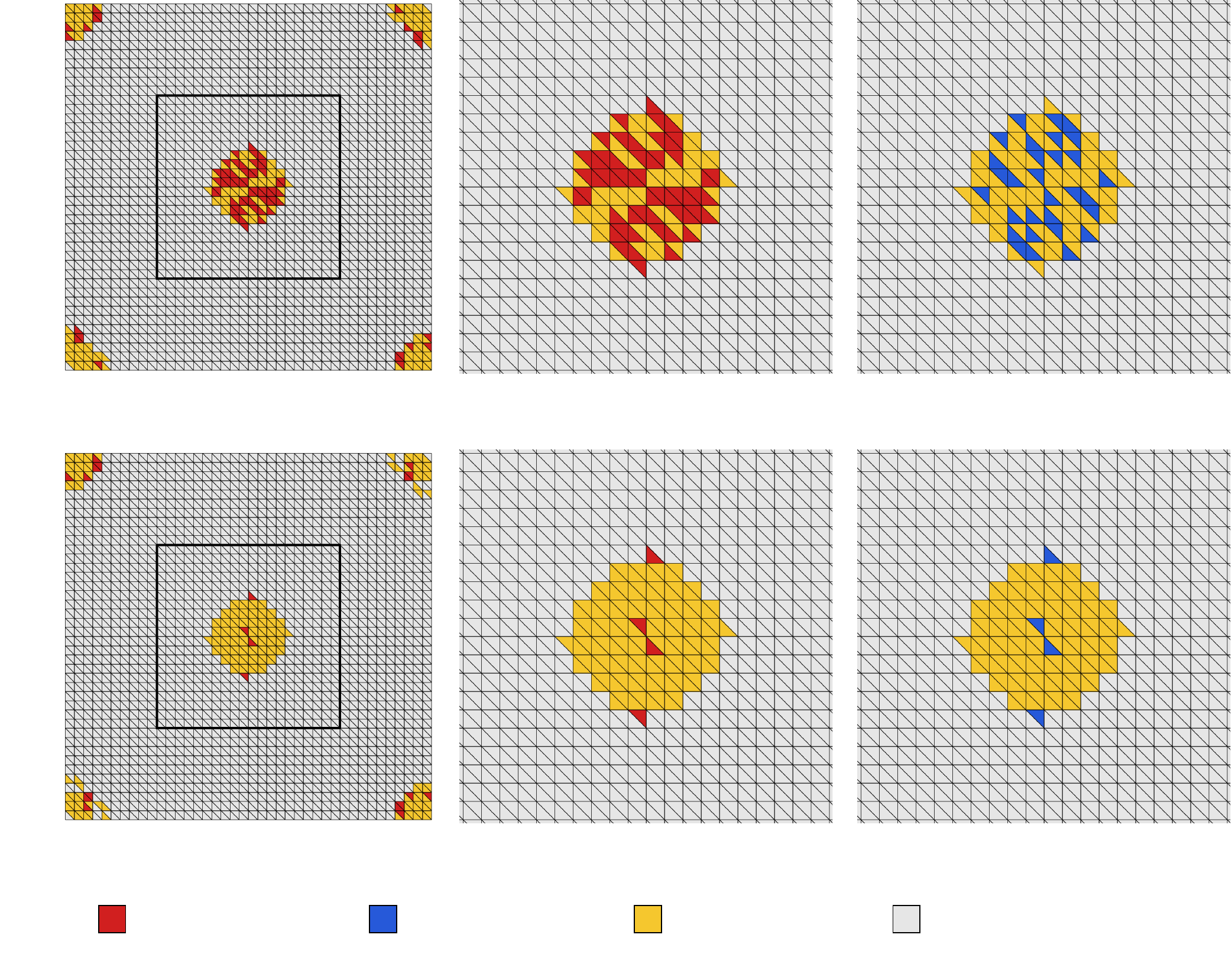
\caption{
Spatial distributions of elements in $\mathcal{T}_h$ receiving inadmissible constitutive data (yellow), elements violating the thermodynamic admissibility condition in the initial unconstrained solution (red), and elements belonging to the final active set (blue), for $n_{\mathsf{ref}}=33$, $n_h=40$, $r=0.3$, and $\delta_v=1$.
Figures (a) to (c) correspond to $\zeta=0$, and Figures (d) to (f) to $\zeta=10^3$.
Figures (a) and (d) show the whole domain at $k=0$, with the square indicating the central zoom region.
Figures (b) and (e) show the corresponding initial distributions within this region, whereas Figures (c) and (f) show the final active sets.
}
\label{fig:dr-t1-origin}
\end{figure}

To further examine the spatial enforcement of the constraint, Figure~\ref{fig:dr-t1-origin} compares the regions containing inadmissible constitutive data, the elements violating the condition in the initial unconstrained solution, and the final active set for $r=0.3$ and $\delta_v=1$.

These results indicate that the proposed PDAS strategy can recover thermodynamically admissible physical fields even when part of the assigned constitutive dataset is inadmissible. For the investigated configurations, the resulting loss of accuracy is moderate, and the computational effort generally remains comparable to that required with admissible data. The results therefore support the effectiveness of the active-set formulation in handling localized thermodynamic inadmissibility in noisy or perturbed constitutive datasets.

\clearpage

\subsection{Vector problem: linear elasticity -- the Kirsch benchmark}

We consider the classical Kirsch problem of an infinite plate containing a circular hole of radius $R$ and subjected, at infinity, to a uniform uniaxial tensile stress $T$ \cite{Duan2014,ZambranoCarrillo2024}. The material is homogeneous, isotropic, and linearly elastic, under plane stress conditions.

\begin{figure}[H]
\centering
\includegraphics[width=0.5\linewidth]{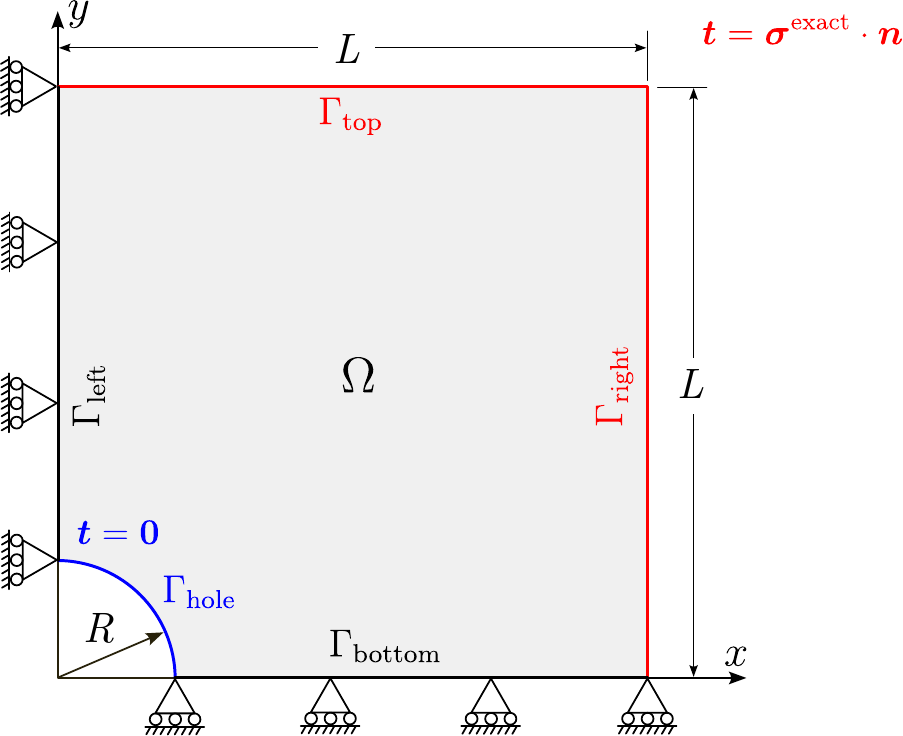}
\caption{Finite computational domain and boundary conditions for the Kirsch problem.}
\label{fig:KirschProblem}
\end{figure}

Due to the symmetry of the problem, only one quarter of the plate is considered. For numerical treatment, the infinite domain is truncated to a finite computational domain $\Omega$. Its boundary is decomposed as
\begin{equation}
\G =
\Gamma_{\text{top}}
\cup \Gamma_{\text{right}}
\cup \Gamma_{\text{bottom}}
\cup \Gamma_{\text{hole}}
\cup \Gamma_{\text{left}}.
\end{equation}
As illustrated in Figure~\ref{fig:KirschProblem}, the boundaries $\Gamma_{\text{top}}$ and $\Gamma_{\text{right}}$ are subjected to traction obtained from the exact Kirsch solution (\ref{sec:analytical_kirsch_solution}). Symmetry conditions are imposed on $\Gamma_{\text{left}}$ and $\Gamma_{\text{bottom}}$, whereas
the boundary of the circular hole, $\Gamma_{\text{hole}}$, is traction-free. The resulting boundary conditions are
\begin{align}
u_x &= 0
&& \text{on } \Gamma_{\text{left}}, \\
u_y &= 0
&& \text{on } \Gamma_{\text{bottom}}, \\
\bm{t} &= \bm{0}
&& \text{on } \Gamma_{\text{hole}}, \\
\bm{t} &= \bm{\sigma}^{\text{exact}} \bm{n}
&& \text{on } \Gamma_{\text{top}}\cup\Gamma_{\text{right}},
\end{align}
where $\bm{n}$ denotes the outward unit normal vector and $\bm{\sigma}^{\text{exact}}$ is the analytical stress field of the Kirsch problem.

\subsubsection{Generation of constitutive data and finite element mesh}
\label{sec:initial_data_coordinates}

To construct the constitutive dataset, the analytical Kirsch solution is sampled at a prescribed set of spatial coordinates in $\Om$. The sampling points are distributed along concentric circular arcs centered at the hole. The radial resolution is controlled by the number of layers $N_\ell$, whereas $h_s$ controls the approximate spacing between neighboring points along each arc.

Let
\begin{equation}
\mathcal{X}_0
=
\left\{
\bm{x}_k=(x_k,y_k)
\right\}_{k=1}^{N_p}
\subset \Om
\end{equation}
denote the set of $N_p$ sampling coordinates. At each $\bm{x}_k\in\mathcal{X}_0$, we evaluate the analytical strain and stress fields to obtain the constitutive pair
\begin{equation}
\bm{z}_k^{\text{exact}}
=
\left(
\bm{\varepsilon}^{\text{exact}}(\bm{x}_k),
\bm{\sigma}^{\text{exact}}(\bm{x}_k)
\right).
\label{eq:zk_analytical}
\end{equation}
The unperturbed reference dataset is therefore given by
\begin{equation}
\mathfrak D_{\mathsf{ref}}
=\{\mathbf z_k^{\mathrm{exact}}\}_{k=1}^{\Ndata},
\qquad \Ndata=N_p.
\label{eq:kirsch_reference_dataset}
\end{equation}

For the numerical solution, the computational domain is discretized using a conforming triangular finite element mesh $\mathcal{T}_h$, generated with \texttt{Gmsh}. The mesh is locally refined near $\Gamma_{\text{hole}}$, with progressively larger elements toward the outer boundaries. 

\begin{figure}[H]
    \centering
    \begin{subfigure}[t]{0.49\textwidth}
        \centering
        \includegraphics[width=0.67\linewidth]
        {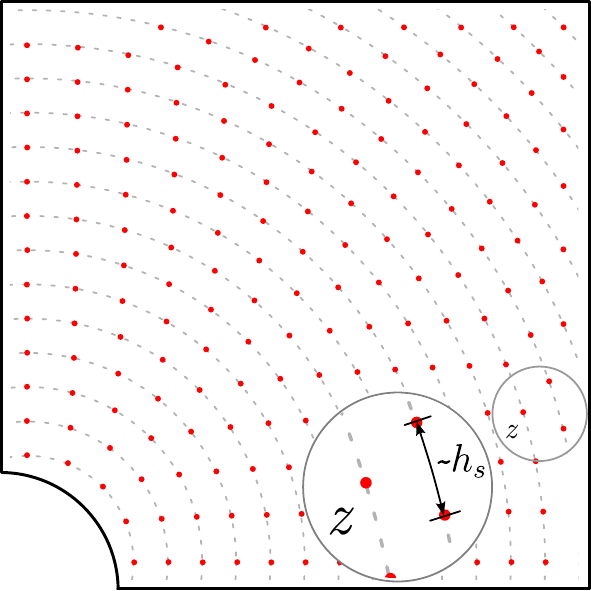}
        \caption{Sampling coordinates along concentric
        circular arcs, with $N_\ell=20$, $h_s=0.5$, and $N_p=188$.}
        \label{fig:DDCM_initial_data_coordinates}
    \end{subfigure}
    \hfill
    \begin{subfigure}[t]{0.49\textwidth}
        \centering
        \includegraphics[width=0.67\linewidth]
        {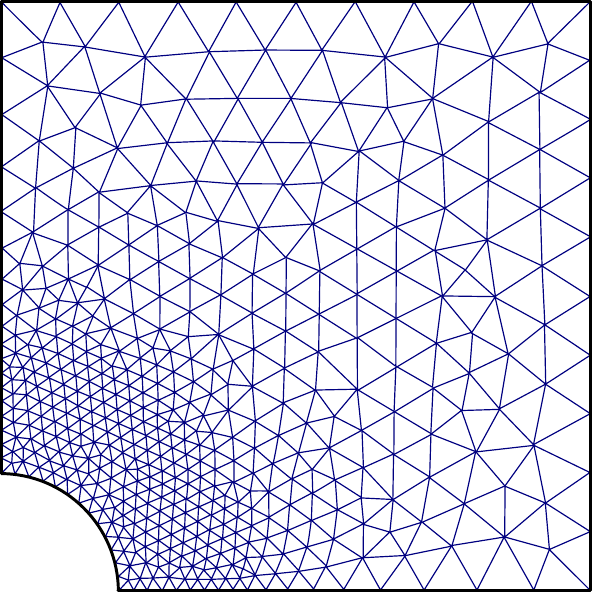}
        \caption{Conforming triangular finite element mesh with local refinement near the circular hole, containing $N_e=948$ elements.}
        \label{fig:DDCM_elas_meshing}
    \end{subfigure}
    \caption{Constitutive data sampling and finite element discretization for the Kirsch benchmark.}
    \label{fig:DDCM_data_and_mesh}
\end{figure}

The sampling coordinates in $\mathcal{X}_0$ are generated independently of $\mathcal{T}_h$ and generally do not coincide with its nodes or element centroids. Figure~\ref{fig:DDCM_data_and_mesh} illustrates a representative set of sampling coordinates and a finite element mesh.

\subsubsection{Perturbation of constitutive data}

To investigate the influence of material-data uncertainty, multiplicative Gaussian perturbations are applied to the independent components of the sampled strain and stress tensors. For the sample at $\mathbf{x}_k$, the perturbed components are given by
\begin{align}
\widetilde{\varepsilon}_{ij}(\mathbf x_k; \delta)
&=\varepsilon_{ij}^{\mathrm{exact}}(\mathbf x_k)
 (1+\eta_{ij,k}^{\varepsilon}),\\
\widetilde{\sigma}_{ij}(\mathbf x_k; \delta)
&=\sigma_{ij}^{\mathrm{exact}}(\mathbf x_k)
 (1+\eta_{ij,k}^{\sigma}),
\end{align}
where $i,j\in\{x,y\}$ and the random variables are independently sampled according to
\begin{equation}
\eta_{ij,k}^{\varepsilon},\eta_{ij,k}^{\sigma}
\sim\mathcal N(0,\delta^2).
\end{equation}
Here, $\delta\geq0$ denotes the standard deviation of the relative perturbation, distinct from the uniform-noise amplitude $\delta_u$ used in the scalar experiments.
Tensor symmetry is preserved by assigning the same perturbed value to the $xy$ and $yx$ components. We denote the resulting sampled pair by
\begin{equation}
\mathbf z_k(\delta)
=\left(\widetilde{\eps}(\mathbf x_k;\delta),
        \widetilde{\sig}(\mathbf x_k;\delta)\right),
\end{equation}
and the dataset used in the corresponding DDCM calculation by
\begin{equation}
\mathfrak D(\delta)
=\{\mathbf z_k(\delta)\}_{k=1}^{\Ndata},
\qquad \Ndata=N_p.
\label{eq:kirsch_perturbed_dataset}
\end{equation}
Thus, $\mathfrak D(0)=\mathfrak D_{\mathsf{ref}}$.

\subsubsection{Controlled mechanical inadmissibility}

To investigate the effect of inadmissible constitutive samples, we consider a controlled perturbation of a prescribed fraction of $\mathfrak D_{\mathsf{ref}}$. Unlike the Gaussian perturbation above, this construction is designed to produce negative stress--strain contractions, violating the mechanical admissibility condition (see Section \ref{sec:mesh_adm_cond}).

For a nonzero reference pair $\mathbf z_k^{\mathrm{exact}}$, define its normalized stress--strain contraction by
\begin{equation}
\bar{q}_k^{\mathrm{exact}}
=\frac{\sig^{\mathrm{exact}}(\mathbf x_k):\eps^{\mathrm{exact}}(\mathbf x_k)}
{\norm{\sig^{\mathrm{exact}}(\mathbf x_k)}
 \norm{\eps^{\mathrm{exact}}(\mathbf x_k)}}.
\label{eq:normalized_thermodynamic_quantity}
\end{equation}
Nonnegative values are compatible with the adopted mechanical admissibility inequality, whereas negative values violate it. For a prescribed parameter $\delta_v>0$, we set the target contraction to
\begin{equation}
q_k^{\mathrm{target}}
=-\delta_v\,
\norm{\sig^{\mathrm{exact}}(\mathbf x_k)}
\norm{\eps^{\mathrm{exact}}(\mathbf x_k)},
\label{eq:thermodynamic_target}
\end{equation}
and define the required change by
\begin{equation}
\Delta q_k
=q_k^{\mathrm{target}}
-\sig^{\mathrm{exact}}(\mathbf x_k):\eps^{\mathrm{exact}}(\mathbf x_k).
\label{eq:thermodynamic_delta_q}
\end{equation}
The parameter $\delta_v$ controls the magnitude of the prescribed negative contraction relative to the norms of the original tensors; it does not, in general, equal the normalized contraction of the tensors after perturbation.

Only the $xx$ components of the strain and stress are modified, with the remaining components unchanged.
The desired change $\Delta q_k$ is divided equally between the sequential stress and strain updates.
First, the stress component is modified according to
\begin{equation}
\widehat{\sigma}_{xx}(\mathbf x_k)
=\sigma_{xx}^{\mathrm{exact}}(\mathbf x_k)
 (1+\eta_k^{\sigma}),
\qquad
\eta_k^{\sigma}
=\frac{\Delta q_k}
{2\sigma_{xx}^{\mathrm{exact}}(\mathbf x_k)
  \varepsilon_{xx}^{\mathrm{exact}}(\mathbf x_k)}.
\label{eq:thermodynamic_sigma_pert}
\end{equation}
The strain component is then updated using the modified stress as
\begin{equation}
\widehat{\varepsilon}_{xx}(\mathbf x_k)
=\varepsilon_{xx}^{\mathrm{exact}}(\mathbf x_k)
 (1+\eta_k^{\varepsilon}),
\qquad
\eta_k^{\varepsilon}
=\frac{\Delta q_k}
{2\widehat{\sigma}_{xx}(\mathbf x_k)
  \varepsilon_{xx}^{\mathrm{exact}}(\mathbf x_k)}.
\label{eq:thermodynamic_epsilon_pert}
\end{equation}
Then, the resulting constitutive pair
\begin{equation}
\widehat{\mathbf z}_k
=\bigl(\widehat{\eps}(\mathbf x_k),
        \widehat{\sig}(\mathbf x_k)\bigr)
\end{equation}
satisfies
\begin{equation}
\widehat{\sig}(\mathbf x_k):\widehat{\eps}(\mathbf x_k)
=q_k^{\mathrm{target}}<0.
\label{eq:kirsch_inadmissible_pair}
\end{equation}

The relative changes needed to reach this target are measured by
\begin{equation}
\chi_k=\max\{\lvert\eta_k^{\sigma}\rvert,
              \lvert\eta_k^{\varepsilon}\rvert\}.
\label{eq:thermodynamic_susceptibility}
\end{equation}
Eligible samples are ranked by increasing $\chi_k$, and the prescribed fraction with the smallest values is selected for modification. In this sense, the selected samples are those for which the target negative contraction can be attained with the smallest maximum relative change in the two modified components. We denote the resulting dataset, after replacing these selected pairs and retaining the remaining reference pairs, by $\mathfrak D_{\mathsf{inad}}$. This dataset is used separately from the Gaussian-perturbation experiments.

\subsubsection{Numerical results}

In the following experiments, the computational domain has side length $L=5$\,m, the hole radius is $R=1$\,m, and the remote tensile stress is $T=1$\,MPa. The material is characterized by Young's modulus $E=210$\,GPa and Poisson's ratio $\nu=0.3$.

To assess accuracy, we reuse the relative $L^2(\Om)$ error defined in \eqref{eq:relative_error_L2}, now with $\vartheta\in\{\uu,\eps,\sig\}$ and $\vartheta$ denoting the corresponding analytical Kirsch field. The numerical field $\vartheta_h(\delta)$ is the recovered DDCM approximation, and $\epsilon_{\vartheta}(\delta)$ is its relative error. The parameter $\delta$ denotes the Gaussian perturbation standard deviation, with $\delta=0$ for unperturbed data.

To quantify the spatial distribution of the approximation error, we additionally introduce the percentage contribution of an element $K\in\mathcal T_h$ as
\begin{equation}
C_{\vartheta,K}(\delta)
=100\,
\frac{\norm{\vartheta_h(\delta)-\vartheta}_{L^2(K)}^2}
{\norm{\vartheta_h(\delta)-\vartheta}_{L^2(\Om)}^2},
\qquad \vartheta\in\{\uu,\eps,\sig\}.
\label{eq:elementwise_error_contribution}
\end{equation}
By construction, $\sum_{K\in\mathcal T_h}C_{\vartheta,K}(\delta)=100\,\%$. This measure identifies mesh regions contributing most strongly to the global squared error.
\vspace{0.5cm}

\noindent
\textit{Influence of constitutive data density.}
We first consider unperturbed data, $\delta=0$, and investigate the influence of $\Ndata$ on the accuracy of the DDCM solution. The finite element mesh is kept fixed at a refinement factor of $50$, hereafter denoted by \texttt{Mesh 50}, whereas the constitutive dataset is progressively refined. The objective is to examine how the DDCM approximation changes as the sampled constitutive information becomes denser.

\begin{figure}[H]
\centering
\def\svgwidth{0.5\textwidth}
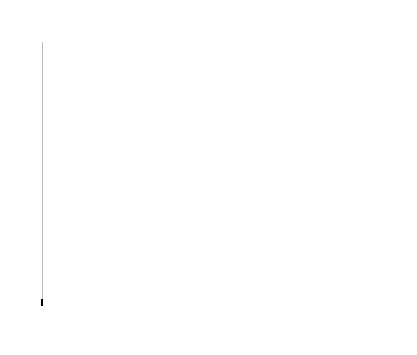
\caption{Errors $\epsilon_{\vartheta}(0)$, $\vartheta\in\{\uu,\eps,\sig\}$, and accumulated number of linear solves versus $\Ndata=N_p$.}
\label{fig:ddcm_convergence_Nd_increased}
\end{figure}

Figure~\ref{fig:ddcm_convergence_Nd_increased} reports the relative errors $\epsilon_{\vartheta}(0)$ for the sampling strategy illustrated in Figure~\ref{fig:DDCM_initial_data_coordinates}. Starting from $N_\ell=20$ and $h_s=0.5$, each refinement doubles $N_\ell$ and halves $h_s$, thereby increasing $\Ndata$ and defining datasets denoted by \texttt{Set 1} to \texttt{Set 5}, respectively. The figure also shows the accumulated number of linear solves.

As $\Ndata$ increases, the reported number of linear solves decreases from $14$ to $1$. The errors in displacement, strain, and stress generally decrease and eventually approach a plateau, although small oscillations are observed, particularly for displacement. The plateau suggests that, with a fixed finite element mesh, further data refinement produces only marginal improvements. The observed errors may reflect the finite element approximation and the discrete spatial assignment of material data; they should not be attributed purely to the lack of coincidence between sampling points and element centroids. 

\begin{figure}[H]
\centering
\def\svgwidth{\textwidth}
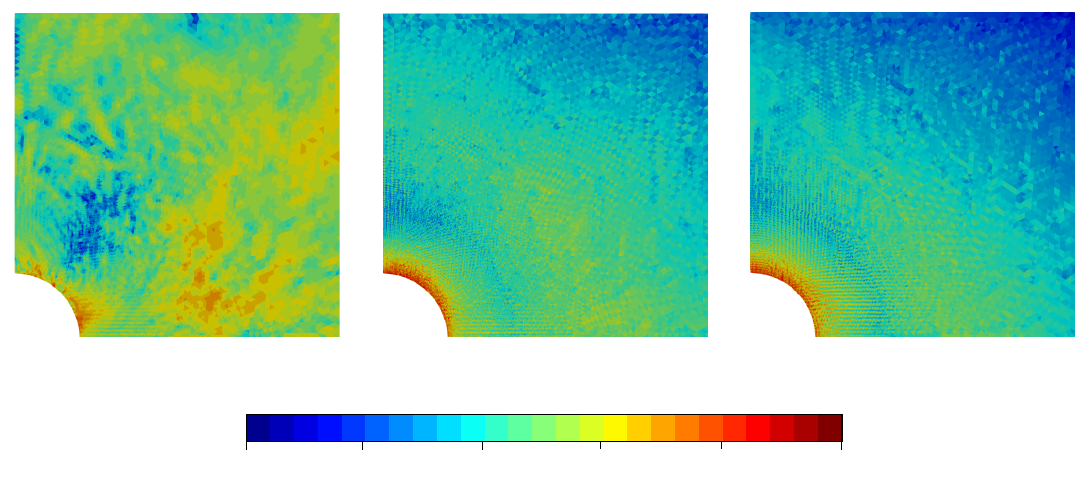
\caption{Spatial distribution of the elementwise percentage contributions
$C_{\vartheta,K}(0)$, $\vartheta\in\{\uu,\eps,\sig\}$,
to the squared relative errors.}
\label{fig:ddcm_convergence_Nd_increasedii}
\end{figure}

\begin{figure}[H]
\centering
\def\svgwidth{\textwidth}
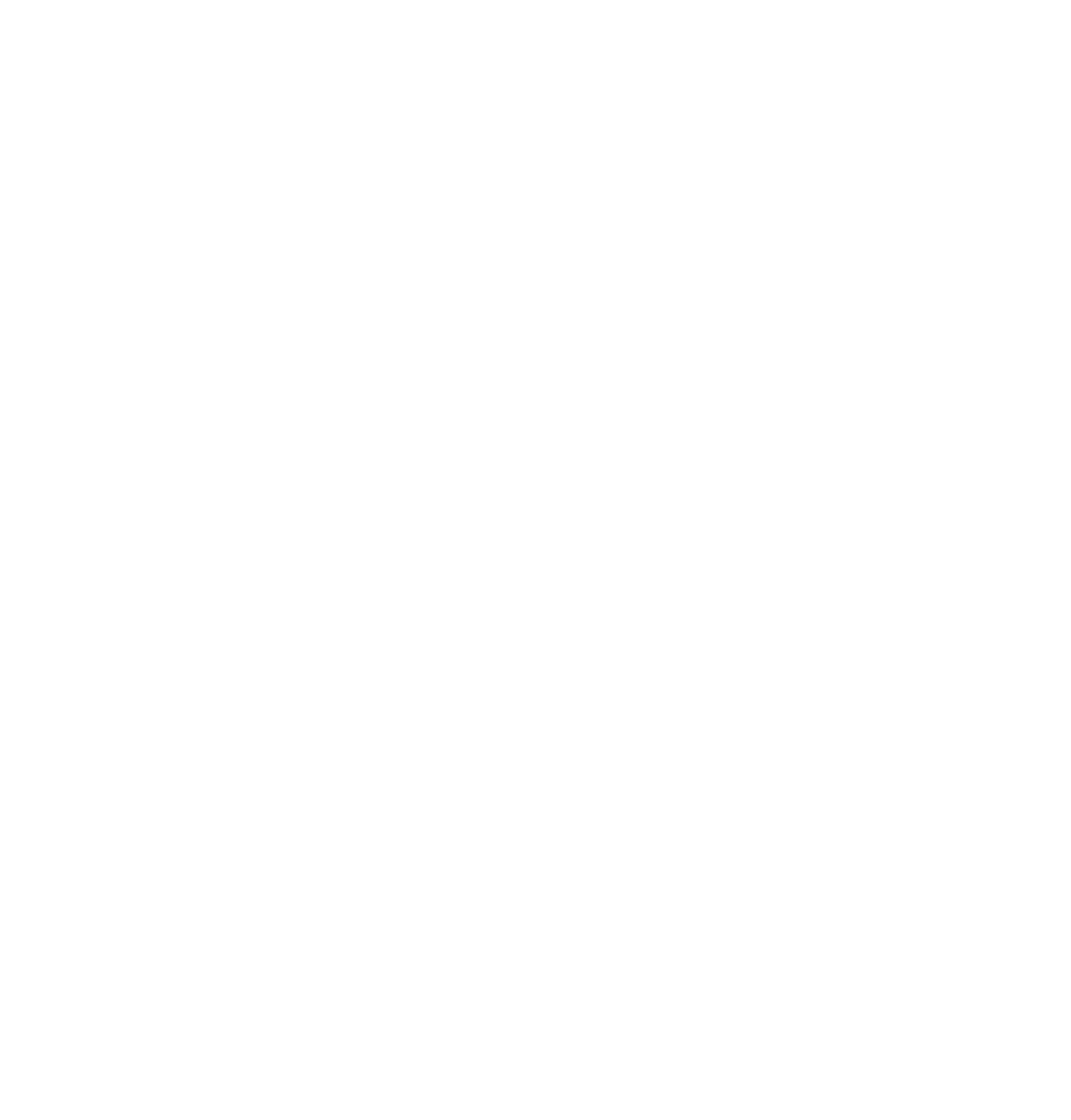
\caption{Comparison of analytical and DDCM fields for the unperturbed Kirsch benchmark using \texttt{Mesh 50}, \texttt{Set 1} and \texttt{Set 4}.}
\label{fig:ddcm_fields_unperturbed}
\end{figure}

Figure~\ref{fig:ddcm_convergence_Nd_increasedii} shows the elementwise error contributions for the constitutive dataset labeled \texttt{Set 4}. The strain and stress errors are concentrated near the circular hole, where the analytical solution has strong spatial gradients, whereas the displacement error extends over a broader region. Figure~\ref{fig:ddcm_fields_unperturbed} compares the analytical and recovered fields for \texttt{Set 1} and \texttt{Set 4}. The results reproduce the principal spatial features of the Kirsch solution, including the stress concentration around the hole.

\begin{figure}[H]
\centering
\def\svgwidth{0.5\textwidth}
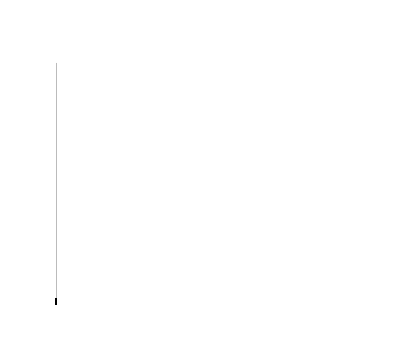
\caption{Errors $\epsilon_{\vartheta}(0)$, $\vartheta\in\{\uu,\eps,\sig\}$, under refinement of the finite element mesh $\mathcal T_h$, with the constitutive dataset \texttt{Set 4} fixed.}
\label{fig:ddcm_mesh_convergence}
\end{figure}

\noindent
\textit{Influence of finite element mesh refinement.}
To distinguish the effect of spatial discretization from that of data density, we keep the unperturbed dataset \texttt{Set 4} fixed and refine $\mathcal T_h$. Figure~\ref{fig:ddcm_mesh_convergence} reports $\epsilon_{\vartheta}(0)$ for mesh-refinement factors ranging from $10$ to $100$. As the mesh is refined, all three errors approach a nearly mesh-independent regime, indicating that further refinement yields only limited improvement for the fixed dataset. This behavior is consistent with the accuracy limits observed in the scalar experiments: once one discretization is sufficiently fine, the other sources of approximation error become more significant.

\vspace{0.5cm}

\begin{figure}[H]
\centering
\def\svgwidth{0.5\textwidth}
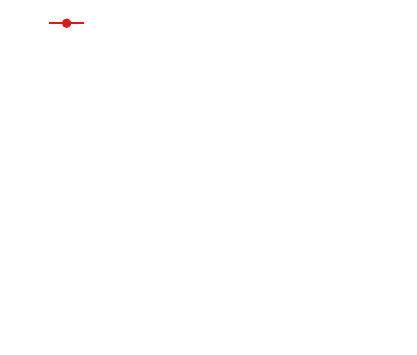
\caption{Errors $\epsilon_{\vartheta}(\delta)$, $\vartheta\in\{\uu,\eps,\sig\}$, versus the standard deviation $\delta$ of the Gaussian constitutive-data perturbations.}
\label{fig:ddcm_convergence_deltai}
\end{figure}

\noindent
\textit{Influence of Gaussian data perturbations.}
We next study the sensitivity to the perturbation standard deviation $\delta>0$ while keeping \texttt{Set 4} and \texttt{Mesh 50} fixed. Figure~\ref{fig:ddcm_convergence_deltai} reports the relative errors $\epsilon_{\vartheta}(\delta)$ with respect to the exact Kirsch fields. The errors generally increase as the data perturbations become stronger, indicating increasing discrepancies between the recovered and reference solutions.

For $\delta=0.275$ and $\delta=0.3$, the recorded percentages of sampled constitutive states with negative stress--strain contraction are approximately $0.001\,\%$ and $0.077\,\%$, respectively. In the corresponding recovered DDCM fields, no elements were reported to violate the mechanical admissibility condition. These observations concern the numerical fields and the numerical violation test; they do not establish exact continuum feasibility.

\begin{figure}[H]
\centering
\def\svgwidth{\textwidth}
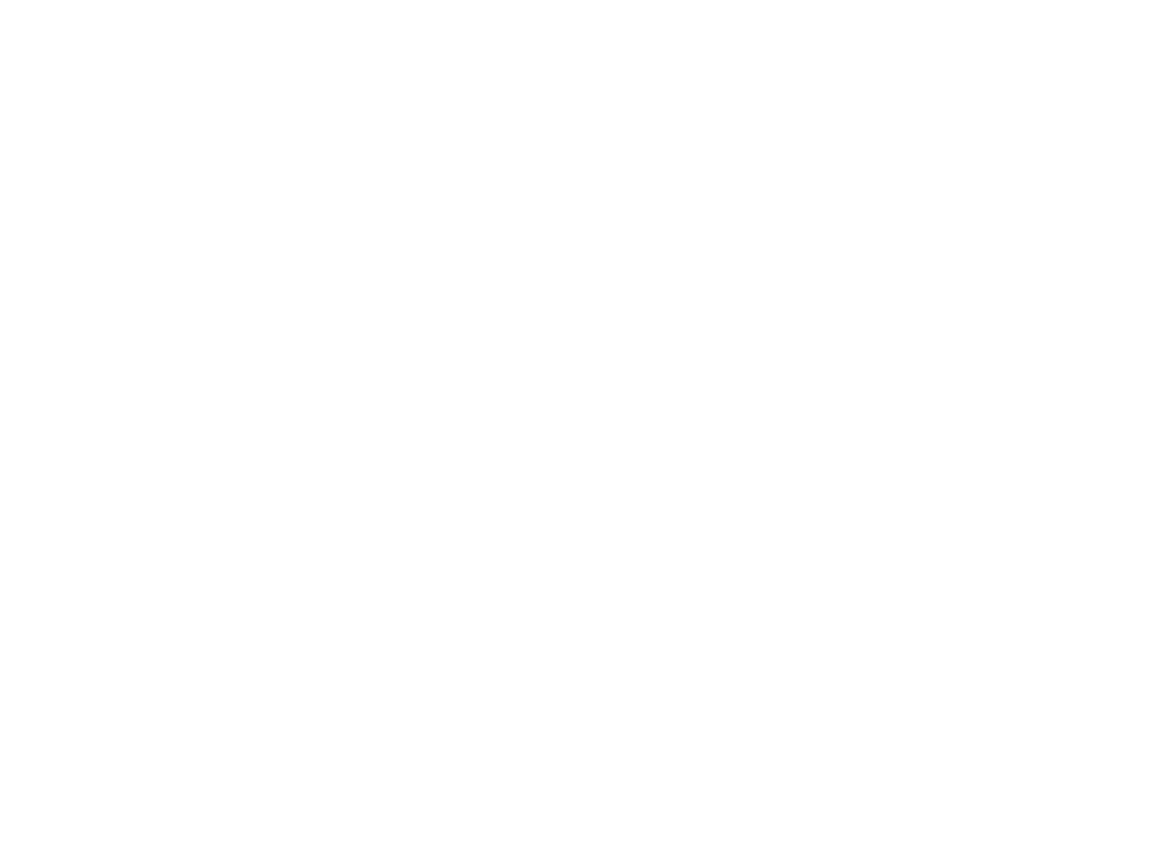
\caption{Analytical and recovered stress and displacement fields for the Kirsch benchmark with Gaussian data perturbation level $\delta=0.3$.}
\label{fig:ddcm_fields_perturbed}
\end{figure}

Figure~\ref{fig:ddcm_fields_perturbed} compares the analytical fields with the recovered stress and displacement fields for $\delta=0.3$. Despite the substantial perturbation of the constitutive data, the DDCM approximation retains the main spatial features of the Kirsch solution. The displacement field exhibits relatively small visible differences in this comparison.

\noindent
\textit{Influence of deliberately inadmissible constitutive data.}
Finally, we investigate the robustness of the proposed PDAS scheme in the presence of deliberately inadmissible constitutive data. Starting from the unperturbed dataset \texttt{Set 4}, we construct $\mathfrak D_{\mathsf{inad}}$ using the controlled perturbation procedure described above, progressively increasing the prescribed fraction of samples violating the mechanical admissibility condition. The finite element discretization is kept fixed at \texttt{Mesh 50}, and the target parameter is set to $\delta_v=10^{-2}$.

Table~\ref{tab:ddcm-constitutive-violations} reports the relative errors $\epsilon_{\vartheta}(0)$, $\vartheta\in\{\uu,\eps,\sig\}$, with respect to the analytical Kirsch fields, together with the accumulated number of linear solves.
As the percentage of inadmissible constitutive samples increases from $0\,\%$ to $7\,\%$, the relative errors increase for all three fields, indicating a progressive deterioration in the accuracy of the recovered DDCM solution. The computational effort also increases, with the number of linear solves rising from $1$ to $17$.

\begin{table}[H]
\centering
\footnotesize
\setlength{\tabcolsep}{6pt}
\renewcommand{\arraystretch}{1.12}
\captionsetup{margin=0pt}
\caption{
Influence of deliberately inadmissible constitutive data on the DDCM solution for $\delta_v=10^{-2}$. The table reports the number and percentage of modified constitutive samples, the relative errors in displacement, strain, and stress, and the accumulated number of linear solves. Dashes indicate a computation that did not converge.
}
\label{tab:ddcm-constitutive-violations}

\begin{tabular}{rrrrrr}
\toprule
\multicolumn{2}{c}{Inadmissible samples} &
\multicolumn{3}{c}{Relative errors} &
\multicolumn{1}{c}{Linear solves} \\
\cmidrule(lr){1-2}
\cmidrule(lr){3-5}
Number & \% of $\mathfrak D_{\mathsf{ref}}$
& $\epsilon_{\uu}(0)$
& $\epsilon_{\eps}(0)$
& $\epsilon_{\sig}(0)$
& \\
\midrule
0   & 0.0 & $6.94\times10^{-5}$ & $8.20\times10^{-3}$ & $8.35\times10^{-3}$ & 1  \\
104 & 1.0 & $1.88\times10^{-2}$ & $3.29\times10^{-2}$ & $7.90\times10^{-2}$ & 1  \\
260 & 2.5 & $4.94\times10^{-2}$ & $4.94\times10^{-2}$ & $1.34\times10^{-1}$ & 3  \\
520 & 5.0 & $9.33\times10^{-2}$ & $6.14\times10^{-2}$ & $1.97\times10^{-1}$ & 5  \\
728 & 7.0 & $1.26\times10^{-1}$ & $6.34\times10^{-2}$ & $2.40\times10^{-1}$ & 17 \\
780 & 7.5 & -- & -- & -- & -- \\
\bottomrule
\end{tabular}
\end{table}

For all successfully completed computations, no violations of the mechanical admissibility condition were detected in the recovered DDCM fields, despite the presence of inadmissible states in the constitutive dataset.
These results indicate that the proposed PDAS scheme can enforce the additional admissibility constraint even when the constitutive data contain a non-negligible fraction of inadmissible samples. However, this comes at the expense of reduced accuracy and, for sufficiently large fractions of inadmissible data, increased computational effort.

For the largest tested fraction, $7.5\,\%$, the computation fails to produce a converged solution due to difficulties in solving the underlying linear systems. Thus, although the proposed approach successfully enforces mechanical admissibility for the converged cases, the results also highlight limitations in its numerical robustness under increasingly severe constitutive-data inconsistencies.
\section{Conclusions}
\label{sec:conclusions}
 
In this work, we have proposed and assessed numerical strategies for enforcing additional admissibility constraints in Data-Driven Computational Mechanics, motivated by either thermodynamic or stability/well-posedness restrictions. Since DDCM treats constitutive variables as independent fields, such restrictions are not inherited from a constitutive model and must be imposed explicitly. We considered the nonpositivity of the flux--gradient inner product in scalar diffusion--reaction problems and the nonnegativity of the stress--strain contraction in linear elasticity, both incorporated as pointwise inequality constraints through an additional Lagrange multiplier. Restricting attention to the optimization subproblem with fixed data assignment, the resulting optimality system becomes nonlinear and is supplemented with complementarity conditions. We discretized it with the simplest inf-sup stable mixed pair, continuous piecewise linear primal and dual fields with piecewise constant gradients, fluxes, compatibility multipliers and admissibility multipliers. Two solution strategies were developed: a Newton--Uzawa scheme and a Primal-Dual Active-Set (PDAS) method interpreted as a semismooth Newton scheme.
 
The manufactured-solution study for the scalar problem showed that both strategies deliver comparable approximations of the physical fields and the multiplier, with the convergence rates expected from the adopted finite element spaces. Their ability to enforce the constraint, however, differs markedly. Newton--Uzawa reduced the violations only slowly and stagnated around $10^{-4}$ even after reaching the prescribed iteration limits, with no systematic improvement under mesh refinement. PDAS reduced them to between $10^{-15}$ and $10^{-11}$ within at most nine active-set iterations. Accuracy in the physical fields therefore does not by itself imply satisfaction of the admissibility constraint, and the latter should be monitored independently. On the finest meshes, PDAS required a warm start from a single Newton--Uzawa step and a backtracking line search to converge, so the two strategies can be usefully combined.
 
The experiments with discrete constitutive data revealed that admissible data do not guarantee admissible solutions. Even when all data pairs satisfied the constraint, the unconstrained DDCM solution exhibited violating elements, concentrated in regions where the gradient and flux magnitudes are small. Their number decreased as the data density increased. PDAS removed these violations at little or no additional computational cost in most cases. When the dataset was deliberately contaminated with inadmissible pairs, either by rotating gradient--flux pairs near the origin of the constitutive space in the scalar problem or by prescribing negative stress--strain contractions in the Kirsch benchmark, PDAS still recovered admissible fields. The loss of accuracy was moderate and closely followed the quality of the assigned data. In the elasticity case, converged solutions free of violations were obtained with up to $7\%$ of inadmissible samples, although the number of linear solves increased from 1 to 17, and the computation failed at $7.5\%$. The results also exposed two complementary resolution limits: with a fixed computational mesh, increasing the data density eventually exposes the discretization error, while with fixed data, refining the computational mesh eventually exposes the limited resolution of the data. Accuracy thus requires joint refinement of both. Robustness of PDAS deteriorated when the computational mesh was much finer than the data mesh and when sparse data were combined with large noise amplitudes.
 
Several questions remain open. From the theoretical standpoint, the well-posedness of the augmented discrete system has not been established, nor has the boundedness and convergence of the discrete multipliers as the mesh is refined, although the numerical evidence suggests convergence at the rate of the adopted interpolation. From the algorithmic standpoint, the robustness of PDAS could be improved through better initialization strategies, such as continuation or multigrid-based approaches, more effective globalization, and a systematic choice of the algorithmic parameter $\rho$. Further extensions include stabilized formulations allowing equal-order or higher-order interpolations, three-dimensional problems, and admissibility conditions arising in inelastic and history-dependent materials, where the Clausius--Duhem inequality plays a central role. Finally, the most relevant step ahead is to embed the proposed strategies into the full discrete-continuous DDCM problem, in which the data assignment is determined simultaneously with the physical fields. In that setting, the spatial distribution of the multiplier, which identifies the regions where the admissibility constraint is active, could also guide the selection of data or the local refinement of the dataset.

\section*{Acknowledgments}
RC gratefully acknowledges the support received from the ICREA Acad\`emia Program, from the Catalan Government.

RFA thankfully acknowledges financial support from the São Paulo Research Foundation (FAPESP) under grants 2013/07375-0 and 2025/00975-9, and from the National Council for Scientific and Technological Development (CNPq) under grant 308704/2022-3.

PBB gratefully acknowledges financial support from the Coordination for the Improvement of Higher Education Personnel – Brazil (CAPES), Finance Code 88887.975792/2024-00, and the São Paulo Research Foundation (FAPESP) under Grant No. 2025/27460-9.

Finally, the authors would like to thank Cristian Gebhardt for fruitful discussions in the initial stages of the developments reported in this manuscript.

\appendix
\section{Analytical Kirsch solution}
\label{sec:analytical_kirsch_solution}

The analytical Kirsch solution for the stress,
$\bm{\sigma}^{\text{exact}}$, displacement,
$\bm{u}^{\text{exact}}$, and strain,
$\bm{\varepsilon}^{\text{exact}}$, fields is presented next.
Let $(r,\theta)$ denote polar coordinates centered at the circular hole,
related to the Cartesian coordinates $(x,y)$ by
\begin{equation}
r = \sqrt{x^2+y^2},
\qquad
\theta = \operatorname{atan2}(y,x).
\end{equation}
The exact stress field, expressed in Cartesian components, is given by
\begin{equation}
\bm{\sigma}^{\text{exact}}
=
\begin{bmatrix}
\sigma_{xx}^{\text{exact}} & \sigma_{xy}^{\text{exact}}\\
\sigma_{xy}^{\text{exact}} & \sigma_{yy}^{\text{exact}}
\end{bmatrix},
\end{equation}
with
\begin{align}
\sigma_{xx}^{\text{exact}}(r,\theta)
&=
T
\left[
1
-
\frac{R^2}{r^2}
\left(
\frac{3}{2}\cos(2\theta)
+
\cos(4\theta)
\right)
+
\frac{3R^4}{2r^4}\cos(4\theta)
\right],
\\
\sigma_{yy}^{\text{exact}}(r,\theta)
&=
-T
\left[
\frac{R^2}{r^2}
\left(
\frac{1}{2}\cos(2\theta)
-
\cos(4\theta)
\right)
+
\frac{3R^4}{2r^4}\cos(4\theta)
\right],
\\
\sigma_{xy}^{\text{exact}}(r,\theta)
&=
-T
\left[
\frac{R^2}{r^2}
\left(
\frac{1}{2}\sin(2\theta)
+
\sin(4\theta)
\right)
-
\frac{3R^4}{2r^4}\sin(4\theta)
\right].
\end{align}

To express the displacement field, we define
\begin{equation}
\mu = \frac{E}{2(1+\nu)},
\qquad
\kappa = \frac{3-\nu}{1+\nu},
\end{equation}
where $\mu$ is the shear modulus, $\kappa$ is the Kolosov constant for plane stress conditions, and $E$ and $\nu$ denote Young's modulus and Poisson's ratio, respectively. The exact displacement field is then given by
\begin{equation}
\bm{u}^{\text{exact}}
=
\begin{bmatrix}
u_x^{\text{exact}}\\
u_y^{\text{exact}}
\end{bmatrix},
\end{equation}
with components
\begin{align}
u_x^{\text{exact}}(r,\theta)
&=
\frac{T}{4\mu}
\left[
\frac{\kappa+1}{2}\,r\cos\theta
+
\frac{R^2}{r}
\left(
(\kappa+1)\cos\theta+\cos(3\theta)
\right)
-
\frac{R^4}{r^3}\cos(3\theta)
\right],
\\
u_y^{\text{exact}}(r,\theta)
&=
\frac{T}{4\mu}
\left[
\frac{\kappa-3}{2}\,r\sin\theta
+
\frac{R^2}{r}
\left(
(1-\kappa)\sin\theta+\sin(3\theta)
\right)
-
\frac{R^4}{r^3}\sin(3\theta)
\right].
\end{align}

Finally, the exact strain field is written as
\begin{equation}
\bm{\varepsilon}^{\text{exact}}
=
\begin{bmatrix}
\varepsilon_{xx}^{\text{exact}} &
\varepsilon_{xy}^{\text{exact}}\\
\varepsilon_{xy}^{\text{exact}} &
\varepsilon_{yy}^{\text{exact}}
\end{bmatrix}.
\end{equation}
Under plane stress conditions, its components follow from the linear elastic constitutive relation as
\begin{align}
\varepsilon_{xx}^{\text{exact}}
&=
\frac{1}{E}
\left(
\sigma_{xx}^{\text{exact}}
-
\nu \sigma_{yy}^{\text{exact}}
\right),
\\
\varepsilon_{yy}^{\text{exact}}
&=
\frac{1}{E}
\left(
\sigma_{yy}^{\text{exact}}
-
\nu \sigma_{xx}^{\text{exact}}
\right),
\\
\varepsilon_{xy}^{\text{exact}}
&=
\frac{1+\nu}{E}\,
\sigma_{xy}^{\text{exact}}.
\end{align}

The analytical solution plays two roles in the numerical analysis. The exact stress field is used to prescribe the tractions on $\Gamma_{\text{top}}\cup\Gamma_{\text{right}}$, while the exact stress, strain, and displacement fields are used as reference solutions for evaluating the numerical results.

\bibliographystyle{elsarticle-num} 
\bibliography{bibliography.bib}

\end{document}